\documentclass[english]{article}
\usepackage[lining,scaled=1.06]{ebgaramond}
\usepackage[T1]{fontenc}
\usepackage[utf8]{inputenc}
\usepackage{dsfont}
\usepackage[a4paper]{geometry}
\usepackage{babel}
\usepackage{amsmath}
\usepackage{mathtools}
\usepackage{mleftright}
\mleftright
\usepackage{amsthm}
\usepackage[ebgaramond,vvarbb,scaled=1.06]{newtxmath}
\usepackage{etoolbox}
\usepackage{needspace}
\usepackage[most]{tcolorbox}
\usepackage{tikz}
\usetikzlibrary{arrows.meta,calc}
\usepackage{setspace}
\usepackage{titling}
\pretitle{\begin{center}\LARGE\bfseries}
\usepackage[protrusion=true,expansion=true,tracking=false,kerning=true]{microtype}
\usepackage{enumitem}
\setlist{topsep=3pt plus 1pt,itemsep=2pt plus 1pt,parsep=0pt}
\usepackage{natbib}
\usepackage{caption}
\usepackage{booktabs}
\usepackage{graphicx}
\usepackage{array}
\usepackage{xcolor}
\definecolor{linkblue}{RGB}{15,60,165}
\definecolor{citegreen}{RGB}{12,110,82}
\definecolor{thmnavy}{RGB}{15,50,100}
\definecolor{navylight}{RGB}{40,85,145}
\definecolor{remframe}{RGB}{40,85,145}
\definecolor{remfill}{HTML}{F6F7F9}
\definecolor{stepcolor}{HTML}{1F6FA2}
\colorlet{keyblue}{stepcolor}
\newcommand{\keyterm}[1]{\textcolor{keyblue}{\textbf{#1}}}
\allowdisplaybreaks
\appto\normalsize{\setlength{\abovedisplayskip}{8pt plus 2pt minus 4pt}\setlength{\belowdisplayskip}{8pt plus 2pt minus 4pt}\setlength{\abovedisplayshortskip}{4pt plus 2pt minus 1pt}\setlength{\belowdisplayshortskip}{6pt plus 2pt minus 2pt}}
\usepackage[unicode=true,bookmarks=true,breaklinks=false,pdfborder={0 0 0},colorlinks=true,pagebackref=true]{hyperref}
\hypersetup{pdftitle={Information, Estimation and the Sub-Gaussian Comparison Theorem},pdfauthor={El Mahdi Khribch and Badr-Eddine Ch\'erief-Abdellatif},linkcolor=linkblue,citecolor=citegreen,urlcolor=linkblue}
\renewcommand*{\backref}[1]{}
\renewcommand*{\backrefalt}[4]{\ifcase #1 \or \small (cited on page~#2)\else \small (cited on pages~#2)\fi}

\makeatletter
\renewcommand\section{\@startsection{section}{1}{\z@}{-3.25ex \@plus -1ex \@minus -.2ex}{1.5ex \@plus .2ex}{\normalfont\Large\bfseries\color{thmnavy}}}
\renewcommand\subsection{\@startsection{subsection}{2}{\z@}{-3.25ex\@plus -1ex \@minus -.2ex}{1.2ex \@plus .2ex}{\normalfont\large\bfseries\color{thmnavy}}}
\newcommand{\proofpart}{\@startsection{paragraph}{4}{\z@}{4pt \@plus 2pt \@minus 1pt}{-0.7em}{\normalfont\normalsize\itshape\color{stepcolor}}}
\renewenvironment{proof}[1][\proofname]{\par
  \ifdim\lastskip<\medskipamount\removelastskip\medskip\fi
  \pushQED{\qed}%
  \normalfont\topsep\z@\partopsep\z@\relax
  \setlength{\parskip}{0.45\baselineskip plus 2pt minus 1pt}%
  \let\paragraph\proofpart
  \trivlist
  \item[\hskip\labelsep\bfseries\color{thmnavy}#1\@addpunct{.}]\ignorespaces
}{%
  \popQED\endtrivlist\@endpefalse
  \addvspace{\medskipamount}%
}
\newcommand{\keepstart}[1]{\if@nobreak\else\ifinner\else\Needspace{#1}\fi\fi}
\makeatother
\BeforeBeginEnvironment{prop}{\keepstart{5\baselineskip}}
\BeforeBeginEnvironment{cor}{\keepstart{5\baselineskip}}
\BeforeBeginEnvironment{lem}{\keepstart{5\baselineskip}}
\BeforeBeginEnvironment{proof}{\keepstart{5\baselineskip}}
\pretocmd{\section}{\keepstart{6.5\baselineskip}}{}{}
\pretocmd{\subsection}{\keepstart{5.5\baselineskip}}{}{}

\newtheoremstyle{navyplain}{\topsep}{\topsep}{\itshape}{0pt}{\bfseries\color{thmnavy}}{.}{5pt plus 1pt minus 1pt}{\thmname{#1}\thmnumber{ #2}\thmnote{ {\normalfont\color{black}(#3)}}}
\newtheoremstyle{navyupright}{\topsep}{\topsep}{\normalfont}{0pt}{\bfseries\color{thmnavy}}{.}{5pt plus 1pt minus 1pt}{\thmname{#1}\thmnumber{ #2}\thmnote{ {\normalfont\color{black}(#3)}}}
\tcbset{tailbox/.style={enhanced,breakable=false,sharp corners,frame hidden,boxrule=0pt,boxsep=0pt,
  grow to left by=11pt,grow to right by=11pt,left=11pt,right=11pt,top=7pt,bottom=7pt,
  before skip=9pt plus 2pt,after skip=9pt plus 2pt}}
\newtcolorbox{mainbox}{tailbox,colback=thmnavy!4,borderline west={1pt}{0pt}{thmnavy}}
\newtcolorbox{remarkbox}{tailbox,colback=remfill,borderline west={1pt}{0pt}{remframe}}
\newtcolorbox{toolbox}{tailbox,colback=stepcolor!5,borderline west={1pt}{0pt}{stepcolor}}
\newtcolorbox{toolboxfloat}{tailbox,colback=stepcolor!5,borderline west={1pt}{0pt}{stepcolor},float=tp}
\newcommand{\toolhead}[1]{\textbf{\color{thmnavy}#1}}
\theoremstyle{navyplain}
\newtheorem{thm}{Theorem}
\newtheorem{prop}{Proposition}
\newtheorem{lem}{Lemma}
\newtheorem{cor}{Corollary}
\newtheorem{conj}{Conjecture}
\theoremstyle{navyupright}
\newtheorem{example}{Example}
\newtheorem{remark}{Remark}

\newcommand{\diff}{\mathrm{d}}
\newcommand{\E}{\mathbb{E}}
\newcommand{\Prob}{\mathbb{P}}
\newcommand{\R}{\mathbb{R}}

\newcommand{\Sph}{\mathbb{S}^{d-1}}
\newcommand{\Orth}{\mathrm{O}(d)}
\newcommand{\Ptwo}{\mathcal{P}_2}
\DeclareMathOperator*{\argmax}{arg\,max}
\DeclareMathOperator{\sech}{sech}
\newcommand{\one}{\mathds{1}}
\newcommand{\lecx}{\preceq_{\mathrm{cx}}}
\newcommand{\eqlaw}{\mathrel{\overset{\mathrm{d}}{=}}}
\newcommand{\tr}{\operatorname{tr}}
\newcommand{\SG}{\mathrm{SG}}
\newcommand{\KL}{\mathrm{KL}}
\newcommand{\MI}{\mathcal{I}}
\newcommand{\misep}{;\,}
\newcommand{\mi}[2]{\MI(#1 \misep #2)}
\newcommand{\mib}[2]{\MI\bigl(#1 \misep #2\bigr)}
\newcommand{\cmi}[3]{\MI(#1 \misep #2 \mid #3)}
\newcommand{\Wtwo}{\mathcal{W}_2}
\newcommand{\cT}{\mathcal{T}}
\newcommand{\cF}{\mathcal{F}}
\newcommand{\cE}{\mathcal{E}}

\newcommand{\Cfun}{\mathcal{C}}
\newcommand{\Gfun}{\mathcal{G}}
\newcommand{\Sfun}{\mathcal{S}}
\newcommand{\Mfun}{\mathcal{M}}
\newcommand{\Ifun}{\mathcal{I}}

\newcommand{\mmse}{\textcolor{keyblue}{\mathbf{MMSE}}}
\newcommand{\tmse}{\textcolor{keyblue}{\mathbf{TMSE}}}
\newcommand{\gd}{\gamma_d}
\newcommand{\bY}{\overline{Y}}
\newcommand{\hY}{\widehat{Y}}
\newcommand{\tY}{\widetilde{Y}}
\newcommand{\bX}{\overline{X}}
\newcommand{\bmu}{\overline{\mu}}

\DeclarePairedDelimiter{\norm}{\lVert}{\rVert}
\newcommand{\bestc}[1]{\kappa(\SG_{#1})}

\title{Information, Estimation and \\ the Sub-Gaussian Comparison Theorem}
\author{%
  El Mahdi Khribch\textsuperscript{1,2,$*$}\qquad
  Badr-Eddine Ch\'erief-Abdellatif\textsuperscript{2,3,$\dagger$}
  \\[6pt]
  {\small\textsuperscript{1}Laboratoire de Math\'ematiques d'Orsay, Universit\'e Paris-Saclay}
  \\
  {\small\textsuperscript{2}LPSM, Sorbonne Universit\'e, Universit\'e Paris Cit\'e}
  \\
  {\small\textsuperscript{3}CNRS}%
}
\date{}
\predate{}
\postdate{}

\begin{document}
\normalsize
\maketitle
\vspace{-14pt}
\begingroup
\renewcommand{\thefootnote}{\fnsymbol{footnote}}
\footnotetext[1]{\href{mailto:el-mahdi.khribch@universite-paris-saclay.fr}{\texttt{el-mahdi.khribch@universite-paris-saclay.fr}}}
\footnotetext[2]{\href{mailto:badr-eddine.cherief-abdellatif@cnrs.fr}{\texttt{badr-eddine.cherief-abdellatif@cnrs.fr}}}
\endgroup

\begin{abstract}
The recently established sub-Gaussian comparison theorem states that every sub-Gaussian random vector is dominated in convex order by a universal multiple of a standard Gaussian vector. In this paper, we uncover a connection between this phenomenon and the problem of estimation in Gaussian noise. We show that, for a random vector with a prescribed law, its maximal correlations with standard Gaussian and sub-Gaussian vectors both lie between $1/2$ and $\sqrt{2}$ times the integrated Bayes risk of estimating it in Gaussian noise. A single estimation problem thus captures both sides of the comparison, yielding a Bayesian proof of the theorem with an explicit constant of $2\sqrt{2}$ in every dimension. Maximizing the integrated Bayes risk over probability laws supported on a set further yields a functional that plays, on both sides and with explicit constants, the role of the majorizing measure functional.

While previous Bayesian approaches have derived lower bounds on suprema of processes directly from estimation problems, upper bounds have relied on chaining or comparison with Gaussian processes. Here, both bounds follow directly from the estimation problem. The upper bound exploits the orthogonality of posterior mean increments across signal levels, while the lower bound follows from a new optimal transport identity expressing the maximal Gaussian correlation as half the integrated risk of an estimator with the prescribed law. Further consequences include a comparison theorem for processes with sub-Gaussian increments with constant $2e$, and a characterization of both correlation functionals in terms of mutual information alone through the fundamental relationship between information and estimation in Gaussian noise.
\end{abstract}


\section{Introduction}
\label{sec:intro}

Comparison theorems bound the expected supremum of a random process by that of a process with larger increments, often a Gaussian one, and they are a main tool in probability in Banach spaces and in high-dimensional probability; see \citet{ledoux1991probability}, \citet{vershynin2018high} and the references therein. If the increments of a process are sub-Gaussian and dominated by those of a Gaussian process, the comparison of \citet{talagrand1987regularity} bounds its expected supremum by a universal constant times that of the Gaussian process; see \citet[Chapter 2]{talagrand2021upper}. The usual proof has two steps \citep[Theorems 8.5.3 and 8.6.1]{vershynin2018high}: generic chaining bounds the sub-Gaussian process from above by a functional of the metric, which refines the entropy integral of \citet{dudley1967sizes}; the lower bound of the majorizing measure theorem, conjectured by Fernique and proved by \citet{talagrand1987regularity}, bounds the Gaussian process from below by the same functional. The comparison thus follows from the description of Gaussian suprema by this functional.

\Citet{vanhandel2025subgaussian} recently deduced from a comparison of \citet{liu2025lifting} that every sub-Gaussian vector is dominated in the convex order by a universal constant times a standard Gaussian vector, which extends to all convex functions the comparison of \citet{talagrand1987regularity} for positively homogeneous ones. This proof rests, through the lifting argument of \citet{liu2025lifting}, on the entropy bound of \citet{dudley1967sizes} and its converse by \citet[Th\'eor\`emes 7.2.2 and 8.1.1]{fernique1975regularite} for stationary Gaussian processes. The proof of \citet{song2026short} rests instead on the comparison of \citet{talagrand1987regularity}, and the note of \citet{zhivotovskiy2026projection} gives another route, through projection integrals and testing. In a different line of work, \citet{zadik2026majorizing} gave a Bayesian proof of the lower bound of the majorizing measure theorem, and \citet{liuzadik2026bayesian} one of the Bernoulli theorem of \citet{bednorzlatala2014}: the expected supremum of a process is bounded from below by the difficulty of an estimation problem in additive noise. Here, we give a Bayesian proof of the comparison of \citet{vanhandel2025subgaussian}, with the constant $2\sqrt 2$, and of its version for processes with sub-Gaussian increments, with the constant $2e$. One estimation problem in Gaussian noise gives both steps: for every prior, its Bayes risk, integrated over the signal level, bounds its largest correlation with sub-Gaussian vectors from above and the one with a standard Gaussian vector from below.

Throughout, $d \ge 1$ is an integer, $\langle\cdot,\cdot\rangle$ and $\norm{\cdot}$ are the Euclidean inner product and norm of $\R^d$, and $G \in \R^d$ is a standard Gaussian vector, with law $\gd$. The symbol $\approx$ marks a numerical value with an error smaller than one unit of its last digit. A random vector $X \in \R^d$ is \keyterm{sub-Gaussian} if
\begin{align}
    \E\left[\exp\langle v, X\rangle\right] \le \E\left[\exp\langle v, G\rangle\right] = \exp\bigl(\norm{v}^2/2\bigr)
    \qquad \text{for every } v \in \R^d ,
    \label{eq:subg}
\end{align}
and we write $\SG_d$ for the class of these vectors. This is the definition by the moment generating function \citep[Chapter 2]{boucheron2013concentration}, imposed on every one-dimensional projection; the definitions by tails, by moments or by the norm $\psi_2$ \citep[Proposition 2.5.2 and Definition 3.4.1]{vershynin2018high} are equivalent to it, for centred vectors, up to universal factors. We recall the statement of \citet{vanhandel2025subgaussian} in the form used here: there is a universal constant $c$ such that
\begin{align}
    \E\left[f(X)\right] \le \E\left[f(c\,G)\right]
    \qquad \text{for every } X \in \SG_d \text{ and every convex function } f \colon \R^d \to \R .
    \label{eq:vh}
\end{align}
Both expectations in \eqref{eq:vh} lie in $(-\infty, +\infty]$, since a convex function is bounded from below by an affine function. The inequality \eqref{eq:vh} is the \keyterm{convex order} $X \lecx c\,G$, and we refer to \citet{shaked2007stochastic} for background on stochastic orders. \Citet[Theorem 1.1]{vanhandel2025subgaussian} assumes the tail bound \eqref{eq:tails} of Section~\ref{sec:subg} in place of \eqref{eq:subg}. Every vector of $\SG_d$ is centred and satisfies \eqref{eq:tails}, so that \eqref{eq:vh} follows from this theorem with the same constant; conversely, Theorem~\ref{thm:main} gives this theorem with the constant $2\sqrt 2\,\tau$, where $\tau$ is the factor of \eqref{eq:tau} (Corollary~\ref{cor:strassen}). We write $\bestc{d}$ for the best constant in dimension $d$,
\begin{align}
    \bestc{d} = \inf\bigl\{\, c > 0 \;:\; X \lecx c\,G \text{ for every } X \in \SG_d \,\bigr\} .
    \label{eq:bestc}
\end{align}

\paragraph{Correlations with a prescribed law.} The comparison \eqref{eq:vh} reduces to a bound on correlations, as observed by \citet{vanhandel2025subgaussian}. Let $\Ptwo(\R^d)$ be the set of the probability measures on $\R^d$ with a finite second moment. We call an element $\mu$ of $\Ptwo(\R^d)$ a \keyterm{prior}, we write $Y \sim \mu$ if a random vector $Y$ has the law $\mu$, and $P_X$ for the law of a random vector $X$. The \keyterm{correlation} of two square-integrable random vectors $Y, V \in \R^d$ is the number $\E[\langle Y, V\rangle]$, with no centring and no normalisation, as in optimal transport \citep[Chapter 5]{villani2009optimal}: for fixed laws of $Y$ and $V$, a larger correlation brings the two vectors closer in mean square, by \eqref{eq:wasserstein} of Section~\ref{sec:ot}. For $\mu, \nu \in \Ptwo(\R^d)$, let $\Pi(\mu, \nu)$ be the set of their \keyterm{couplings}, the probability measures on $\R^d \times \R^d$ with the marginals $\mu$ and $\nu$, and let
\begin{align}
    \Cfun(\mu, \nu) = \sup_{\pi \in \Pi(\mu, \nu)}\, \int \langle y, v\rangle\,\pi(\diff y, \diff v) = \sup_{Y \sim \mu,\ V \sim \nu}\, \E\left[\langle Y, V\rangle\right] .
    \label{eq:corr}
\end{align}
This number is finite, as $2\,|\langle y, v\rangle| \le \norm{y}^2 + \norm{v}^2$. The largest correlations of $Y \sim \mu$ with a standard Gaussian vector and with a sub-Gaussian vector are
\begin{align}
    \Gfun(\mu) &= \Cfun(\mu, \gd) = \sup_{G \sim \gd,\ Y \sim \mu}\, \E\left[\langle G, Y\rangle\right],
    \label{eq:G}
    \\
    \Sfun(\mu) &= \sup_{X \in \SG_d}\, \Cfun(\mu, P_X) = \sup_{X \in \SG_d,\ Y \sim \mu}\, \E\left[\langle X, Y\rangle\right] .
    \label{eq:S}
\end{align}
Here $P_X \in \Ptwo(\R^d)$, since $\E[\norm{X}^2] \le d$ by \eqref{eq:second} of Section~\ref{sec:subg}. We call $\Gfun$ the functional of Fernique, as does \citet[Definition 1.4]{vanhandel2025subgaussian} for the process $(\langle t, G\rangle)_t$: \citet{fernique1976evaluations,fernique1981evaluations} introduced it as a tool for the expected suprema of random processes. It is a functional of the prior, not the functional of a metric space that \citet[Section 3.3]{talagrand2021upper} calls the functional of Fernique. To reduce \eqref{eq:vh} to correlations, we write a convex function on $\R^d$ as the supremum of the affine functions below it \citep[Theorem 12.1]{rockafellar1970convex}, and of a sequence of them (Section~\ref{sec:convex}). By monotone convergence, it thus suffices to prove \eqref{eq:vh} for the maxima of finitely many affine functions,
\begin{align*}
    f(x) = \max_{t \in \cT}\, \bigl(\langle t, x\rangle + \beta_t\bigr),
    \qquad \text{with } \cT \subset \R^d \text{ finite and } \beta_t \in \R .
\end{align*}
Let $Y \in \cT$ be the first point, in a fixed order, at which the maximum defining $f(X)$ is attained, and let $\mu$ be its law. For every random vector $Y' \in \cT$ with the law $\mu$, defined jointly with $G$, the maximum defining $f(c\,G)$ is at least its value at $t = Y'$. Thus
\begin{align*}
    f(X) = \langle X, Y\rangle + \beta_Y ,
    \qquad
    f(c\,G) \ge c\,\langle G, Y'\rangle + \beta_{Y'} .
\end{align*}
Since $\E[\beta_{Y'}] = \E[\beta_Y]$, taking expectations and the supremum over the pairs $(G, Y')$ gives, whenever $\Sfun(\mu) \le c\,\Gfun(\mu)$,
\begin{align*}
    \E\left[f(X)\right] = \E\left[\langle X, Y\rangle\right] + \E\left[\beta_Y\right]
    &\le \Sfun(\mu) + \E\left[\beta_Y\right] \\
    &\le c\,\Gfun(\mu) + \E\left[\beta_Y\right] \le \E\left[f(c\,G)\right] .
\end{align*}
The comparison \eqref{eq:vh} thus follows from the bound $\Sfun(\mu) \le c\,\Gfun(\mu)$ for every prior $\mu$ with a finite support.

\paragraph{Estimation in Gaussian noise.} The reduction to correlations is the routine step of the proof. The new step rests on a quantity determined by $\mu$ alone that bounds the supremum \eqref{eq:S} from above and the supremum \eqref{eq:G} from below: the integrated Bayes risk of estimating $Y \sim \mu$ in Gaussian noise. Let $Z \sim \gd$ be independent of $Y$. A statistician observes the vector $W_s$ defined below, for a signal level $s \ge 0$, and estimates $Y$. We write $\mmse_\mu(s)$ for the Bayes risk, the smallest mean squared error of an estimator of $Y$, which is the part of the variance of $Y$ that $W_s$ does not explain. Its integral over the levels, $\Mfun(\mu)$, is finite (Proposition~\ref{prop:risk}):
\begin{align}
    W_s = s\,Y + Z,
    \qquad
    \mmse_\mu(s) = \E\left[\norm{Y - \E\left[Y \mid W_s\right]}^2\right],
    \qquad
    \Mfun(\mu) = \int_0^\infty \mmse_\mu(s)\,\diff s .
    \label{eq:channel}
\end{align}
At the level zero, $W_0$ is pure noise; as $s$ grows, $W_s/s = Y + Z/s$ reveals the differences between the values of $Y$ that are large compared with $1/s$: roughly speaking, the level $s$ sees the prior at the scale $1/s$. In information theory, $Y$ is the input of a Gaussian channel with the signal-to-noise ratio $s^2$; the parameter $s$, rather than $s^2$, makes $\Mfun$, like the two correlations, positively homogeneous of degree one (Proposition~\ref{prop:risk}).

\begin{mainbox}
\begin{thm}[Correlations and Bayes risk]
\label{thm:main}
For every $d \ge 1$ and every prior $\mu \in \Ptwo(\R^d)$,
\begin{align}
    \frac12\,\Mfun(\mu) \;\le\; \Gfun(\mu) \;\le\; \Sfun(\mu) \;\le\; \sqrt 2\;\Mfun(\mu) .
    \label{eq:chain}
\end{align}
Consequently, every $X \in \SG_d$ satisfies $X \lecx 2\sqrt 2\,G$, that is,
\begin{align}
    \E\left[f(X)\right] \le \E\left[f\bigl(2\sqrt 2\,G\bigr)\right]
    \qquad \text{for every convex function } f \colon \R^d \to \R .
    \label{eq:main-cx}
\end{align}
\end{thm}
\end{mainbox}

In \eqref{eq:chain}, the middle inequality holds because $G \in \SG_d$, and the constant $2\sqrt 2 \approx 2.828$ of \eqref{eq:main-cx} is the ratio of the outer factors. The reduction to correlations loses nothing: the best constant \eqref{eq:bestc} is the supremum of the ratios of the two correlations,
\begin{align}
    \bestc{d} = \sup_{\mu}\, \frac{\Sfun(\mu)}{\Gfun(\mu)} ,
    \label{eq:kappa}
\end{align}
where the supremum is over the priors $\mu$ with a finite support of at least two points, for which $\Gfun(\mu) > 0$. The reduction gives the inequality $\le$ in \eqref{eq:kappa}, and the theorem of \citet{strassen1965existence}, in the form of \citet[Theorem 7.A.1]{shaked2007stochastic}, gives the reverse one: it writes $X \lecx c\,G$ as $X = \E[c\,G' \mid X]$ for a standard Gaussian vector $G'$ independent of $Y$ given $X$, so that $\E[\langle X, Y\rangle] \le c\,\Gfun(\mu)$ for every $Y \sim \mu$ (Section~\ref{sec:best} and Appendix~\ref{app:consequences}). For $d \ge 4$, Corollary~\ref{cor:best} gives $1.328 \le \bestc{d} \le 2\sqrt 2$, where the lower bound exceeds those of \citet{zhang2026sharpmgf}.

\subsection{Ideas of the proof}
\label{sec:ideas}

\begin{figure}[t]
\centering
\begin{tikzpicture}[x=1cm,y=1cm,>={Stealth[length=5pt]}]
  \begin{scope}
    \coordinate (P0) at (0,0);
    \coordinate (P1) at (2.2,0.9);
    \coordinate (P2) at ($(P1)+(-0.45,1.1)$);
    \coordinate (P3) at ($(P2)+(0.95,0.39)$);
    \coordinate (P4) at ($(P3)+(-0.14,0.34)$);
    \draw[navylight!35, line width=0.5pt, dashed] (P0) -- (P4);
    \draw[thmnavy, line width=0.9pt, ->] (P0) -- node[below right=-1pt, font=\small]{$\Delta_1\bY$} (P1);
    \draw[thmnavy, line width=0.9pt, ->] (P1) -- node[right=1pt, font=\small]{$\Delta_2\bY$} (P2);
    \draw[thmnavy, line width=0.9pt, ->] (P2) -- node[above left=-2pt, font=\small]{$\Delta_3\bY$} (P3);
    \draw[thmnavy, line width=0.9pt, ->] (P3) -- (P4);
    \foreach \a/\b/\c in {P0/P1/P2, P1/P2/P3} {
      \draw[navylight, line width=0.4pt] ($(\b)!0.16cm!(\a)$) -- ($ ($(\b)!0.16cm!(\a)$) + ($(\b)!0.16cm!(\c)$) - (\b) $) -- ($(\b)!0.16cm!(\c)$);
    }
    \fill[thmnavy] (P0) circle (1.3pt) node[below left=-1pt, font=\small]{$\E[Y]$};
    \fill[stepcolor] (P4) circle (1.6pt) node[above=1pt, font=\small]{$Y$};
    \node[font=\small] at (1.1,-0.75) {(a)};
  \end{scope}
  \begin{scope}[xshift=7.2cm]
    \def\G{2.3}
    \draw[->, line width=0.5pt] (0,0) -- (5.3,0) node[below, font=\small]{$s$};
    \draw[->, line width=0.5pt] (0,0) -- (0,2.75);
    \begin{scope}
    \clip (0,0) rectangle (5.1,2.7);
    \foreach \t in {0.35,0.9,1.6,2.6,3.8} {
      \pgfmathsetmacro{\f}{\G*exp(-\t/1.25)}
      \pgfmathsetmacro{\fp}{-\G*exp(-\t/1.25)/1.25}
      \draw[navylight!55, line width=0.45pt, domain=0:5.1, samples=2] plot (\x, {\f + \fp*(\x-\t)});
    }
    \end{scope}
    \draw[thmnavy, line width=1.1pt, domain=0:5.1, samples=80] plot (\x, {\G*exp(-\x/1.25)});
    \fill[thmnavy] (0,\G) circle (1.4pt) node[left, font=\small]{$\Gfun(\mu)$};
    \node[thmnavy, font=\small] at (4.45,0.42) {$\Phi$};
    \node[navylight, font=\small] at (0.75,0.68) {$\Phi_V$};
    \pgfmathsetmacro{\tt}{1.6}
    \pgfmathsetmacro{\ft}{\G*exp(-\tt/1.25)}
    \fill[stepcolor] (\tt,\ft) circle (1.4pt);
    \node[font=\small, anchor=west, fill=white, inner sep=1pt] at (\tt+0.55,\ft+0.55) {slope $-\tmse_\mu(s)/2$}; \draw[stepcolor, line width=0.4pt] (\tt+0.08,\ft+0.06) -- (\tt+0.6,\ft+0.45);
    \node[font=\small] at (2.6,-0.75) {(b)};
  \end{scope}
\end{tikzpicture}
\caption{\label{fig:ideas}The two bounds of Theorem~\ref{thm:main}. (a) Along levels $0 = s_0 < s_1 < s_2 < s_3 < \cdots$, the posterior means $\bY_{s_j} = \E[Y \mid W_{s_j}]$ move from $\E[Y]$ to $Y$ by increments $\Delta_j\bY$ orthogonal in $L^2$, and $\E[\norm{\Delta_j\bY}^2] = {\mmse_\mu(s_{j-1}) - \mmse_\mu(s_j)}$. (b) Each vector $V$ with the law $\mu$, defined jointly with $(Y, Z)$, gives an affine function $\Phi_V$ of the level, whose slope is $-\E[\norm{V - Y}^2]/2$. Their supremum $\Phi$ starts from $\Phi(0) = \Gfun(\mu)$, tends to zero, and has the slope $-\tmse_\mu(s)/2$ at the level $s$, where $\tmse_\mu(s)$ is the risk of the transport estimator.}
\end{figure}
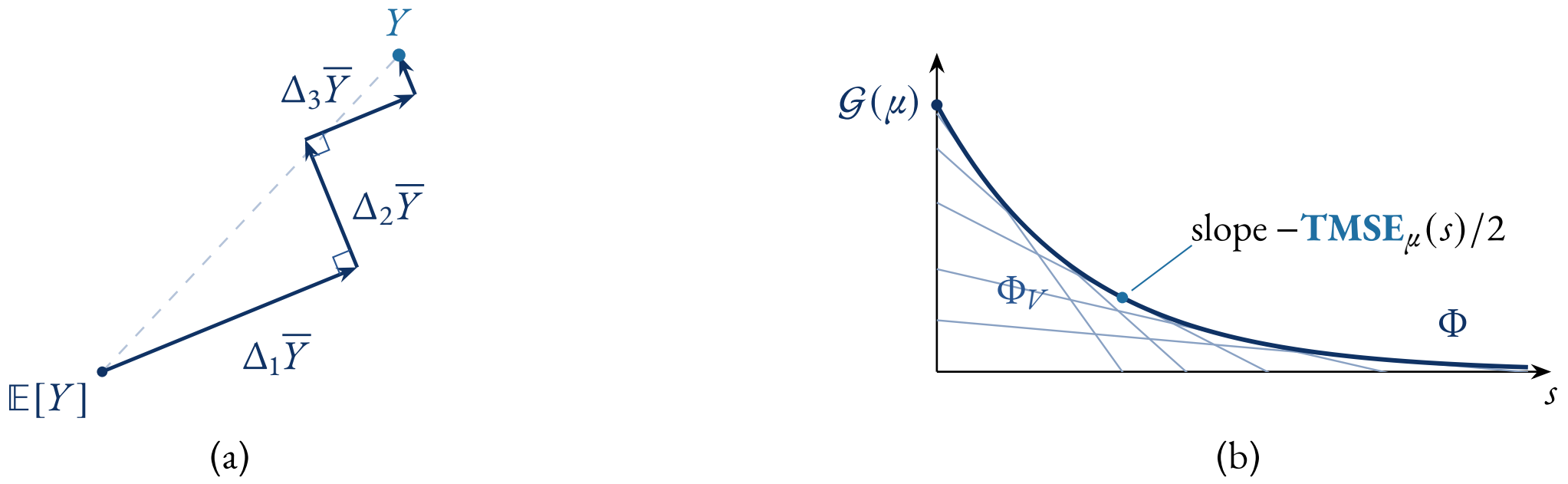

\paragraph{The upper bound.} In the usual proof, the upper bound follows directly from generic chaining, and the lower bound is the harder step \citep[see][Chapter 8]{vershynin2018high}. In the Bayesian proofs, the situation is the opposite: the estimation problem gives the lower bound directly, and the upper bound, when it is stated, goes through chaining or a comparison with Gaussian processes (Section~\ref{sec:zadik}). Here, the estimation problem gives both. To prove $\Sfun(\mu) \le \sqrt 2\,\Mfun(\mu)$ (Theorem~\ref{thm:upper}), we reveal $Y$ level by level (Figure~\ref{fig:ideas}(a)), through the posterior means $\bY_s = \E[Y \mid W_s]$ and $\bX_s = \E[X \mid W_s]$, with $Z$ independent of $(X, Y)$. For two levels $u < s$, an observation at the level $u$ is an observation at the level $s$, rescaled and added to an independent Gaussian noise (Section~\ref{sec:two}). In this coupling, $W_s$ contains all the information of $W_u$, and the increments of the two posterior means between the levels $u$ and $s$ are orthogonal to the functions of $W_u$. One Brownian motion couples in this way all the levels of a grid $0 = s_0 < s_1 < \cdots$ tending to infinity. Let $\Delta_j\bY$ and $\Delta_j\bX$ be the increments between $s_{j-1}$ and $s_j$, with $\bY_0 = \E[Y]$ and $\bX_0 = 0$. Since $X$ is centred and $\bY_s$ tends to $Y$, this orthogonality gives
\begin{align*}
    \E\left[\langle X, Y\rangle\right] = \sum_{j \ge 1} \E\left[\langle \Delta_j\bX, \Delta_j\bY\rangle\right] \le \sum_{j \ge 1} \bigl(\E\left[\norm{\Delta_j\bX}^2\right]\;\E\left[\norm{\Delta_j\bY}^2\right]\bigr)^{1/2} .
\end{align*}
The increments of $\bY_s$ are measured by the decrease of the Bayes risk, and those of $\bX_s$ by the mutual information $\mi{X}{W_s}$. Indeed, an observation that carries little information about a sub-Gaussian vector predicts little of it (Lemma~\ref{lem:entropy}, a version of the decoupling inequality of \citet{russo2020how} and \citet{xu2017information}). Since $W_s$ depends on $X$ only through $Y$, the information $\mi{X}{W_s}$ is at most $\mi{Y}{W_s}$, hence at most $\int_0^s u\,\mmse_\mu(u)\,\diff u$, by Lemma~\ref{lem:increment}, one inequality of the identity of \citet{guo2005mutual}. The inequality of Cauchy and Schwarz over the levels, with the weights $s_j$ and $1/s_j$, bounds the last sum by
\begin{align*}
    \Bigl(\sum_{j \ge 1} s_j\,\E\left[\norm{\Delta_j\bY}^2\right]\Bigr)^{1/2}\,\Bigl(\sum_{j \ge 1} \frac{\E\left[\norm{\Delta_j\bX}^2\right]}{s_j}\Bigr)^{1/2} ,
\end{align*}
and, as the grid becomes finer, the two sums are at most $\Mfun(\mu)$ and $2\,\Mfun(\mu)$ in the limit, which gives $\sqrt 2\,\Mfun(\mu)$. Applied once to the pair $(X, Y)$, the decoupling inequality gives only $\E[\langle X, Y\rangle] \le \sqrt{2\,\mmse_\mu(0)\,\log n}$ for a prior on $n$ points, a bound at one scale. The chaining bounds of \citet{asadi2018chaining} apply it along a sequence of partitions, through the triangle inequality; here, the posterior means take the place of the chain, and orthogonality that of the triangle inequality (Section~\ref{sec:upper}).

\paragraph{The lower bound.} To prove $\Mfun(\mu) \le 2\,\Gfun(\mu)$, we write $\Gfun(\mu)$ as half an integrated risk (Theorem~\ref{thm:area}): we follow the largest correlation of a vector of law $\mu$ with the observation $W_s$. At the level zero it is $\Gfun(\mu)$, since $W_0 = Z$. At every level it is attained by a function of the observation \citep{brenier1991polar}, an estimator of $Y$ with the law $\mu$ that we call the transport estimator. For $V \sim \mu$, the correlation of $V$ with $W_s$ minus $s\,\E[\norm{Y}^2]$ is $\Phi_V(s) = \E[\langle V - Y, Z\rangle] - s\,\E[\norm{V - Y}^2]/2$, an affine function of $s$, and the largest correlation minus $s\,\E[\norm{Y}^2]$ is their supremum $\Phi(s)$ (Figure~\ref{fig:ideas}(b)). It tends to zero, and its slope at the level $s$ is $-\tmse_\mu(s)/2$, where $\tmse_\mu(s)$ is the risk of this estimator (Section~\ref{sec:area}). Since the Bayes risk is the smallest risk,
\begin{align*}
    \Mfun(\mu) = \int_0^\infty \mmse_\mu(s)\,\diff s \le \int_0^\infty \tmse_\mu(s)\,\diff s = 2\,\Gfun(\mu) .
\end{align*}

\subsection{Consequences}
\label{sec:contributions}

\paragraph{Gaussian width and processes.} For a nonempty finite set $\cT \subset \R^d$, the largest value of $\Gfun(\mu)$ over the priors on $\cT$ is the expected maximum $\E[\max_{t \in \cT} \langle t, G\rangle]$ \citep{vanhandel2025subgaussian}, the \keyterm{Gaussian width} of $\cT$ \citep[Chapter 7]{vershynin2018high}. Let $\Mfun(\cT)$ be the largest integrated Bayes risk over the priors on $\cT$, the functional of \citet{zadik2026majorizing}; a prior that attains it is least favourable for the Bayes risk integrated over the levels. By Theorem~\ref{thm:main} (Corollary~\ref{cor:width}),
\begin{align*}
    \frac12\,\Mfun(\cT) \;\le\; \E\left[\max_{t \in \cT}\,\langle t, G\rangle\right] \;\le\; \sqrt 2\;\Mfun(\cT),
\end{align*}
and the lower bound is the one of \citet{zadik2026majorizing}. The largest integrated Bayes risk $\Mfun(\cT)$ thus plays, on both sides and with explicit factors, the role of the functional of the majorizing measure theorem. Like this functional, it lies, up to universal factors, between the minoration of Sudakov \citep[Chapter 2]{talagrand2021upper} and the entropy bound of \citet{dudley1967sizes} for this expected maximum. For centred processes $(X_t)_{t \in \cT}$ with sub-Gaussian increments in the sense of \eqref{eq:increments} of Section~\ref{sec:process}, not necessarily linear in their index, the comparison holds with the constant $2e \approx 5.437$ (Theorem~\ref{thm:process}). Under the tail bound on the increments of \citet[Theorem 1.3]{vanhandel2025subgaussian}, it holds with $2e\,\tau \approx 10.20$, for the factor $\tau$ of \eqref{eq:tau} (Corollary~\ref{cor:processtails}).

\paragraph{Information.} Write $\sigma = 1/s$ for the noise level, so that $W_s/s = Y + \sigma Z$, and $\mib{Y}{Y + \sigma Z}$ for the mutual information between $Y$ and this observation (Section~\ref{sec:reminders}). With the identity of \citet{guo2005mutual}, Theorem~\ref{thm:main} gives (Corollary~\ref{cor:infodesc})
\begin{align*}
    \frac12\int_0^\infty \mib{Y}{Y + \sigma Z}\,\diff\sigma
    \;\le\; \Gfun(\mu) \;\le\; \Sfun(\mu) \;\le\;
    \sqrt 2\int_0^\infty \mib{Y}{Y + \sigma Z}\,\diff\sigma .
\end{align*}

\subsection{Links with the literature}
\label{sec:related-intro}
\label{sec:related}

\paragraph{Proofs of the comparison theorem.} \Citet{vanhandel2025subgaussian} deduces \eqref{eq:vh} by duality from the comparison of \citet[Corollary 2]{liu2025lifting} for the value of a process at a random index with a prescribed law. The lifting argument of \citet{liu2025lifting} and the tensorisation argument of \citet{song2026short}, inspired by the tensor power argument of \citet{song2026sum}, use many independent copies of the vectors, whose number tends to infinity. In our proof, the signal levels take the place of the copies: one vector is observed at all levels.

\paragraph{Bayesian proofs.}
\label{sec:zadik}
\Citet{chu2026majorizing} gave an information-theoretic proof of the majorizing measure theorem by multiscale codes, and the Bayesian proofs use estimation in noise instead. \Citet{zadik2026majorizing} proves the lower bound of the majorizing measure theorem for a finite subset $\cT$ of a Euclidean space, and writes the expected supremum as half the integrated risk of the maximum likelihood estimator in Gaussian noise (Proposition 2.3 there, recalled in Section~\ref{sec:area}). Since the posterior mean has a smaller risk, it remains to bound the integrated Bayes risk from below. There, through the identity of \citet{guo2005mutual}, it is bounded from below by the rate-distortion integral of \citet{liu2025lifting}, recalled in Section~\ref{sec:fernique}. By a duality of \citet{liu2025lifting}, the largest such integral over the priors on $\cT$ is at least a universal multiple of the functional of the majorizing measure theorem minus a multiple of the diameter, and \citet{zadik2026majorizing} bounds the diameter by a multiple of the expected supremum. \Citet{liuzadik2026bayesian} prove the Bernoulli theorem of \citet{bednorzlatala2014} in the same way, with estimation in Cauchy noise. Their prescribed-law theorem \citep[Theorem 2.1]{liuzadik2026bayesian} is two-sided. With their Proposition 4.3, which bounds the rate-distortion integral by the integrated risk in Cauchy noise, this theorem bounds the largest expected value of a Bernoulli process at an index with a prescribed law from above by a universal multiple of an integrated Bayes risk; the proof goes through a comparison with Gaussian processes and a multiscale decomposition. In \eqref{eq:chain}, one integrated Bayes risk in Gaussian noise bounds both correlations, for every prior and with the factors $1/2$ and $\sqrt 2$, and the upper bound needs no comparison with Gaussian processes: the posterior means, at all the levels, take the place of the multiscale decomposition. Sections~\ref{sec:fernique} and~\ref{sec:width} compare Theorem~\ref{thm:upper} with the bound that follows from the results of \citet{liu2025lifting} and \citet{zadik2026majorizing} for a prior with a finite support, and with the bound of \citet{pathak2026width} by the minimax risk.

\paragraph{Descriptions and identities.} \Citet[Theorems 1 and 3]{liu2025lifting} characterises the functional of Fernique by a rate-distortion integral, up to universal factors, and Corollary~\ref{cor:infodesc} bounds it above and below by an integrated mutual information, with explicit factors (Section~\ref{sec:fernique}). Theorem~\ref{thm:area} is the counterpart, for a prescribed law, of the identities for sets of \citet[Proposition 2.3]{zadik2026majorizing}, with the maximum likelihood estimator on a finite set, and of \citet[Theorem 2.2]{pathak2026width}, with the least squares estimator on a convex set and a general law of the noise. To our knowledge, it is the first identity that writes the functional of Fernique of a prescribed law as an integrated risk. It holds for every prior, without a density or a finite support, and its estimator is the transport map of \citet{brenier1991polar} onto the prior. It extends to $\Cfun(\mu, \nu)$ in place of $\Gfun(\mu)$ for every law $\nu$ of the noise in $\Ptwo(\R^d)$ with a density and mean zero (Proposition~\ref{prop:noise} in Appendix~\ref{app:area}). The bound $\Mfun(\mu) \le 2\,\Gfun(\mu)$ that it gives is, prior by prior, at least as sharp as the one that follows from the identity of \citet{zadik2026majorizing} (Section~\ref{sec:area}).

\paragraph{Constants and applications.} The usual proof gives a universal constant that is not specified \citep[Chapter 2]{talagrand2021upper}, and the constants of the lifting argument give the estimate $10\,368$ for \eqref{eq:vh}, if their normalisations match (Section~\ref{sec:constant}). In dimension one, \citet{zhang2026sharpmgf} and \citet{davispower2026sharp} found the best constants under \eqref{eq:subg} and \eqref{eq:tails} respectively, and \citet{zhang2026sharpmgf} showed that the best constant depends on the dimension. \Citet{khribch2026subgamma} study the convex-order comparison under Bernstein moment bounds. \Citet[Corollary 1.2]{hua2026talagrand} combine the comparison of \citet{vanhandel2025subgaussian} with their Theorem 1.1: every centred vector that satisfies \eqref{eq:tails}, divided by a universal constant, has the law of a sum of three standard Gaussian vectors, not necessarily jointly Gaussian. With their Theorem 1.1, Theorem~\ref{thm:main} makes this constant explicit: $2\sqrt 2$ for $\SG_d$, and $2\sqrt 2\,\tau \approx 5.31$ under \eqref{eq:tails}, with the factor $\tau$ of \eqref{eq:tau} (Corollary~\ref{cor:strassen}).

\paragraph{Outline of the paper.} Section~\ref{sec:reminders} recalls the tools, and Section~\ref{sec:setting} studies the estimation problem \eqref{eq:channel}. Sections~\ref{sec:upper} and~\ref{sec:area} prove the right and the left inequalities of \eqref{eq:chain}, Theorems~\ref{thm:upper} and~\ref{thm:area}, and Section~\ref{sec:consequences} completes the proof of Theorem~\ref{thm:main} and gives its consequences for the best constant, the Gaussian width and processes with sub-Gaussian increments. In Sections~\ref{sec:upper} to~\ref{sec:consequences}, each result is followed by its links with the literature. Section~\ref{sec:discussion} discusses open questions. The appendices contain the other proofs and further results: the strict inequalities in \eqref{eq:chain}, lower bounds on the constants of Theorems~\ref{thm:upper} and~\ref{thm:process}, other laws of the noise, and the comparison of the two risks at one level.

\section{Notation and preliminaries}
\label{sec:reminders}

This section fixes the notation and gathers three tools: sub-Gaussian vectors, projections and mutual information, and optimal transport. Unless stated otherwise, $X \in \SG_d$, $Y \sim \mu$ for a prior $\mu$, and $Z \sim \gd$ is independent of $(X, Y)$, on an extension of the probability space if necessary. A bar denotes a posterior mean, as in $\bY_s = \E[Y \mid W_s]$, whose law is written $\bmu_s$; a tilde denotes a draw from a posterior law. The symbols $V$, $V_1$, $V_2$ and $V_3$ denote arbitrary random variables, and $V_1 \eqlaw V_2$ means that $V_1$ and $V_2$ have the same law. We write $\Orth$ for the set of the orthogonal $d \times d$ matrices, $\Sph$ for the unit sphere of $\R^d$, $I_d$ for the identity matrix of size $d$, and $\argmax_{t \in \cT}\varphi(t)$ for the set of the points of $\cT$ at which a function $\varphi$ is maximal.

\subsection{Sub-Gaussian vectors}
\label{sec:subg}

Let $X \in \SG_d$ and $v \in \R^d$. Letting $\lambda$ tend to zero in \eqref{eq:subg} at the points $\lambda v$ gives (Appendix~\ref{app:reminders})
\begin{align}
    \E\left[\langle v, X\rangle\right] = 0,
    \qquad
    \E\left[\langle v, X\rangle^2\right] \le \norm{v}^2,
    \qquad \text{and consequently} \qquad
    \E\left[\norm{X}^2\right] \le d .
    \label{eq:second}
\end{align}
Besides \eqref{eq:subg} itself, these are the only properties of $X$ that we use. The vector $G$ belongs to $\SG_d$, with equality in \eqref{eq:subg}, and so does a vector of independent uniform signs, since $\cosh x \le \exp(x^2/2)$.

\paragraph{Tail bounds.} We work with \eqref{eq:subg} because Lemma~\ref{lem:entropy} requires a bound on the moment generating function. Under another definition of sub-Gaussian vectors, or with a variance factor other than one in \eqref{eq:subg}, the results hold after $X$ is divided by the factor $\theta$ that turns that definition into \eqref{eq:subg}, since $X/\theta \lecx c\,G$ gives $X \lecx c\,\theta\,G$. The theorem of \citet{vanhandel2025subgaussian} assumes a centred $X$ that satisfies the tail bound
\begin{align}
    \Prob\bigl(|\langle v, X\rangle| > x\bigr) \le 2\,e^{-x^2/2}
    \qquad \text{for all } v \in \Sph \text{ and } x \ge 0 .
    \label{eq:tails}
\end{align}
For this tail bound, the best such factor is known. By the bound of Chernoff, \eqref{eq:subg} implies \eqref{eq:tails}. Conversely, let $\tau$ be the smallest number such that every centred real random variable $\zeta$ with $\Prob(|\zeta| > x) \le 2\,e^{-x^2/2}$ for every $x \ge 0$ satisfies
\begin{align}
    \E\left[e^{\lambda\zeta}\right] \le \exp\bigl(\tau^2\lambda^2/2\bigr)
    \qquad \text{for every } \lambda \in \R .
    \label{eq:tau}
\end{align}
By \citet[Proposition 7 and the discussion that follows it]{khribch2026tail}, $\tau \approx 1.877$, and an explicit centred law attains it. Since both conditions bear on projections alone, a centred vector $X$ that satisfies \eqref{eq:tails} satisfies $X/\tau \in \SG_d$, and, as the vectors $\zeta\,v$ with $v \in \Sph$ show, $\tau$ is the smallest such factor in every dimension. Corollary~\ref{cor:strassen} states the results under \eqref{eq:tails}.

\subsection{Projections and mutual information}

We use two facts about conditional expectations. For a $\sigma$-field $\cF$, let $L^2(\cF)$ be the space of the $\cF$-measurable random vectors $H \in \R^d$ with $\E[\norm{H}^2] < \infty$. For a square-integrable random vector $V$, the conditional expectation $\E[V \mid \cF]$ is the orthogonal projection of $V$ on $L^2(\cF)$: for every $H \in L^2(\cF)$,
\begin{align}
    \E\left[\langle V - \E\left[V \mid \cF\right],\, H\rangle\right] = 0,
    \qquad
    \E\left[\norm{V - H}^2\right] = \E\left[\norm{V - \E\left[V \mid \cF\right]}^2\right] + \E\left[\norm{\E\left[V \mid \cF\right] - H}^2\right] .
    \label{eq:projection-l2}
\end{align}
In particular, $\E[V \mid \cF]$ has the smallest mean squared error among the vectors of $L^2(\cF)$. If $\cF' \subset \cF$ is another $\sigma$-field, then $\E[V \mid \cF'] \in L^2(\cF)$, and \eqref{eq:projection-l2} for $H = \E[V \mid \cF']$ reads
\begin{align}
    \E\left[\norm{V - \E\left[V \mid \cF'\right]}^2\right] = \E\left[\norm{V - \E\left[V \mid \cF\right]}^2\right] + \E\left[\norm{\E\left[V \mid \cF\right] - \E\left[V \mid \cF'\right]}^2\right] .
    \label{eq:increments-l2}
\end{align}
Thus the increments of a martingale in $L^2$, such as the posterior means along the levels (Section~\ref{sec:two}), are orthogonal, and their mean squares add up.

Lemma~\ref{lem:entropy} below rests on the relative entropy of a probability measure $Q$ with respect to a probability measure $P$ on the same space, defined by
\begin{align*}
    \KL(Q \,\|\, P) =
    \begin{cases}
        \displaystyle\int \log\frac{\diff Q}{\diff P}\,\diff Q & \text{if } Q \text{ has a density with respect to } P,
        \\[8pt]
        +\infty & \text{otherwise},
    \end{cases}
\end{align*}
with natural logarithms. A Polish space is a separable space whose topology comes from a complete metric \citep[Appendix B.3]{dembo2010large}. The mutual information of random variables $V_1$ and $V_2$ with values in Polish spaces is the relative entropy of their joint law with respect to the product of their laws:
\begin{align*}
    \mi{V_1}{V_2} = \KL\bigl(P_{(V_1, V_2)} \,\big\|\, P_{V_1} \otimes P_{V_2}\bigr) \in [0, +\infty] .
\end{align*}
We separate the two variables by the symbol $\misep$, and we keep the symbol $\mid$ for conditioning. The mutual information is symmetric, and it does not change if one of the variables is replaced by its image under a one-to-one map that is measurable in both directions. We also use the four properties \ref{I:var} to \ref{I:gauss} collected in the panel.
\begin{toolboxfloat}
\begin{enumerate}[label=\textup{(I\arabic*)}, leftmargin=3.2em]
    \item \label{I:var} \toolhead{Variational formula.} If $\KL(Q \,\|\, P)$ is finite and $e^g$ is integrable with respect to $P$, then the positive part of $g$ is integrable with respect to $Q$, and
    \begin{align*}
        \int g\,\diff Q \le \KL(Q \,\|\, P) + \log\int e^{g}\,\diff P .
    \end{align*}
    \item \label{I:chain} \toolhead{Chain rule.} For three random variables,
    \begin{align*}
        \mib{V_1}{(V_2, V_3)} = \mi{V_1}{V_2} + \cmi{V_1}{V_3}{V_2} ,
    \end{align*}
    where the last term is the mean, under the law of $V_2$, of the mutual information of $V_1$ and $V_3$ under their conditional law given $V_2$. Hence $\mi{V_1}{V_2} \le \mib{V_1}{(V_2, V_3)}$, with equality if $V_3$ is independent of $(V_1, V_2)$.
    \item \label{I:dp} \toolhead{Data processing.} If $V_1$ and $V_3$ are independent given $V_2$, then $\mi{V_1}{V_3} \le \mi{V_2}{V_3}$.
    \item \label{I:gauss} \toolhead{Gaussian noise.} Let $\delta > 0$. If $V \in \R^d$ is a square-integrable random vector with covariance matrix $K$ and $N$ is a centred Gaussian vector with covariance matrix $\delta I_d$, independent of $V$, then
    \begin{align*}
        \mib{V}{\delta V + N} \le \frac{\delta}{2}\,\tr(K) .
    \end{align*}
\end{enumerate}
\end{toolboxfloat}
The bound \ref{I:var} is one inequality of the variational formula of \citet{donsker1976asymptotic}, which we use in the form of \citet[Corollary 4.15]{boucheron2013concentration}. For \ref{I:chain} and \ref{I:dp}, we refer to \citet[Theorem 3.7]{polyanskiy2025information}; \ref{I:gauss} follows from their Corollary 4.2 with a Gaussian reference law. Appendix~\ref{app:reminders} derives \ref{I:chain} to \ref{I:gauss} from the chain rule of the relative entropy.

The sub-Gaussian condition \eqref{eq:subg} gives the following inequalities between a correlation and a mutual information.

\begin{lem}[Correlation and information]
\label{lem:entropy}
Let $X \in \SG_d$, and let $V$ be a random variable defined on the same probability space.
\begin{enumerate}[label=\textup{(\roman*)}]
    \item If $V \in \R^d$ is a square-integrable random vector, then
    \begin{align}
        \E\left[\langle X, V\rangle\right] \le \sqrt{2\,\E\left[\norm{V}^2\right]\;\mi{X}{V}} .
        \label{eq:entropy}
    \end{align}
    \item If $V$ takes its values in a Polish space $\cE$, then
    \begin{align}
        \E\left[\norm{\E\left[X \mid V\right]}^2\right] \le 2\,\mi{X}{V} .
        \label{eq:projection}
    \end{align}
\end{enumerate}
\end{lem}

The bound \eqref{eq:entropy} is a version for vectors of the decoupling inequality, by which \citet{russo2020how} and \citet[Lemma 1]{xu2017information} bound the generalisation error of a learning algorithm by the mutual information between its output and the sample; see also \citet[equation (4.26)]{polyanskiy2025information}. The name refers to the comparison of the pair $(X, V)$ with a pair of independent vectors with the same laws, whose correlation is zero. For a vector $X$ with values in the unit ball, $X - \E[X] \in \SG_d$ by the lemma of Hoeffding \citep[Lemma 2.2]{boucheron2013concentration}, and \eqref{eq:projection} for $X - \E[X]$ is the inequality of \citet{tao2006szemeredi}, in the form of \citet[Corollary 7.11]{polyanskiy2025information}, and the bound of \citet[Theorem 10]{wu2012functional} on the decrease of the Bayes risk, with the factor $2$ given by its proof. Given $V = v$, the transportation lemma of \citet[Lemma 4.18]{boucheron2013concentration}, applied to $\langle u, X\rangle$ for the unit vectors $u$, gives
\begin{align*}
    \norm{\E\left[X \mid V = v\right]}^2 \le 2\,\KL(P_{X \mid V = v} \,\|\, P_X) ,
\end{align*}
and \eqref{eq:projection} also follows as the mean of this bound over $v$, by \eqref{eq:dis} in Appendix~\ref{app:reminders}. The factor $2$ cannot be improved, as \citet{polyanskiy2025information} note after their Corollary 7.11. Indeed, if $V$ is uniform on $\{0, 1\}$ and $X \in \{-1, 1\}$ satisfies $\Prob(X = 1 \mid V) = 1/2 + \varepsilon\,(2V - 1)$, then $X \in \SG_1$, $\E[\E[X \mid V]^2] = 4\,\varepsilon^2$, and the ratio of $2\,\mi{X}{V}$ to this value tends to $1$ as $\varepsilon$ tends to zero.

\begin{proof}[Proof of Lemma~\ref{lem:entropy}]
We apply the variational formula \ref{I:var} to a function of $(x, v)$ that is affine in $x$, with the gradient $\E[X \mid V = v]$. We start with (ii), and we may assume that $\mi{X}{V}$ is finite. Let $h$ be a measurable function on $\cE$ such that $h(V) = \E[X \mid V]$, which is square integrable, since $X$ is, by \eqref{eq:second}. Let $Q$ be the joint law of $(X, V)$ and $P = P_X \otimes P_V$, for which $\KL(Q \,\|\, P) = \mi{X}{V}$, and let
\begin{align*}
    g(x, v) = \langle x, h(v)\rangle - \frac{\norm{h(v)}^2}{2} .
\end{align*}
By \eqref{eq:subg} at the point $h(v)$ and the theorem of Tonelli, $\int e^{g}\,\diff P \le 1$. By \eqref{eq:projection-l2}, $\E[\langle X, h(V)\rangle] = \E[\norm{h(V)}^2]$, so that $\int g\,\diff Q = \E[\norm{h(V)}^2]/2$, and \ref{I:var} gives $\E[\norm{h(V)}^2]/2 \le \mi{X}{V}$, which is \eqref{eq:projection}.

For (i), part (ii) applies to $V$, since $\R^d$ is a Polish space, and $\langle X, V\rangle$ is integrable, since $X$ and $V$ are square integrable. By \eqref{eq:projection-l2}, applied to $X$ and the $\sigma$-field generated by $V$, the inequality of Cauchy and Schwarz and (ii),
\begin{align*}
    \E\left[\langle X, V\rangle\right] = \E\left[\langle \E\left[X \mid V\right],\, V\rangle\right] \le \Bigl(\E\left[\norm{\E\left[X \mid V\right]}^2\right]\;\E\left[\norm{V}^2\right]\Bigr)^{1/2} \le \sqrt{2\,\E\left[\norm{V}^2\right]\;\mi{X}{V}} ,
\end{align*}
which is \eqref{eq:entropy}.
\end{proof}

\subsection{Optimal transport with a quadratic cost}
\label{sec:ot}

The number $\Cfun(\mu, \nu)$ of \eqref{eq:corr} is the value of an optimal transport problem. Section~\ref{sec:area} proves the lower bound on the functional of Fernique, $\Mfun(\mu) \le 2\,\Gfun(\mu)$, by following this problem along the levels, with the observation $W_s$ in place of the Gaussian vector. We recall the facts that it uses. Since the second moments are fixed, to maximise the correlation is to minimise the quadratic cost: the Wasserstein distance $\Wtwo$ on $\Ptwo(\R^d)$ is defined by the first line of \eqref{eq:wasserstein} and satisfies the second one:
\begin{align}
    \Wtwo^2(\mu, \nu) &= \inf_{\pi \in \Pi(\mu, \nu)}\, \int \norm{y - v}^2\,\pi(\diff y, \diff v) = \inf_{Y \sim \mu,\ V \sim \nu}\, \E\left[\norm{Y - V}^2\right]
    \notag\\*
    &= \int \norm{y}^2\,\mu(\diff y) + \int \norm{v}^2\,\nu(\diff v) - 2\,\Cfun(\mu, \nu) .
    \label{eq:wasserstein}
\end{align}
The supremum in \eqref{eq:corr} is attained and, if $\nu$ has a density, it is attained by a gradient map (\citealp{brenier1991polar}; \citealp[Theorems 4.1 and 9.4]{villani2009optimal}): there is a lower semicontinuous convex function $\psi$ on $\R^d$ with values in $(-\infty, +\infty]$, differentiable $\nu$-almost everywhere, such that every vector $V$ with the law $\nu$ satisfies
\begin{align}
    \nabla\psi(V) \sim \mu
    \qquad \text{and} \qquad
    \E\left[\langle \nabla\psi(V), V\rangle\right] = \Cfun(\mu, \nu) .
    \label{eq:brenier}
\end{align}

\section{Estimation in Gaussian noise}
\label{sec:setting}

This section collects the facts on the model \eqref{eq:channel} that Sections~\ref{sec:upper} and~\ref{sec:area} use: bounds on the Bayes risk (Section~\ref{sec:risk}), two couplings of the observations (Section~\ref{sec:two}), and the bound of the information by the Bayes risk (Section~\ref{sec:info}).

We begin with the two correlations, which involve no noise.

\begin{lem}[Bounds by the covariance and by the width]
\label{lem:elementary}
Let $\mu$ be a prior, let $Y \sim \mu$, and let $\Sigma = {\E[(Y - \E[Y])(Y - \E[Y])^\top]}$ be its covariance matrix.
\begin{enumerate}[label=\textup{(\roman*)}]
    \item The two correlations satisfy
    \begin{align}
        0 \;\le\; \Gfun(\mu) \;\le\; \Sfun(\mu) \;\le\; \tr\bigl(\Sigma^{1/2}\bigr) \;\le\; \sqrt{d\;\tr(\Sigma)} ,
        \label{eq:trivial}
    \end{align}
    and $\Gfun(\mu) = \Sfun(\mu) = \tr(\Sigma^{1/2})$ if $\mu$ is a Gaussian law.
    \item Let $a > 0$, let $b \in \R^d$, let $R \in \Orth$, and let $\mu'$ be the law of $a\,R\,Y + b$. Then
    \begin{align*}
        \Gfun(\mu') = a\,\Gfun(\mu),
        \qquad
        \Sfun(\mu') = a\,\Sfun(\mu) .
    \end{align*}
    \item If $\mu$ is a prior on a finite set $\cT \subset \R^d$, then
    \begin{align}
        \Gfun(\mu) \le \E\left[\max_{t \in \cT}\,\langle t, G\rangle\right],
        \label{eq:widthbound}
    \end{align}
    with equality if $\mu$ is the law of a measurable maximiser of $t \mapsto \langle t, G\rangle$ over $\cT$, for instance the first one in a fixed order.
\end{enumerate}
\end{lem}

Lemma~\ref{lem:elementary} is proved in Appendix~\ref{app:setting}. The lower bound by zero comes from an independent pair, and the bound by $\tr(\Sigma^{1/2})$ from the inequality of Cauchy and Schwarz in a basis of eigenvectors of $\Sigma$, with \eqref{eq:second}. For $\Gfun$, this bound and its case of equality are the case of a standard Gaussian vector in the result of \citet[Lemma 1 and Theorem 4]{olkin1982distance}, who determine the largest trace of the cross-covariance matrix of two random vectors with given covariance matrices \citep[see also][Proposition 1.6.5]{panaretos2020invitation}. The bound \eqref{eq:widthbound} and its case of equality are in \citet[Section 1.2]{vanhandel2025subgaussian}.

\subsection{The Bayes risk}
\label{sec:risk}

The statistician estimates $Y$ by a measurable function of $W_s$, whose risk is its mean squared error. By \eqref{eq:projection-l2}, the posterior mean $\bY_s$ has the smallest risk among these estimators, the Bayes risk $\mmse_\mu(s)$.

\begin{prop}[Properties of the Bayes risk]
\label{prop:risk}
Let $\mu$, $Y$ and $\Sigma$ be as in Lemma~\ref{lem:elementary}.
\begin{enumerate}[label=\textup{(\roman*)}]
    \item The function $\mmse_\mu$ is nonincreasing, and
    \begin{align*}
        \mmse_\mu(0) = \E\left[\norm{Y - \E\left[Y\right]}^2\right] = \tr(\Sigma),
        \qquad
        \mmse_\mu(s) \le \frac{d}{s^2} \quad \text{for } s > 0 .
    \end{align*}
    \item Let $a > 0$, let $b \in \R^d$, let $R \in \Orth$, and let $\mu'$ be the law of $a\,R\,Y + b$. Then
    \begin{align*}
        \mmse_{\mu'}(s) = a^2\,\mmse_\mu(as),
        \qquad
        \Mfun(\mu') = a\,\Mfun(\mu) .
    \end{align*}
    \item For every $s \ge 0$,
    \begin{align*}
        \mmse_\mu(s) \le \tr\bigl(\Sigma\,(I_d + s^2\Sigma)^{-1}\bigr),
        \qquad \text{and consequently} \qquad
        \Mfun(\mu) \le \frac{\pi}{2}\,\tr\bigl(\Sigma^{1/2}\bigr) .
    \end{align*}
    If $\mu$ is a Gaussian law, these two inequalities are equalities.
\end{enumerate}
\end{prop}

Proposition~\ref{prop:risk} is proved in Appendix~\ref{app:setting}, with Lemma~\ref{lem:sufficient} for the monotonicity. In dimension one, the monotonicity and the first bound of the third statement are classical \citep[Corollary 5 and Theorem 12]{wu2012functional}. By Proposition~\ref{prop:risk}(ii) and Lemma~\ref{lem:elementary}(ii), the three functionals of \eqref{eq:chain} are invariant under the maps $y \mapsto R\,y + b$ with $R \in \Orth$ and $b \in \R^d$, and positively homogeneous of degree one. The first bound of the third statement is the risk of the best affine function of the observation, so that, among the priors with a given covariance matrix, the Gaussian law has the largest integrated Bayes risk. At one level and in dimension one, the Gaussian prior is thus least favourable among the priors with a given mean and variance, and the best affine estimator is $\Gamma$-minimax \citep[Section 4.7.6, Example 29]{berger1985statistical}.

\begin{remarkbox}
\begin{example}[Gaussian prior]
\label{ex:gauss}
For a Gaussian law $\mu$ with covariance matrix $\Sigma$, the four terms of \eqref{eq:chain} are
\begin{align*}
    \frac{\pi}{4}\,\tr\bigl(\Sigma^{1/2}\bigr),
    \qquad
    \tr\bigl(\Sigma^{1/2}\bigr),
    \qquad
    \tr\bigl(\Sigma^{1/2}\bigr),
    \qquad
    \frac{\pi}{\sqrt 2}\,\tr\bigl(\Sigma^{1/2}\bigr),
\end{align*}
and, if $\Sigma \ne 0$, the ratios of the functionals are
\begin{align*}
    \frac{\Sfun(\mu)}{\Mfun(\mu)} = \frac{2}{\pi} \approx 0.637,
    \qquad
    \frac{\Mfun(\mu)}{\Gfun(\mu)} = \frac{\pi}{2} \approx 1.571 .
\end{align*}
\end{example}
\end{remarkbox}

\begin{remarkbox}
\begin{example}[Uniform sign]
\label{ex:sign}
Let $d = 1$ and let $\mu$ be the uniform law on $\{-1, 1\}$. By the case of equality in \eqref{eq:widthbound}, the sign of $G$, which has the law $\mu$, attains $\Gfun(\mu) = \E[|G|]$. Since $Y \sim \mu$ lies in $\SG_1$, by the bound $\cosh x \le e^{x^2/2}$, the pair $(Y, Y)$ attains the bound $\Sfun(\mu) \le \tr(\Sigma^{1/2}) = 1$ of \eqref{eq:trivial}. Given $W_s = w$, the points $\pm 1$ have posterior weights proportional to $e^{\pm s w}$, so that $\bY_s = \tanh(s\,W_s)$ and the conditional variance of $Y$ given $W_s$ is $1 - \tanh^2(s\,W_s)$. Integrating it against the density of $W_s$, which is $e^{-s^2/2}\cosh(s\,w)$ times the standard Gaussian density, gives $\mmse_\mu(s)$, and integrating over $s$ gives
\begin{align*}
    \Mfun(\mu) = \sqrt{2/\pi}\int_0^\infty\!\!\int_0^\infty e^{-(s^2 + w^2)/2}\sech(s\,w)\,\diff w\,\diff s .
\end{align*}
The midpoint rule, with an explicit bound on its error (Appendix~\ref{app:setting}), gives $1.0173 < \Mfun(\mu) < 1.0179$, and the four terms of \eqref{eq:chain} are
\begin{align*}
    \frac12\,\Mfun(\mu) \approx 0.509,
    \qquad
    \Gfun(\mu) = \sqrt{2/\pi} \approx 0.798,
    \qquad
    \Sfun(\mu) = 1,
    \qquad
    \sqrt 2\;\Mfun(\mu) \approx 1.439 .
\end{align*}
\end{example}
\end{remarkbox}

\subsection{Two couplings of the observations}
\label{sec:two}

The model \eqref{eq:channel} specifies the joint law of $Y$ and $W_s$ for each level $s$, and the Bayes risk depends on these laws alone. To compare levels, the observations must be defined on one probability space. We use two couplings, which differ in the dependence between the noises at different levels.

\Needspace{8\baselineskip}
\paragraph{A common noise.} The first coupling is \eqref{eq:channel} as it is written, with the same vector $Z$ for all $s$. Section~\ref{sec:area} uses it to evaluate at one level an estimator built at another.

\paragraph{Two levels.} For the second coupling, let $0 \le s' \le s$ with $s > 0$, let $W_s = s\,Y + Z$, and let $Z' \sim \gd$ be independent of $(X, Y, Z)$, on an extension of the probability space if necessary. Let
\begin{align}
    W_{s'} = \frac{s'}{s}\,W_s + \Bigl(1 - \frac{s'^2}{s^2}\Bigr)^{1/2} Z' .
    \label{eq:twolevels}
\end{align}
The vector $(s'/s)\,Z + (1 - s'^2/s^2)^{1/2} Z'$ is standard Gaussian and independent of $(X, Y)$, and $W_{s'}$ is the sum of $s'\,Y$ and of this vector, so that the triple $(X, Y, W_{s'})$ has the law of $(X, Y, s'\,Y + Z)$. The observation at the lower level is thus the one at the higher level, rescaled, plus an independent Gaussian noise: this is the incremental channel of \citet[Section II-C]{guo2005mutual}. In the language of the comparison of experiments, the experiment at the lower level is a randomisation of the one at the higher level \citep[see][Example 4.5 and Problem 4.7]{liese2008statistical}.

\begin{lem}[The higher level is sufficient]
\label{lem:sufficient}
Let $Y \in \R^d$ be a random vector and $V$ a random variable with values in a Polish space $\cE$, defined on the same probability space. Let $Z$ and $Z'$ be standard Gaussian vectors such that $(Y, V)$, $Z$ and $Z'$ are independent, let $0 \le s' \le s$ with $s > 0$, and let $W_s = s\,Y + Z$ and $W_{s'}$ be given by \eqref{eq:twolevels}. Then
\begin{align}
    \mib{V}{(W_{s'}, W_s)} = \mi{V}{W_s},
    \label{eq:sufficient-info}
\end{align}
and, if $V$ is an integrable random vector,
\begin{align}
    \E\left[V \mid W_{s'}, W_s\right] = \E\left[V \mid W_s\right] .
    \label{eq:sufficient}
\end{align}
If $Y \sim \mu$ for a prior $\mu$, then the posterior means $\bY_s = \E[Y \mid W_s]$ and $\bY_{s'} = \E[Y \mid W_{s'}]$ satisfy
\begin{align}
    \E\left[\norm{Y - \bY_s}^2\right] = \mmse_\mu(s),
    \qquad
    \E\left[\norm{\bY_s - \bY_{s'}}^2\right] = \mmse_\mu(s') - \mmse_\mu(s) .
    \label{eq:pythagoras}
\end{align}
\end{lem}

Lemma~\ref{lem:sufficient} is proved in Appendix~\ref{app:setting}: the pair $(W_{s'}, W_s)$ is a function of $W_s$ and of the noise $Z'$, which is independent of $(V, W_s)$. By \eqref{eq:pythagoras}, the decrease of the Bayes risk between two levels measures the increment of the posterior mean. We use the lemma for $V = Y$ and, in Section~\ref{sec:upper}, for $V = X$.

\paragraph{Nested observations.} The couplings \eqref{eq:twolevels} are the marginals of one process. Let $(B_r)_{r \ge 0}$ be a standard Brownian motion of $\R^d$ independent of $Y$. Given $Y$, the observations $W_s = (s^2\,Y + B_{s^2})/s$ at two levels $0 < s' < s$ have the joint Gaussian law given by \eqref{eq:twolevels}. This realisation of all the levels goes back to \citet{guo2005mutual}, who use it to compute a mutual information. It is the observation process of the stochastic localisation of \citet{eldan2013thin}, along which the posterior laws of $Y$ follow the equation of \citet{eldan2020taming}, as recalled by \citet[Section 3]{elalaoui2022information}, and the posterior means form a martingale in the level. Our proofs use two levels at a time.

\subsection{Mutual information and the Bayes risk}
\label{sec:info}

The second quantity attached to the model \eqref{eq:channel} is the mutual information between $Y$ and its observation at the level $s$,
\begin{align*}
    \Ifun_\mu(s) = \mi{Y}{W_s} = \mib{Y}{s\,Y + Z} .
\end{align*}
We recall the identity of \citet[Theorem 2]{guo2005mutual}, in the form used here: the information is determined by the Bayes risk at the lower levels, for every prior $\mu$ and every $s \ge 0$,
\begin{align}
    \Ifun_\mu(s) = \int_0^s u\;\mmse_\mu(u)\,\diff u .
    \label{eq:gsv}
\end{align}
\Citet{guo2005mutual} take the signal-to-noise ratio $s^2$ as the parameter, and show that the derivative of the information with respect to it is half of the Bayes risk, which is \eqref{eq:gsv}. Theorem~\ref{thm:main} needs only the upper bound on $\Ifun_\mu$ given by \eqref{eq:gsv}, and this bound has a short proof.

\begin{lem}[Information and Bayes risk]
\label{lem:increment}
Let $\mu$ be a prior. The function $\Ifun_\mu$ is nondecreasing, and for two levels $0 \le s' \le s$,
\begin{align}
    \Ifun_\mu(s) - \Ifun_\mu(s') \le \int_{s'}^s u\;\mmse_\mu(u)\,\diff u .
    \label{eq:gsv-upper}
\end{align}
In particular, $\Ifun_\mu(s) \le s^2\,\mmse_\mu(0)/2$. Moreover,
\begin{align}
    \int_0^\infty \mib{Y}{Y + \sigma Z}\,\diff\sigma
    = \int_0^\infty \frac{\Ifun_\mu(s)}{s^2}\,\diff s
    \le \int_0^\infty \frac{1}{s^2}\int_0^s u\;\mmse_\mu(u)\,\diff u\,\diff s
    = \Mfun(\mu) .
    \label{eq:info-upper}
\end{align}
\end{lem}

Lemma~\ref{lem:increment} is proved in Appendix~\ref{app:setting}, following \citet[Section II-C]{guo2005mutual} with the bound \ref{I:gauss} in place of their exact expansion. By the identity \eqref{eq:gsv}, the inequality of \eqref{eq:info-upper} is an equality: the integrated Bayes risk is an integrated information, with no reference to an estimator.

\begin{prop}[The integrated Bayes risk as an integrated information]
\label{prop:info}
Let $\mu$ be a prior, and let $Y \sim \mu$ and $Z \sim \gd$ be independent. Then
\begin{align*}
    \Mfun(\mu) = \int_0^\infty \mib{Y}{Y + \sigma Z}\,\diff\sigma .
\end{align*}
\end{prop}

\section{Sub-Gaussian vectors and the Bayes risk}
\label{sec:upper}

This section proves the right inequality of \eqref{eq:chain}, which plays the role of generic chaining in the usual proof: for $X \in \SG_d$ and $Y \sim \mu$ with any joint law, it bounds their correlation by a quantity that depends on the prior alone. Since $X$ is centred, the correlation does not change if $Y$ is replaced by $Y - \E[Y]$, which has the same mutual information with $X$. Lemma~\ref{lem:entropy} for $V = Y - \E[Y]$ thus gives the first inequality of
\begin{align}
    \E\left[\langle X, Y\rangle\right] \le \Bigl(2\;\mmse_\mu(0)\;\mi{X}{Y}\Bigr)^{1/2} \le \sqrt{2\;\mmse_\mu(0)\,\log n} ,
    \label{eq:onescale}
\end{align}
and the second one holds if the support of the prior has $n$ points, since $\mi{X}{Y}$ is then at most the entropy of $Y$, hence at most $\log n$. The last bound has the form of the maximal inequality for $n$ sub-Gaussian variables \citep[Theorem 2.5]{boucheron2013concentration}, with $\mmse_\mu(0)$ in place of their variance factor. Both bounds involve one scale, the variance of the prior, and the second one keeps the factor $\log n$, however close the points of the support are. The following theorem involves all the scales.

\begin{mainbox}
\begin{thm}[Sub-Gaussian vectors and the Bayes risk]
\label{thm:upper}
Let $\mu$ be a prior, let $X \in \SG_d$ and $Y \sim \mu$ have any joint law, and let $Z \sim \gd$ be independent of $(X, Y)$. Then
\begin{align}
    \E\left[\langle X, Y\rangle\right]
    \;\le\; \Bigl(2\,\Mfun(\mu)\int_0^\infty \mib{X}{Y + \sigma Z}\,\diff\sigma\Bigr)^{1/2}
    \;\le\; \sqrt 2\;\Mfun(\mu) .
    \label{eq:upper}
\end{align}
In particular,
\begin{align*}
    \Sfun(\mu) \le \sqrt 2\;\Mfun(\mu) .
\end{align*}
\end{thm}
\end{mainbox}

Theorem~\ref{thm:upper} extends the decoupling inequality from one scale, the first bound of \eqref{eq:onescale}, to all the scales of the prior: the factor $\mmse_\mu(0)$ becomes $\Mfun(\mu)$, and $\mi{X}{Y}$ becomes $\int_0^\infty \mib{X}{Y + \sigma Z}\,\diff\sigma$. The second bound of \eqref{eq:upper} follows from \eqref{eq:info-upper}, since $X$ has less information than $Y$ about $Y + \sigma Z$. The first bound is much smaller than the second one when $X$ depends weakly on $Y$. Appendix~\ref{app:upperfurther} shows that the inequality $\Sfun(\mu) \le \sqrt 2\,\Mfun(\mu)$ is strict unless $\mu$ is a point mass, that its best constant is larger than $1.035$ for $d \ge 3$, and that the method of proof cannot give less than $\sqrt 2$.

\paragraph{Decoupling inequalities and chaining.}
\label{sec:chaining}
\Citet[Theorem 4]{asadi2018chaining} combine the decoupling inequality \eqref{eq:entropy} with chaining: they bound the expectation of a process with sub-Gaussian increments at a random index $Y$ by a weighted sum, over an increasing sequence of partitions, of the square roots of the mutual information between the process and the cell that contains $Y$. \Citet[Theorem 2]{liu2025lifting} gives a bound of the same kind with the rate-distortion integral (Section~\ref{sec:fernique}). In these bounds, the successive approximations of $Y$ are points of the index set, combined through the triangle inequality along a geometric sequence of scales. In contrast, in the proof of Theorem~\ref{thm:upper}, they are the posterior means of $Y$, which need not lie in the support of the prior, but whose increments between two levels are orthogonal, so that the levels need not form a geometric sequence.

\subsection{\texorpdfstring{Proof of Theorem~\ref{thm:upper}}{Proof of Theorem 2}}
\label{sec:upperproof}
\label{app:upper}

\begin{proof}
As in Section~\ref{sec:ideas}, we compare the posterior means at two levels, add their increments along a uniform grid, apply the inequality of Cauchy and Schwarz with the weights $s$ and $1/s$, and bound $\E[\norm{\bX_s}^2]$ by twice the information. For $s \ge 0$, let
\begin{align*}
    m(s) = \mmse_\mu(s),
    \qquad
    q(s) = \E\left[\norm{\bX_s}^2\right],
    \qquad
    r(s) = \E\left[\langle X, \bY_s\rangle\right] ,
\end{align*}
where $\bX_s = \E[X \mid W_s]$ and $\bY_s = \E[Y \mid W_s]$ for a triple $(X, Y, W_s)$ with the law of $(X, Y, s\,Y + Z)$. These functions depend only on this law. Since $W_0 = Z$ is independent of $(X, Y)$ and $X$ is centred, $q(0) = r(0) = 0$, and $q(s) \le \E[\norm{X}^2] \le d$ by \eqref{eq:projection-l2} and \eqref{eq:second}.

\paragraph{Two levels.} Fix $0 \le s' < s$, let $W_s = s\,Y + Z$ and define $W_{s'}$ by \eqref{eq:twolevels}, so that the triples $(X, Y, W_{s'})$ and $(X, Y, W_s)$ have the laws that define $m$, $q$ and $r$. By Lemma~\ref{lem:sufficient} for $V = X$ and for $V = Y$, the vectors $\bX_s$ and $\bY_s$ are also the posterior means given the pair $(W_{s'}, W_s)$. Hence
\begin{align*}
    r(s) - r(s') = \E\left[\langle X,\, \bY_s - \bY_{s'}\rangle\right] = \E\left[\langle \bX_s,\, \bY_s - \bY_{s'}\rangle\right] = \E\left[\langle \bX_s - \bX_{s'},\, \bY_s - \bY_{s'}\rangle\right] .
\end{align*}
The second equality is \eqref{eq:projection-l2}, since $\bX_s = \E[X \mid W_{s'}, W_s]$ and $\bY_s - \bY_{s'}$ is a function of $(W_{s'}, W_s)$. The third one holds since $\E[\bY_s - \bY_{s'} \mid W_{s'}] = 0$ and $\bX_{s'}$ is a function of $W_{s'}$.
By \eqref{eq:increments-l2} and \eqref{eq:pythagoras}, the two increments have the mean squares $q(s) - q(s')$ and $m(s') - m(s)$. In particular, $q$ is nondecreasing, and the inequality of Cauchy and Schwarz gives
\begin{align}
    \bigl|r(s) - r(s')\bigr| \le \sqrt{\bigl(q(s) - q(s')\bigr)\,\bigl(m(s') - m(s)\bigr)} .
    \label{eq:app-q}
\end{align}

\paragraph{The grid.} Fix a step $h > 0$ and an integer $k \ge 1$, and let $s_j = j\,h$ for $0 \le j \le k$. Since $r(0) = 0$, adding \eqref{eq:app-q} over the intervals of the grid gives
\begin{align}
    \bigl|r(s_k)\bigr| \le \sum_{j=1}^k \sqrt{\bigl(q(s_j) - q(s_{j-1})\bigr)\,\bigl(m(s_{j-1}) - m(s_j)\bigr)} .
    \label{eq:app-energy}
\end{align}
We write the product under the square root as $s_j\,(m(s_{j-1}) - m(s_j))$ times $(q(s_j) - q(s_{j-1}))/s_j$, and the inequality of Cauchy and Schwarz for the sum over $j$ gives
\begin{align}
    \bigl|r(s_k)\bigr| \le \Bigl(\sum_{j=1}^k s_j\,\bigl(m(s_{j-1}) - m(s_j)\bigr)\Bigr)^{1/2}\,\Bigl(\sum_{j=1}^k \frac{q(s_j) - q(s_{j-1})}{s_j}\Bigr)^{1/2} .
    \label{eq:app-two}
\end{align}

\paragraph{Two sums.} We apply a summation by parts to both sums, with $q(s_0) = 0$. In the first one, $m(s_k) \ge 0$, and $h\,m(jh)$ is at most the integral of the nonincreasing function $m$ between $(j-1)h$ and $jh$, so that
\begin{align}
    \sum_{j=1}^k s_j\,\bigl(m(s_{j-1}) - m(s_j)\bigr)
    = h\sum_{j=0}^{k-1} m(j\,h) - s_k\,m(s_k)
    \le h\,m(0) + \Mfun(\mu) .
    \label{eq:app-first}
\end{align}
In the second one, $1/s_j - 1/s_{j+1}$ and $1/s_k$ are the integrals of $1/s^2$ over $[s_j, s_{j+1}]$ and over $[s_k, \infty)$, so that
\begin{align}
    \sum_{j=1}^k \frac{q(s_j) - q(s_{j-1})}{s_j} = \frac{q(s_k)}{s_k} + \sum_{j=1}^{k-1} q(s_j)\,\Bigl(\frac{1}{s_j} - \frac{1}{s_{j+1}}\Bigr) \le \int_0^\infty \frac{q(s)}{s^2}\,\diff s ,
    \label{eq:app-second}
\end{align}
since $q$ is nonnegative and nondecreasing.

\paragraph{The information bound.} Let $J$ be the integral of $\mib{X}{Y + \sigma Z}$ over $\sigma > 0$. By Lemma~\ref{lem:sufficient} for $V = X$ and \ref{I:chain}, $\mi{X}{W_{s'}} \le \mib{X}{(W_{s'}, W_s)} = \mi{X}{W_s}$, so that the function $s \mapsto \mi{X}{W_s}$ is nondecreasing, hence measurable. The vector $W_s/s$ has, jointly with $X$, the law of $Y + Z/s$. By \eqref{eq:projection} and the change of variable $\sigma = 1/s$,
\begin{align}
    \int_0^\infty \frac{q(s)}{s^2}\,\diff s \le 2\int_0^\infty \frac{\mi{X}{W_s}}{s^2}\,\diff s = 2\,J .
    \label{eq:app-info}
\end{align}
Since $Z$ is independent of $(X, Y)$, the vectors $X$ and $W_s$ are independent given $Y$, and \ref{I:dp} gives $\mi{X}{W_s} \le \mi{Y}{W_s} = \Ifun_\mu(s)$. By \eqref{eq:info-upper},
\begin{align}
    J \le \int_0^\infty \frac{\Ifun_\mu(s)}{s^2}\,\diff s \le \Mfun(\mu) < \infty .
    \label{eq:app-J}
\end{align}

\paragraph{The limit.} Let $h = k^{-1/2}$, so that $h$ tends to zero and $s_k = k^{1/2}$ tends to infinity with $k$. By the inequality of Cauchy and Schwarz, \eqref{eq:second} and Proposition~\ref{prop:risk}(i),
\begin{align*}
    \bigl|\E\left[\langle X, Y\rangle\right] - r(s_k)\bigr| = \bigl|\E\left[\langle X, Y - \bY_{s_k}\rangle\right]\bigr| \le \bigl(\E\left[\norm{X}^2\right]\,m(s_k)\bigr)^{1/2} \le \frac{d}{s_k} .
\end{align*}
With \eqref{eq:app-two}, \eqref{eq:app-first}, \eqref{eq:app-second} and \eqref{eq:app-info}, letting $k$ tend to infinity gives
\begin{align*}
    \bigl|\E\left[\langle X, Y\rangle\right]\bigr| \le \Bigl(\Mfun(\mu)\int_0^\infty \frac{q(s)}{s^2}\,\diff s\Bigr)^{1/2} \le \bigl(2\,\Mfun(\mu)\,J\bigr)^{1/2} ,
\end{align*}
which gives the first inequality of \eqref{eq:upper}. The second one follows from \eqref{eq:app-J}, and the supremum over the pairs $(X, Y)$ gives the bound on $\Sfun(\mu)$.
\end{proof}

\section{Gaussian vectors and the Bayes risk}
\label{sec:area}

This section proves the left inequality of \eqref{eq:chain}, which plays the role of the lower bound of the majorizing measure theorem in the usual proof, through an identity that writes $\Gfun(\mu)$ as half the integrated risk of an estimator with the law of the prior. Throughout, the observations are given by \eqref{eq:channel}, with the same noise $Z$ for all the levels. For each $s \ge 0$, the law $\nu_s$ of $W_s$ has a positive density on $\R^d$, as the convolution of a law with the Gaussian law. By \eqref{eq:brenier}, there is a convex function $\psi_s$, whose gradient is unique $\nu_s$-almost everywhere \citep[Theorem 9.4]{villani2009optimal}, such that the vector
\begin{align}
    \hY_s = \nabla\psi_s(W_s)
    \qquad \text{satisfies} \qquad
    \hY_s \sim \mu
    \quad \text{and} \quad
    \E\left[\langle \hY_s, W_s\rangle\right] = \Cfun(\mu, \nu_s) .
    \label{eq:transport}
\end{align}
We call $\hY_s$ the \keyterm{transport estimator}: among the vectors with the law of the prior, it has the largest correlation with the observation, and it is a function of the observation. Like a draw from the posterior law, it is an estimator constrained to have the law of the prior; in dimension one, it is the nondecreasing function of the observation with this law (Appendix~\ref{app:area}). Its risk is $\tmse_\mu(s) = \E[\lVert Y - \hY_s\rVert^2]$, and, at the level zero, $\E[\langle \hY_0, Z\rangle] = \Cfun(\mu, \gd) = \Gfun(\mu)$.

\begin{mainbox}
\begin{thm}[The functional of Fernique as an integrated risk]
\label{thm:area}
Let $\mu$ be a prior. For $s \ge 0$, let $\tmse_\mu(s)$ be the risk of the transport estimator $\hY_s$ of \eqref{eq:transport}, and let $\bmu_s$ be the law of the posterior mean $\bY_s$. The function $\tmse_\mu$ is nonincreasing, and
\begin{align}
    \Gfun(\mu) = \frac12\int_0^\infty \tmse_\mu(s)\,\diff s .
    \label{eq:area}
\end{align}
Moreover, for every $s \ge 0$,
\begin{align}
    \mmse_\mu(s) + \Wtwo^2\bigl(\mu,\, \bmu_s\bigr)
    \;\le\; \mmse_\mu(s) + \E\left[\norm{\hY_s - \bY_s}^2\right] = \tmse_\mu(s) .
    \label{eq:decomposition}
\end{align}
In particular,
\begin{align*}
    \Mfun(\mu) \le 2\,\Gfun(\mu) .
\end{align*}
\end{thm}
\end{mainbox}

Theorem~\ref{thm:area} is proved in Section~\ref{sec:areaproof}. By Example~\ref{ex:gauss}, the factor $2$ in its last statement cannot be replaced by a number smaller than $\pi/2$. The identity \eqref{eq:area} is the counterpart of \eqref{eq:gsv} for optimal transport: it writes a transport value against a noise as an area under a risk curve, as \eqref{eq:gsv} does for an information. Closer in form, the identity of \citet[Theorem 1]{verdu2010mismatched} writes twice a relative entropy as the integral over the signal-to-noise ratio of the excess risk of a mismatched posterior mean. By \eqref{eq:area} and \eqref{eq:decomposition}, $2\,\Gfun(\mu) - \Mfun(\mu)$ is the integral over the levels of the excess risk $\E[\norm{\hY_s - \bY_s}^2]$ of the transport estimator, but $\hY_s$ is a posterior mean under no law if $\mu$ has a finite support with at least two points: it takes finitely many values, whereas every posterior mean has a continuous version, by dominated convergence. When the prior has a density, the derivative $-\tmse_\mu(s)/2$ of $s \mapsto \Cfun(\mu, \nu_s) - s\,\E[\norm{Y}^2]$ also follows, at almost every level, from the differentiation of the Wasserstein distance along a curve of laws \citep[Theorem 23.9]{villani2009optimal}; our argument needs no density for the prior. Appendix~\ref{app:area} bounds the Bayes risk at the level $s$ by $\Gfun(\mu)/s$ and shows that $\Mfun(\mu) < 2\,\Gfun(\mu)$ unless $\mu$ is a point mass (Corollary~\ref{cor:remainder}), computes the transport estimator for the uniform sign and the standard Gaussian law (Example~\ref{ex:area}), compares it with the estimator of smallest risk with the law of the prior \citep{freirich2021theory} and with entropic optimal transport, and extends \eqref{eq:area} to other laws of the noise (Proposition~\ref{prop:noise}).

Both estimators in \eqref{eq:decomposition} are gradients of convex functions of the observation. For $s > 0$, the conditional law of $Y$ given $W_s = w$ has a density with respect to $\mu$ proportional to $y \mapsto \exp(s\langle w, y\rangle - s^2\norm{y}^2/2)$. Hence $\bY_s = \nabla\chi_s(W_s)$, where $\chi_s(w) = s^{-1}\log\int \exp(s\langle w, y\rangle - s^2\norm{y}^2/2)\,\mu(\diff y)$ is a smooth convex function, whose Hessian at $w$ is $s$ times the conditional covariance matrix of $Y$ given $W_s = w$. By \citet[Theorem 9.4]{villani2009optimal}, the pair $(\bY_s, W_s)$ is thus the optimal coupling of $\bmu_s$ and $\nu_s$, as the pair $(\hY_s, W_s)$ is the one of $\mu$ and $\nu_s$.

\paragraph{Identities for sets.} The identity \eqref{eq:area} is the counterpart, for a prescribed law, of the identity of \citet[Proposition 2.3]{zadik2026majorizing}, stated for the same model \eqref{eq:channel}. For a nonempty finite set $\cT$ and a prior $\mu$ on $\cT$, let $\hY^{\mathrm{MLE}}_s$ be the maximum likelihood estimator: the first point $t$ of $\cT$, in a fixed order, that maximises $\langle t, W_s\rangle - s\,\norm{t}^2/2$. At the level zero, where the likelihood is constant, this criterion is $\langle t, Z\rangle$. The two identities are
\begin{align*}
    \E\left[\max_{t \in \cT}\,\langle t, G\rangle\right] = \frac12\int_0^\infty \E\left[\norm{Y - \hY^{\mathrm{MLE}}_s}^2\right]\,\diff s
    \qquad \text{and} \qquad
    \Gfun(\mu) = \frac12\int_0^\infty \E\left[\norm{Y - \hY_s}^2\right]\,\diff s .
\end{align*}
In the first one, neither the estimator nor the left-hand side depends on the prior. In the second one, the estimator has the law of the prior, and the left-hand side is the functional of Fernique. The first estimator maximises a penalised correlation with the observation, and the second one the correlation $\E[\langle V, W_s\rangle]$ over the vectors $V \sim \mu$, among which the penalty $s\,\E[\norm{V}^2]/2$ is constant (Appendix~\ref{app:area}). Since the Bayes risk is at most both risks, each identity bounds $\Mfun(\mu)$, by twice the Gaussian width of $\cT$ and by $2\,\Gfun(\mu)$ respectively, and the second bound is never larger, by \eqref{eq:widthbound}. The supremum of the second bound over the priors on $\cT$ gives back the first, $\Mfun(\cT) \le 2\,\E[\max_{t \in \cT}\langle t, G\rangle]$, which is the lower bound of Corollary~\ref{cor:width}. \Citet[Theorem 2.2]{pathak2026width} prove a related identity for the least squares estimator on a convex set and a general noise.

\subsection{\texorpdfstring{Proof of Theorem~\ref{thm:area}}{Proof of Theorem 3}}
\label{sec:areaproof}

\begin{proof}
The largest correlation of a vector $V \sim \mu$ with the observation is a convex function of the level, as a supremum of affine functions, and the transport estimator gives its slope. Let $Y \sim \mu$ and $Z$ be as in \eqref{eq:channel}. For a random vector $V$ with the law $\mu$, defined on the probability space of $(Y, Z)$, and for $s \ge 0$, let
\begin{align*}
    \Phi_V(s) = \E\left[\langle V - Y,\, Z\rangle\right] - \frac{s}{2}\,\E\left[\norm{V - Y}^2\right] = \E\left[\langle V, W_s\rangle\right] - s\,\E\left[\norm{Y}^2\right] ,
\end{align*}
where the identity holds because $Z$ is centred and independent of $Y$, and $V$ and $Y$ have the same second moment. By \eqref{eq:corr} and \eqref{eq:transport}, the supremum of $\Phi_V(s)$ over these vectors is
\begin{align*}
    \Phi(s) = \Cfun(\mu, \nu_s) - s\,\E\left[\norm{Y}^2\right] ,
\end{align*}
and it is attained at $V = \hY_s$.

\paragraph{Slopes.} The function $\Phi$ is convex, as the supremum of the affine functions $\Phi_V$, and $\Phi_{\hY_s}$, whose slope is $-\tmse_\mu(s)/2$, is equal to it at the level $s$, so that $-\tmse_\mu(s)/2$ is a subgradient of $\Phi$ at $s$. Hence, for all levels $s$ and $s'$,
\begin{align*}
    \Phi(s) - \frac{s' - s}{2}\,\tmse_\mu(s) = \Phi_{\hY_s}(s') \le \Phi(s') .
\end{align*}
For $s' < s$, this inequality, and the same inequality with the roles of the two levels reversed, give
\begin{align}
    \frac{s - s'}{2}\,\tmse_\mu(s) \;\le\; \Phi(s') - \Phi(s) \;\le\; \frac{s - s'}{2}\,\tmse_\mu(s') .
    \label{eq:app-slope}
\end{align}
In particular, $\tmse_\mu(s) \le \tmse_\mu(s')$, so that the risk of the transport estimator is nonincreasing.

\paragraph{Summation.} Let $\ell > 0$ be a level, let $k \ge 1$ and let $s_j = j\,\ell/k$ for $0 \le j \le k$. Summing \eqref{eq:app-slope} over the intervals of this grid gives
\begin{align*}
    \frac{\ell}{2k}\sum_{j=1}^k \tmse_\mu(s_j) \;\le\; \Phi(0) - \Phi(\ell) \;\le\; \frac{\ell}{2k}\sum_{j=0}^{k-1} \tmse_\mu(s_j) .
\end{align*}
Both sides are Riemann sums of half of the function $\tmse_\mu$, which is nonincreasing and bounded by its value at zero, and they have the same limit as $k$ tends to infinity. Therefore, as for every convex function of one variable \citep[Theorem 24.2]{rockafellar1970convex}, the increment of $\Phi$ is the integral of its subgradients:
\begin{align}
    \Phi(0) - \Phi(\ell) = \frac12\int_0^\ell \tmse_\mu(s)\,\diff s .
    \label{eq:app-phi}
\end{align}

\paragraph{The two ends.} At the level zero, $\nu_0$ is the standard Gaussian law, and $\Phi(0) = \Cfun(\mu, \gd) = \Gfun(\mu)$. At the level $\ell$, the vector $V = Y$ gives $\Phi(\ell) \ge 0$. Since $\langle x, z\rangle - \ell\,\norm{x}^2/2$ is at most $\norm{z}^2/(2\ell)$ for all $x, z \in \R^d$, every function $\Phi_V$ satisfies $\Phi_V(\ell) \le \E[\norm{Z}^2]/(2\ell)$, so that
\begin{align*}
    0 \le \Phi(\ell) \le \frac{d}{2\,\ell} .
\end{align*}
Letting $\ell$ tend to infinity in \eqref{eq:app-phi} gives \eqref{eq:area}.

\paragraph{The decomposition.} Let $s \ge 0$. The transport estimator $\hY_s$ is a square-integrable function of $W_s$, and the identity \eqref{eq:projection-l2} for $H = \hY_s$ gives
\begin{align*}
    \tmse_\mu(s) = \E\left[\norm{Y - \bY_s}^2\right] + \E\left[\norm{\bY_s - \hY_s}^2\right] = \mmse_\mu(s) + \E\left[\norm{\hY_s - \bY_s}^2\right] .
\end{align*}
The pair $(\hY_s, \bY_s)$ has the marginal laws $\mu$ and $\bmu_s$, so that the last term is at least $\Wtwo^2(\mu, \bmu_s)$ by \eqref{eq:wasserstein}. This proves \eqref{eq:decomposition}. Finally, $\mmse_\mu \le \tmse_\mu$ and \eqref{eq:area} give $\Mfun(\mu) \le 2\,\Gfun(\mu)$.
\end{proof}

\section{The comparison theorem and its consequences}
\label{sec:consequences}

This section completes the proof of Theorem~\ref{thm:main} and gives its consequences for the best constant, the Gaussian width and processes with sub-Gaussian increments.

\subsection{The comparison theorem}
\label{sec:convex}

By Lemma~\ref{lem:elementary}(i) and Theorems~\ref{thm:upper} and~\ref{thm:area}, every prior $\mu$ satisfies
\begin{align*}
    \Gfun(\mu) \;\le\; \Sfun(\mu) \;\le\; 2\sqrt 2\;\Gfun(\mu) ,
\end{align*}
which is the comparison of \citet[Corollary 2]{liu2025lifting} for a prescribed law, in the case of linear processes, with the constant $2\sqrt 2$. The reduction of Section~\ref{sec:intro} turns this inequality into the comparison \eqref{eq:main-cx}.

\begin{proof}[Proof of Theorem~\ref{thm:main}]
The chain \eqref{eq:chain} is Lemma~\ref{lem:elementary}(i), Theorem~\ref{thm:upper} and the last statement of Theorem~\ref{thm:area}. Let first $f$ be the maximum of finitely many affine functions. If two of them have the same linear part, the one with the smaller constant can be removed without changing $f$, so that $f$ has the form of the reduction of Section~\ref{sec:intro}. The chain of this reduction, with $c = 2\sqrt 2$ and the bound $\Sfun(\mu) \le 2\sqrt 2\,\Gfun(\mu)$, gives $\E[f(X)] \le \E[f(2\sqrt 2\,G)]$. Let now $f$ be a convex function on $\R^d$. Since $f$ is continuous and its subgradients are bounded on bounded sets \citep[Theorem 24.7]{rockafellar1970convex}, it is the supremum of the affine functions $x \mapsto f(q) + \langle g_q, x - q\rangle$, where $q$ runs over the points with rational coordinates and $g_q$ is a subgradient of $f$ at $q$. Let $f_k$ be the maximum of the first $k$ of them. The sequence $(f_k)$ is nondecreasing and converges to $f$, and the variables $f_1(X)$ and $f_1(2\sqrt 2\,G)$ are integrable. By monotone convergence and the case of finitely many affine functions,
\begin{align*}
    \E\left[f(X)\right] &= \lim_{k \to \infty} \E\left[f_k(X)\right] \le \lim_{k \to \infty}\,\E\left[f_k\bigl(2\sqrt 2\,G\bigr)\right] = \E\left[f\bigl(2\sqrt 2\,G\bigr)\right] .
    \qedhere
\end{align*}
\end{proof}

Theorem~\ref{thm:main} has the following direct consequences.

\begin{cor}[Posterior means, sums of Gaussian vectors and tail bounds]
\label{cor:strassen}
Let $X \in \R^d$ be a random vector.
\begin{enumerate}[label=\textup{(\roman*)}]
    \item If $X \in \SG_d$, then there is a probability space with a vector $X' \eqlaw X$ and a standard Gaussian vector $G'$ such that
    \begin{align*}
        X' = 2\sqrt 2\;\E\left[G' \mid X'\right] .
    \end{align*}
    \item If $X \in \SG_d$, then there are, on some probability space, standard Gaussian vectors $G_1, G_2, G_3 \in \R^d$, not necessarily jointly Gaussian, such that
    \begin{align*}
        X \eqlaw 2\sqrt 2\,\bigl(G_1 + G_2 + G_3\bigr) .
    \end{align*}
    \item If $X$ is centred and satisfies the tail bound \eqref{eq:tails}, then
    \begin{align*}
        X \lecx 2\sqrt 2\,\tau\,G,
        \qquad
        2\sqrt 2\,\tau \approx 5.31,
    \end{align*}
    where $\tau \approx 1.877$ is the factor of \eqref{eq:tau}, and the conclusion of (ii) holds with $2\sqrt 2\,\tau$ in place of $2\sqrt 2$.
\end{enumerate}
\end{cor}

Corollary~\ref{cor:strassen} is proved in Appendix~\ref{app:consequences}. Its first statement is Theorem~\ref{thm:main} in the form given by the theorem of Strassen: up to the factor $2\sqrt 2$, a sub-Gaussian vector is a posterior mean of a standard Gaussian vector. \Citet[Corollary 1.2]{vanhandel2025subgaussian} states this form with a universal constant, under the tail bound \eqref{eq:tails}, and \citet[Subsection 2.4.2]{song2026sum} sees sub-Gaussian vectors as essentially the convex hull of Gaussian vectors, up to a universal factor. The second statement is Theorem~\ref{thm:main} combined with \citet[Theorem 1.1]{hua2026talagrand}, by which every random vector dominated by $G$ in the convex order has the law of a sum of three standard Gaussian vectors. The third statement follows from Theorem~\ref{thm:main} and the second statement, applied to $X/\tau$, which lies in $\SG_d$ by \eqref{eq:tau}. Remark~\ref{rem:elementary} (Appendix~\ref{app:reminders}) derives by an elementary argument a slightly larger factor than $\tau$.

With Proposition~\ref{prop:info}, the chain \eqref{eq:chain} reads as follows.

\begin{cor}[The functional of Fernique as an integrated information]
\label{cor:infodesc}
Let $\mu$ be a prior, and let $Y \sim \mu$ and $Z \sim \gd$ be independent. Then
\begin{align}
    \frac12\int_0^\infty \mib{Y}{Y + \sigma Z}\,\diff\sigma
    \;\le\; \Gfun(\mu) \;\le\; \Sfun(\mu) \;\le\;
    \sqrt 2\int_0^\infty \mib{Y}{Y + \sigma Z}\,\diff\sigma .
    \label{eq:ours}
\end{align}
\end{cor}

Corollary~\ref{cor:infodesc} describes the functional of Fernique by information alone, with explicit factors.

\paragraph{Descriptions of the functional of Fernique.}
\label{sec:fernique}
\Citet{talagrand1987regularity} characterised $\Gfun(\mu)$, up to universal factors, by a geometric functional, as mentioned at the end of \citet[Section 3.5]{talagrand2021upper} and recalled by \citet{vanhandel2025subgaussian}. A second description is due to \citet{liu2025lifting}. For a prior $\mu$ with a finite support and $\sigma \ge 0$, let
\begin{align*}
    \mathcal{R}_\mu(\sigma) = \inf_{\substack{Y \sim \mu,\ Y' \sim \mu\\ \E\left[\norm{Y - Y'}^2\right] \le \sigma^2}}\, \mi{Y}{Y'}
\end{align*}
be the smallest information that a vector with the law $\mu$ must share with $Y$ to be within the distance $\sigma$ of it in mean square. This is the function $i_\mu$ of \citet[Section 2.2]{liu2025lifting}; the rate-distortion function $r_\mu$ of the same paper leaves the law of the second vector free and satisfies $r_\mu(\sigma) \le i_\mu(\sigma) \le r_\mu(\sigma/2)$, so that the integrals of their square roots differ by a factor of at most $2$. Theorems 1 and 3 of \citet{liu2025lifting} bound the two correlations by the integral of the square root of $\mathcal{R}_\mu$, the rate-distortion integral:
\begin{align}
    \frac{1}{C_{\textup{F}}}\int_0^\infty \sqrt{\mathcal{R}_\mu(\sigma)}\;\diff\sigma
    \;\le\; \Gfun(\mu) \;\le\; \Sfun(\mu) \;\le\;
    2\,C_{\textup{D}}\int_0^\infty \sqrt{\mathcal{R}_\mu(\sigma)}\;\diff\sigma .
    \label{eq:liu}
\end{align}
Here $C_{\textup{D}}$ is the universal constant of the entropy bound of Dudley, and $C_{\textup{F}}$ that of its converse for stationary Gaussian processes, whose available estimate, $432$, is due to \citet{maurey2024fifty}, as recalled by \citet{liu2025lifting}. The descriptions \eqref{eq:liu} and \eqref{eq:ours} have the same form, an information integrated over a scale $\sigma$. In \eqref{eq:liu}, the information is an infimum over all the vectors within the distance $\sigma$, and its square root is integrated; in \eqref{eq:ours}, it is the information between $Y$ and $Y + \sigma Z$, with no infimum and no square root. The ratio of the outer factors is $2\sqrt 2$, in place of $2\,C_{\textup{D}}\,C_{\textup{F}}$.

\paragraph{Comparison with the lifting argument.} For a prior with a finite support, Lemmas 2.5 and 2.6 of \citet{zadik2026majorizing}, the main step of the proof there of the lower bound of the majorizing measure theorem, give the first inequality below. The upper bound of \eqref{eq:liu}, proved through the lifting argument and the bound of Dudley, then gives the second:
\begin{align*}
    \int_0^\infty \sqrt{\mathcal{R}_\mu(\sigma)}\;\diff\sigma \le \Mfun(\mu),
    \qquad
    \Sfun(\mu) \le 2\,C_{\textup{D}}\,\Mfun(\mu) .
\end{align*}
Theorem~\ref{thm:upper} gives the factor $\sqrt 2$ for every prior, with neither the lifting argument nor the bound of Dudley. With Theorem~\ref{thm:area}, the first inequality also gives the left inequality of \eqref{eq:liu} with $C_{\textup{F}} = 2$.

\subsection{Bounds on the best constant}
\label{sec:best}

In \eqref{eq:kappa}, the reduction of Section~\ref{sec:intro} gives the upper bound on $\bestc{d}$, and the theorem of Strassen the lower bound (Appendix~\ref{app:consequences}). \Citet{zhang2026sharpmgf} denotes the best constant \eqref{eq:bestc} by $c_{\mathrm{mgf}}(d)$ and shows that $\bestc{1} = \sqrt{\pi/2} \approx 1.253$ (Theorem 1 there), that the constant is nondecreasing in $d$ (Remark 4 and Lemma 13) and that $\bestc{2} > \bestc{1}$ (Theorem 2 and Remark 3), with the uniform law on the extreme points of a regular simplex. Theorem~\ref{thm:main} bounds $\bestc{d}$ from above in every dimension. For a lower bound, it suffices to exhibit one vector of $\SG_d$ and one convex function. Independent coordinates do not raise the constant: if the coordinates of $X \in \SG_d$ are independent, each lies in $\SG_1$, and, by $\bestc{1} = \sqrt{\pi/2}$ and the theorem of Strassen, each coordinate can be coupled with $\sqrt{\pi/2}$ times a standard Gaussian variable, independently of the others, so that $\E[\sqrt{\pi/2}\,G \mid X] = X$ and $X \lecx \sqrt{\pi/2}\,G$. For uniform signs, this is the comparison of Rademacher and Gaussian averages of \citet[equation (4.8)]{ledoux1991probability}. The lower bounds on $\bestc{d}$ thus come from dependent coordinates. Moreover, Lipschitz images of a Gaussian vector satisfy the comparison with a constant smaller than $2\sqrt 2$. If $F \colon \R^n \to \R^d$ is $1$-Lipschitz for the Euclidean norms and $Z'$ is a standard Gaussian vector of $\R^n$, then $X = F(Z') - \E[F(Z')]$ lies in $\SG_d$, by the Gaussian concentration of the $1$-Lipschitz functions $\langle u, F\rangle$ with $\norm{u} = 1$ \citep[Theorem 5.5]{boucheron2013concentration}. The interpolation of Maurey and Pisier \citep[Theorem 2.1.17]{gine2016mathematical}, whose proof applies without change to the convex functions on $\R^d$, then gives $X \lecx (\pi/2)\,G$, since the Jacobian matrix of $F$ has an operator norm at most $1$ almost everywhere. The following proposition uses the extreme points of the cross-polytope and, with $n = 4$, gives in every dimension $d \ge 4$ a larger value than the simplex.

\begin{prop}[A lower bound from the cross-polytope]
\label{prop:cross}
Let $n \ge 1$ and let $(e_1, \dots, e_n)$ be the canonical basis of $\R^n$. Let $V$ be a random vector with the uniform law $\mu_n$ on the $2n$ points $\pm e_1, \dots, \pm e_n$. For $a > 0$, we have $a\,V \in \SG_n$ if and only if $a \le a_n$, where
\begin{align*}
    a_n^2 = \inf_{\lambda > 0}\; \frac{\lambda^2}{2\,\log\bigl(1 + (\cosh\lambda - 1)/n\bigr)} .
\end{align*}
Consequently, if $G_1, \dots, G_n$ are independent standard Gaussian variables, then
\begin{align*}
    \frac{a_n}{\E\left[\max_{i \le n} |G_i|\right]} \;\le\; \bestc{d}
    \qquad \text{for every } d \ge n .
\end{align*}
\end{prop}

Proposition~\ref{prop:cross} is proved in Appendix~\ref{app:consequences}, with the convex function $x \mapsto \max_{i \le n} |x_i|$. For $n = 1$, the ratio is $\sqrt{\pi/2}$, the value of $\bestc{1}$, and for $n = 4$, where the infimum defining $a_4$ is attained and the expected maximum has a closed form, it is larger than $1.328$. With Theorem~\ref{thm:main}, this gives the following bounds.

\begin{cor}[The best constant in dimension $d$]
\label{cor:best}
The infimum in \eqref{eq:bestc} is attained, the constant $\bestc{d}$ is nondecreasing in $d$, its value for $d = 1$ is $\sqrt{\pi/2} \approx 1.253$ \citep[Theorem 1]{zhang2026sharpmgf}, and
\begin{align*}
    1.328 \;\le\; \bestc{d} \;\le\; 2\sqrt 2 \approx 2.828
    \qquad \text{for every } d \ge 4 .
\end{align*}
\end{cor}

Corollary~\ref{cor:best} is proved in Appendix~\ref{app:consequences}.

\paragraph{The constant of the comparison theorem.}
\label{sec:constant}
The proof of \citet[Corollary 2]{liu2025lifting} gives the constant $2\,C_{\textup{D}}\,C_{\textup{F}}$ of \eqref{eq:liu} for the comparison of $\Sfun(\mu)$ with $\Gfun(\mu)$, and hence for \eqref{eq:vh}. In this product, $C_{\textup{F}}$ is at most $432$, and \citet{liu2025lifting} gives no value of $C_{\textup{D}}$. The bound of Dudley holds with the constant $12$ and packing numbers \citep[Corollary 13.2]{boucheron2013concentration}, and its proof uses, at each scale, a net of points of the index set, the form used by \citet{liu2025lifting}. If the constants $12$ and $432$ are normalised as in \eqref{eq:liu}, the method thus gives the estimate $2 \cdot 12 \cdot 432 = 10\,368$, a value produced by these constants rather than the best constant that the method allows.

\subsection{Gaussian width}
\label{sec:width}

For a nonempty finite set $\cT \subset \R^d$, we extend the three functionals to $\cT$ by taking the supremum over the priors on $\cT$:
\begin{align*}
    \Gfun(\cT) = \sup_{\mu}\,\Gfun(\mu),
    \qquad
    \Sfun(\cT) = \sup_{\mu}\,\Sfun(\mu),
    \qquad
    \Mfun(\cT) = \sup_{\mu}\,\Mfun(\mu) .
\end{align*}
The third is the functional of \citet[Section 3]{zadik2026majorizing}; its supremum is attained (Appendix~\ref{app:consequences}).

\begin{cor}[Gaussian width and integrated Bayes risk]
\label{cor:width}
For every nonempty finite set $\cT \subset \R^d$,
\begin{align}
    \Gfun(\cT) = \E\left[\max_{t \in \cT}\,\langle t, G\rangle\right],
    \qquad
    \Sfun(\cT) = \sup\Bigl\{\, \E\left[\max_{t \in \cT}\,\langle t, X\rangle\right] \,:\, X \in \SG_d \,\Bigr\},
    \label{eq:width}
\end{align}
and
\begin{align*}
    \frac12\,\Mfun(\cT) \;\le\; \Gfun(\cT) \;\le\; \Sfun(\cT) \;\le\; \sqrt 2\;\Mfun(\cT) .
\end{align*}
\end{cor}

Corollary~\ref{cor:width}, proved in Appendix~\ref{app:consequences}, adds to the lower bound of \citet{zadik2026majorizing} an upper bound with the explicit factor $\sqrt 2$, which is Theorem~\ref{thm:upper} with the Gaussian vector in place of $X$. An upper bound by an unspecified multiple of $\Mfun(\cT)$ also follows through the majorizing measure theorem (Appendix~\ref{app:consequences}).

\paragraph{The minimax risk.} \Citet[Theorem 5.1 and Corollary 5.2]{pathak2026width} bound the Gaussian width of a compact centrally symmetric convex set $\cT$ by a universal multiple of the integral over the levels of the \keyterm{minimax risk} $\mmse^\star_{\cT}(s) = \inf_{\hat t}\sup_{t \in \cT}\E[\norm{\hat t(s\,t + Z) - t}^2]$, where the infimum is over the measurable functions $\hat t$ on $\R^d$. For a finite set $\cT$, the minimax risk at a level $s$ is the largest Bayes risk of a prior on $\cT$, by the minimax theorem \citep[Theorem 28.2 and Remark 28.2]{polyanskiy2025information}, and the two integrated risks differ only in the order of a supremum and an integral:
\begin{align*}
    \Mfun(\cT) = \sup_{\mu}\int_0^\infty \mmse_\mu(s)\,\diff s
    \;\le\; \int_0^\infty \sup_{\mu}\,\mmse_\mu(s)\,\diff s
    = \int_0^\infty \mmse^\star_{\cT}(s)\,\diff s ,
\end{align*}
where the suprema are over the priors on $\cT$, and the integrand is nonincreasing in $s$, as a supremum of nonincreasing functions (Proposition~\ref{prop:risk}), hence measurable. In the second integral, the least favourable prior depends on the level: on the interval $[-1, 1]$, the uniform sign is least favourable at the level $s$ if and only if $s \le m_0$, with $m_0 \approx 1.057$ \citep{casella1981estimating}. The Gaussian width of a compact set is the supremum of those of its finite subsets, and the minimax risk does not decrease when the set grows, nor, by the randomisation of Section~\ref{sec:two} and the inequality of Jensen, when the level decreases. Corollary~\ref{cor:width} thus gives, for every compact set $\cT \subset \R^d$, convex or not,
\begin{align*}
    \E\left[\sup_{t \in \cT}\,\langle t, G\rangle\right] \le \sqrt 2\int_0^\infty \mmse^\star_{\cT}(s)\,\diff s ,
\end{align*}
which extends the bound of \citet{pathak2026width} to sets that need not be convex or symmetric, with the minimax risk of the set itself and the factor $\sqrt 2$.

\subsection{Processes with sub-Gaussian increments}
\label{sec:process}

A centred Gaussian process indexed by a finite set can be written as $(\langle t, G\rangle)_{t \in \cT}$ for points $t$ of $\R^d$. The distance between two of its variables in $L^2$ is then the Euclidean distance between their indices. Let $\cT \subset \R^d$ be finite and nonempty, and let $(X_t)_{t \in \cT}$ be integrable real random variables such that, for all $t, t' \in \cT$ and $\lambda \in \R$,
\begin{align}
    \E\left[X_t\right] = 0
    \qquad \text{and} \qquad
    \E\left[\exp\bigl(\lambda\,(X_t - X_{t'})\bigr)\right] \le \exp\bigl(\lambda^2\,\norm{t - t'}^2/2\bigr) .
    \label{eq:increments}
\end{align}
For a vector $X \in \SG_d$, the process $(\langle t, X\rangle)_{t \in \cT}$ satisfies \eqref{eq:increments}, but a process that satisfies \eqref{eq:increments} need not be linear in $t$. The posterior mean of a random index need not lie in $\cT$, and we replace it by a draw from the posterior law, as in \citet[Lemma 2.4]{zadik2026majorizing}.

\begin{mainbox}
\begin{thm}[Processes with sub-Gaussian increments]
\label{thm:process}
Let $\cT \subset \R^d$ be finite and nonempty, and let $(X_t)_{t \in \cT}$ satisfy \eqref{eq:increments}. Let $Y \in \cT$ be a random vector with law $\mu$, defined on the same probability space as the process, with any joint law. Then
\begin{align*}
    \E\left[X_Y\right] \;\le\; e\;\Mfun(\mu) \;\le\; 2e\;\Gfun(\mu) .
\end{align*}
Consequently, for all $(\beta_t)_{t \in \cT} \in \R^{\cT}$,
\begin{align*}
    \E\left[\max_{t \in \cT}\,\bigl(X_t + \beta_t\bigr)\right]
    \le \E\left[\max_{t \in \cT}\,\bigl(2e\,\langle t, G\rangle + \beta_t\bigr)\right] .
\end{align*}
\end{thm}
\end{mainbox}

Theorem~\ref{thm:process} shows that the comparison of \citet[Theorem 1.3]{vanhandel2025subgaussian} holds under the condition \eqref{eq:increments} on the increments, with the constant $2e \approx 5.437$. Its first statement is the comparison of \citet[Corollary 2]{liu2025lifting} for a prescribed law of the index, with an explicit constant. With all the numbers $\beta_t$ equal to zero, the second statement is a comparison of expected suprema, as in \citet[Theorem 2.10.11]{talagrand2021upper} under a tail condition on the increments. If $Y$ is the point of $\cT$ at which the maximum of the variables $X_t$ is attained, the first one in a fixed order of $\cT$, the first statement gives, with the functional of Section~\ref{sec:width},
\begin{align*}
    \E\left[\max_{t \in \cT}\,X_t\right] \le e\;\Mfun(\cT) .
\end{align*}

The proof of Theorem~\ref{thm:process} (Appendix~\ref{app:process}) follows the expected value $f(s) = \E[X_{\tY_s}]$ of the process at a draw $\tY_s$ from the conditional law of $Y$ given $W_s$. This function vanishes at the level zero and tends to $\E[X_Y]$ at infinity. For two levels $s' < s$ coupled by \eqref{eq:twolevels}, the draws at the two levels are, given $W_{s'}$, independent, each with the conditional law of $Y$ given $W_{s'}$, and together they carry at most the information $\Ifun_\mu(s)$ on the process. A version of Lemma~\ref{lem:entropy} for processes thus gives
\begin{align*}
    \bigl|f(s) - f(s')\bigr| \le 2\,\sqrt{\mmse_\mu(s')\;\Ifun_\mu(s)} .
\end{align*}
For a ratio $\rho > 1$, the integral of $f(s) - f(s/\rho)$ against $\diff s/s$ is $(\log\rho)\,\E[X_Y]$, and the inequality of Cauchy and Schwarz and \eqref{eq:info-upper} give
\begin{align*}
    \E\left[X_Y\right] \le \frac{2\,\sqrt\rho}{\log\rho}\;\Mfun(\mu)
    \qquad \text{for every } \rho > 1 .
\end{align*}
The ratio $\rho = e^2$ minimises this factor, which is then equal to $e$.

Under the tail condition of \citet[Theorem 1.3]{vanhandel2025subgaussian} on the increments, the factor $\tau$ of \eqref{eq:tau} gives the following version of Theorem~\ref{thm:process}.

\begin{cor}[Increments with sub-Gaussian tails]
\label{cor:processtails}
Let $\cT \subset \R^d$ be finite and nonempty, and let $(X_t)_{t \in \cT}$ be integrable and centred real random variables such that, for all $t \ne t'$ in $\cT$ and $x \ge 0$,
\begin{align*}
    \Prob\bigl(|X_t - X_{t'}| > x\bigr) \le 2\exp\Bigl(-\frac{x^2}{2\,\norm{t - t'}^2}\Bigr) .
\end{align*}
Then Theorem~\ref{thm:process} holds with $e\,\tau \approx 5.10$ and $2e\,\tau \approx 10.20$ in place of $e$ and $2e$.
\end{cor}

Corollary~\ref{cor:processtails} is proved in Appendix~\ref{app:process}.

\section{Discussion}
\label{sec:discussion}

The comparison theorem of \citet{vanhandel2025subgaussian}, with the constant $2\sqrt 2$, follows from a description of both largest correlations, prior by prior, by one integrated Bayes risk. This description rests on two properties of estimation in Gaussian noise, valid for every $d \ge 1$: the increments of the posterior means between signal levels are orthogonal and controlled by the Bayes risk, and the functional of Fernique is half the integrated risk of the transport estimator. Three questions remain: the best constants, the laws of the noise for which these properties remain valid, and the place of the estimation problem among functional inequalities.

\paragraph{The best constants.} The value of $\bestc{d}$ is not known for any $d \ge 2$. For $d \ge 4$, Corollary~\ref{cor:best} leaves a factor of less than $2.13$ between its bounds, and a computation for $n \le 10^4$ shows that no cross-polytope gives a better lower bound than the one of $\R^4$ (Appendix~\ref{app:consequences}). For $d \ge 3$, the best constant of Theorem~\ref{thm:upper} lies between $1.035$ and $\sqrt 2$, and its proof cannot give less than $\sqrt 2$. For processes, the factors $e$ and $2e$ of Theorem~\ref{thm:process} cannot be replaced by numbers smaller than $\sqrt 2$ (Remark~\ref{rem:processlower}), and whether the best constants for processes and for linear processes differ is open. On the other side of \eqref{eq:chain}, the best factor in the inequality $\Mfun(\mu) \le 2\,\Gfun(\mu)$ of Theorem~\ref{thm:area} lies between $\pi/2$ and $2$. Conversely, $\Gfun(\mu) \le \sqrt 2\,\Mfun(\mu)$ by \eqref{eq:chain}. In dimension one, the transport estimator and the posterior mean are nondecreasing functions of the observation, hence optimally coupled, so that $\tmse_\mu \le 2\,\mmse_\mu$ and $\Gfun(\mu) \le \Mfun(\mu)$, with the optimal constant $1$ (Lemma~\ref{lem:dimone}). Without a bound on the dimension, no multiple of $\mmse_\mu(s)$ bounds $\tmse_\mu(s)$ at one level (Proposition~\ref{prop:draw}), and whether $\Gfun(\mu) \le \Mfun(\mu)$ for $d \ge 2$ is open. For the best factor of Theorem~\ref{thm:area}, we propose the following conjecture.

\begin{conj}[The sharp lower bound]
\label{conj:pi}
For every $d \ge 1$, every prior $\mu \in \Ptwo(\R^d)$ satisfies $\Mfun(\mu) \le (\pi/2)\,\Gfun(\mu)$.
\end{conj}

With Theorem~\ref{thm:upper}, Conjecture~\ref{conj:pi} would give $\bestc{d} \le \pi/\sqrt 2 \approx 2.221$ in every dimension. It is an equality for every Gaussian prior (Example~\ref{ex:gauss}), and a centred Gaussian prior with an invertible covariance matrix is formally a critical point of $\Mfun - (\pi/2)\,\Gfun$ (Appendix~\ref{app:area}). In dimension one, the ratio $\Mfun(\mu)/\Gfun(\mu)$ is about $1.275$ for the uniform sign of Example~\ref{ex:sign} and tends to $1$ for the Bernoulli laws with a parameter tending to zero (Appendix~\ref{app:area}).

\paragraph{Other laws of the noise.} \Citet{zadik2026majorizing} asks how far the Bayesian arguments extend beyond the Gaussian measure, and \citet{pathak2026remark} and \citet{liuzadik2026bayesian} give lower bounds for other laws of the noise. The left inequality of \eqref{eq:chain} extends to every law $\nu \in \Ptwo(\R^d)$ of the noise with a density and mean zero. Let $Z \sim \nu$, let $\mu$ be a prior on a bounded set $\cT \subset \R^d$, and let $\Mfun^{\nu}(\mu)$ be the integrated Bayes risk in the model \eqref{eq:channel} with the noise $Z$. Proposition~\ref{prop:noise} and the bound $\langle y, Z\rangle \le \sup_{t \in \cT}\langle t, Z\rangle$ for $y \in \cT$ give
\begin{align*}
    \Mfun^{\nu}(\mu) \le 2\,\Cfun(\mu, \nu) \le 2\,\E\left[\sup_{t \in \cT}\,\langle t, Z\rangle\right] ,
\end{align*}
which refines Lemma 2 of \citet{pathak2026remark} prior by prior, since, with $\sigma = 1/s$, the integral that this lemma bounds is $\Mfun^{\nu}(\mu)$; in dimension one, $\Cfun(\mu, \nu) \le \Mfun^{\nu}(\mu)$ for a log-concave noise (Appendix~\ref{app:area}). The proof of Theorem~\ref{thm:upper} uses two properties of the Gaussian noise: an observation at a lower level is one at a higher level, rescaled, plus an independent Gaussian noise, and the information is bounded by the integrated risk. For which laws the right inequality of \eqref{eq:chain} has a counterpart is open, for instance for the vectors with independent symmetric coordinates with log-concave tails, whose largest correlation with a prescribed law of finite support is described, up to universal factors, by a rate-distortion functional \citep[Theorem 1.1]{hu2026majorizing}.

\paragraph{Functional inequalities.} The estimation problem \eqref{eq:channel} also describes functional inequalities: a log-concave prior satisfies a Poincar\'e inequality with the constant $C$ if and only if, at every level $s$, the Bayes risk of every square-integrable function of $Y$ is at least its variance divided by $1 + C s^2$ \citep[Corollary 4.1]{li2026functional}. Integrated over the levels for the coordinates of $Y$, this bounds $\Mfun(\mu)$, and hence $\Gfun(\mu)$ by Theorem~\ref{thm:area}, from below by a multiple of $\tr(\Sigma)/\sqrt C$. It remains to understand which other functional inequalities the integrated Bayes risk describes, and how they relate to the convex order.

\section*{Statement on the use of AI tools}

In earlier work, we studied the convex order under Bernstein moment bounds \citep{khribch2026subgamma} and under any bound on the tails \citep{khribch2026tail}, with explicit constants, and we were looking for such comparisons in dimension $d$. The Bayesian proof by \citet{zadik2026majorizing} of the lower bound of the majorizing measure theorem led us to seek a Bayesian proof of the comparison theorem. For the upper bound, we had the idea of decomposing the posterior means into orthogonal martingale increments over the signal levels, and of bounding the correlation of each increment with a sub-Gaussian vector by the matching increment of mutual information, which brings in the integrated Bayes risk. For the lower bound, we brought in the links with optimal transport: the identity \eqref{eq:wasserstein} between the largest correlation and the quadratic Wasserstein distance, and the transport estimator given by the map of \citet{brenier1991polar}. We also brought in the links of information with estimation in Gaussian noise and with chaining, developed by Verd\'u and coauthors \citep{guo2005mutual,verdu2010mismatched,wu2012functional,asadi2018chaining}. AI models helped us push these arguments further: they sharpened the constants, found the example of the cross-polytope (Proposition~\ref{prop:cross}) and worked out the consequences of Section~\ref{sec:consequences}. We traced every argument to its sources, gave them proper credit and wrote the paper; we take full responsibility for its content.

\section*{Acknowledgments}

The authors were supported by the French National Research Agency (ANR) through the project BACKUP (ANR-23-CE40-0018-01).

\bibliographystyle{agsm}
\bibliography{refs}

\appendix

\section{Auxiliary results}
\label{app:reminders}

This appendix states the theorem of Strassen, proves \eqref{eq:second}, compares the factor $\tau$ of \eqref{eq:tau} with an elementary one, and derives the facts of Section~\ref{sec:reminders} on mutual information.

\paragraph{The convex order.} Let $X \in \R^d$ be an integrable random vector, and let $c > 0$. We recall the theorem of \citet{strassen1965existence}, in the form of \citet[Theorem 7.A.1]{shaked2007stochastic} for the pair $(X, c\,G)$: $X \lecx c\,G$ if and only if there is a pair $(X', G')$ on one probability space such that
\begin{align}
    X' \eqlaw X,
    \qquad
    G' \sim \gd,
    \qquad
    \E\left[c\,G' \mid X'\right] = X' .
    \label{eq:strassen}
\end{align}
The vector $c\,G'$ is then the sum of $X'$ and of a noise that is centred given $X'$. The condition is sufficient by the conditional form of the inequality of Jensen.

\Needspace{7\baselineskip}
\paragraph{Sub-Gaussian vectors.} The proof of \eqref{eq:second} compares, at zero, the moment generating function of a projection with its Gaussian bound.

\begin{proof}[Proof of \eqref{eq:second}]
Fix $v \in \R^d$ and let $L(\lambda) = \E[\exp(\lambda\,\langle v, X\rangle)]$ for $\lambda \in \R$. By \eqref{eq:subg} at the points $\lambda v$, the function $\lambda \mapsto \exp(\lambda^2\norm{v}^2/2) - L(\lambda)$ is nonnegative and vanishes at zero, and $L$ is finite on $\R$, hence twice differentiable, with $L'(0) = \E[\langle v, X\rangle]$ and $L''(0) = \E[\langle v, X\rangle^2]$. The derivative of this function at zero is thus zero, and its second derivative at zero is nonnegative. This gives the first two statements of \eqref{eq:second}, and summing the second one over an orthonormal basis gives the third.
\end{proof}

\begin{remarkbox}
\begin{remark}[An elementary factor]
\label{rem:elementary}
An elementary bound on the moment generating function gives a factor slightly larger than $\tau$. Let $\zeta$ be a centred real random variable and $\lambda > 0$. Since $\E[\zeta] = 0$ and $e^y - 1 - y \le e^{|y|} - 1 - |y|$ for every $y \in \R$, an integration against the tail of $|\zeta|$ gives
\begin{align*}
    \E\left[e^{\pm\lambda\zeta}\right] \le 1 + \int_0^\infty \lambda\,\bigl(e^{\lambda x} - 1\bigr)\,\Prob\bigl(|\zeta| > x\bigr)\,\diff x .
\end{align*}
Under the tail bound in the definition of $\tau$, the conclusion of \eqref{eq:tau} thus holds with the factor $\tau_0 \approx 1.973$ given by
\begin{align*}
    \tau_0^2 = \sup_{\lambda > 0}\; \frac{2}{\lambda^2}\,\log\Bigl(1 + \int_0^\infty \lambda\,\bigl(e^{\lambda x} - 1\bigr)\,\min\bigl(1,\, 2\,e^{-x^2/2}\bigr)\,\diff x\Bigr),
\end{align*}
which is finite since the function of $\lambda$ is continuous on $(0, \infty)$, by dominated convergence, and tends to $2 + 2\log 2$ at zero and to $1$ at infinity.
\end{remark}
\end{remarkbox}

\paragraph{Relative entropy and mutual information.} For \ref{I:var}, we recall the variational formula of \citet{donsker1976asymptotic} in the form of \citet[Corollary 4.15]{boucheron2013concentration}:
\begin{align*}
    \KL(Q \,\|\, P) = \sup_{g}\, \Bigl(\int g\,\diff Q - \log\int e^{g}\,\diff P\Bigr) ,
\end{align*}
where $g$ runs over the measurable functions with $\int e^{g}\,\diff P < \infty$ and $\int |g|\,\diff Q < \infty$. If $\KL(Q \,\|\, P)$ is finite and $\int e^{g}\,\diff P < \infty$, the positive part of $g$ is integrable with respect to $Q$, by \citet[Remark 4.3]{boucheron2013concentration} applied to the density of $Q$ with respect to $P$ and to $g - \log\int e^{g}\,\diff P$, so that \ref{I:var} follows from the formula unless $\int g\,\diff Q = -\infty$. We also recall the chain rule of the relative entropy on a product $\cE_1 \times \cE_2$ of Polish spaces \citep[Theorem D.13]{dembo2010large}. Let $P$ and $Q$ be two probability measures on $\cE_1 \times \cE_2$, and let $P_1$ and $Q_1$ be the laws of the first coordinate. For $x \in \cE_1$, let $P(\cdot \mid x)$ and $Q(\cdot \mid x)$ be regular versions of the conditional laws of the second coordinate given that the first one is equal to $x$ \citep[Definition D.2 and Theorem D.3]{dembo2010large}. Then
\begin{align}
    \KL(Q \,\|\, P) = \KL(Q_1 \,\|\, P_1) + \int \KL\bigl(Q(\cdot \mid x) \,\big\|\, P(\cdot \mid x)\bigr)\,Q_1(\diff x) .
    \label{eq:chainkl}
\end{align}
For random variables $V_1$ and $V_2$, and a regular version $P_{V_2 \mid V_1 = v}$ of the conditional law of $V_2$ given $V_1 = v$, the first term of \eqref{eq:chainkl} for the joint law of $(V_1, V_2)$ and the product of the laws of $V_1$ and $V_2$ is zero, so that
\begin{align}
    \mi{V_1}{V_2} = \int \KL\bigl(P_{V_2 \mid V_1 = v} \,\big\|\, P_{V_2}\bigr)\,P_{V_1}(\diff v) .
    \label{eq:dis}
\end{align}
We derive \ref{I:chain} to \ref{I:gauss} from \eqref{eq:chainkl} and \eqref{eq:dis}.

\begin{proof}[Proof of \ref{I:chain}]
We apply \eqref{eq:chainkl} to the joint law of $(V_1, V_2, V_3)$ and to the product of the laws of $V_1$ and of $(V_2, V_3)$, with the pair $(V_1, V_2)$ as the first coordinate and $V_3$ as the second one. The first term is $\mi{V_1}{V_2}$, and, given $(V_1, V_2) = (v_1, v_2)$, the conditional laws of $V_3$ under the two measures are $P_{V_3 \mid V_1 = v_1, V_2 = v_2}$ and $P_{V_3 \mid V_2 = v_2}$. Hence
\begin{align*}
    \mib{V_1}{(V_2, V_3)} = \mi{V_1}{V_2} + \int \KL\bigl(P_{V_3 \mid V_1 = v_1, V_2 = v_2} \,\big\|\, P_{V_3 \mid V_2 = v_2}\bigr)\,P_{(V_1, V_2)}(\diff v_1, \diff v_2) .
\end{align*}
By \eqref{eq:dis} under the conditional law given $V_2 = v_2$, the last term is the mean over $v_2$ of the mutual information of $V_1$ and $V_3$ under this conditional law, which is $\cmi{V_1}{V_3}{V_2}$ by definition. It is nonnegative, and it is zero if $V_3$ is independent of $(V_1, V_2)$, since the two conditional laws are then the law of $V_3$.
\end{proof}

\paragraph{Functions of a variable.} For a measurable map $\chi$, the pair $(\chi(V_2), V_2)$ is the image of $V_2$ under a one-to-one map measurable in both directions, so that, by \ref{I:chain}, a function of a variable has at most its information:
\begin{align}
    \mib{V_1}{\chi(V_2)} \le \mib{V_1}{(\chi(V_2), V_2)} = \mi{V_1}{V_2} .
    \label{eq:function}
\end{align}

\begin{proof}[Proof of \ref{I:dp}]
By \eqref{eq:function} and by \ref{I:chain} for the variable $V_3$ and the pair $(V_2, V_1)$,
\begin{align*}
    \mi{V_1}{V_3} \le \mib{(V_2, V_1)}{V_3} = \mi{V_2}{V_3} + \cmi{V_1}{V_3}{V_2} .
\end{align*}
Since $V_1$ and $V_3$ are independent given $V_2$, the last term is zero.
\end{proof}

\begin{proof}[Proof of \ref{I:gauss}]
We compare a mutual information with a relative entropy with respect to a Gaussian reference law. Let $V' = \delta V + N$ and let $P_0$ be a probability measure on $\R^d$. We apply \eqref{eq:chainkl} to the joint law of $(V, V')$ and to $P_V \otimes P_0$, first with $V$ and then with $V'$ as the first coordinate. In the first case, the first term is zero, and the conditional laws of the second coordinate are $P_{V' \mid V = v}$ and $P_0$. In the second case, the laws of the first coordinate are $P_{V'}$ and $P_0$, and the conditional laws of the second coordinate are $P_{V \mid V' = v'}$ and $P_V$. Hence
\begin{align*}
    \KL\bigl(P_{(V, V')} \,\big\|\, P_V \otimes P_0\bigr)
    &= \int \KL\bigl(P_{V' \mid V = v} \,\big\|\, P_0\bigr)\,P_V(\diff v)
    \\
    &= \KL\bigl(P_{V'} \,\big\|\, P_0\bigr) + \int \KL\bigl(P_{V \mid V' = v'} \,\big\|\, P_V\bigr)\,P_{V'}(\diff v') .
\end{align*}
By \eqref{eq:dis}, the last integral is $\mi{V}{V'}$, so that the display above is the identity of \citet[Theorem 4.1]{polyanskiy2025information}. Since a relative entropy is nonnegative, it gives their Corollary 4.2:
\begin{align}
    \mi{V}{V'} \le \int \KL\bigl(P_{V' \mid V = v} \,\big\|\, P_0\bigr)\,P_V(\diff v)
    \qquad \text{for every probability measure } P_0 .
    \label{eq:reference}
\end{align}
The conditional law of $V'$ given $V = v$ is Gaussian, with mean $\delta v$ and covariance matrix $\delta I_d$, and we take for $P_0$ the Gaussian law with the mean $\delta\,\E[V]$ and the same covariance matrix. For $a, b \in \R^d$, the relative entropy of the Gaussian law with mean $a$ and covariance matrix $\delta I_d$ with respect to the one with mean $b$ is $\norm{a - b}^2/(2\delta)$. For $a = \delta v$ and $b = \delta\,\E[V]$, the bound \eqref{eq:reference} thus becomes
\begin{align*}
    \mi{V}{V'} &\le \frac{\delta}{2}\int \norm{v - \E\left[V\right]}^2\,P_V(\diff v) = \frac{\delta}{2}\,\tr(K) .
    \qedhere
\end{align*}
\end{proof}

\section{Proofs for Section~\ref{sec:setting}}
\label{app:setting}

This appendix proves Lemmas~\ref{lem:elementary} to~\ref{lem:increment}, Proposition~\ref{prop:risk} and the value in Example~\ref{ex:sign}, with Lemma~\ref{lem:sufficient} before the proofs that use it.

\begin{proof}[Proof of Lemma~\ref{lem:elementary}]
An independent pair $(G, Y)$ has a correlation equal to zero, so that $\Gfun(\mu) \ge 0$, and $\Gfun(\mu) \le \Sfun(\mu)$ since $G \in \SG_d$. Let $(e_1, \dots, e_d)$ be an orthonormal basis of eigenvectors of $\Sigma$, with
\begin{align*}
    \Sigma\,e_i = \omega_i^2\,e_i,
    \qquad
    \omega_i \ge 0,
    \qquad
    \tr\bigl(\Sigma^{1/2}\bigr) = \sum_{i=1}^d \omega_i .
\end{align*}
Let $X \in \SG_d$ be defined on the same probability space as $Y$. The vector $X$ is centred, and the variance of $\langle e_i, Y\rangle$ is $\omega_i^2$. The inequality of Cauchy and Schwarz and \eqref{eq:second} give
\begin{align*}
    \E\left[\langle X, Y\rangle\right] = \sum_{i=1}^d \E\left[\langle e_i, X\rangle\,\bigl\langle e_i,\, Y - \E\left[Y\right]\bigr\rangle\right]
    \le \sum_{i=1}^d \omega_i\,\Bigl(\E\left[\langle e_i, X\rangle^2\right]\Bigr)^{1/2}
    \le \tr\bigl(\Sigma^{1/2}\bigr) \le \sqrt{d\;\tr(\Sigma)} ,
\end{align*}
where the last step is the same inequality for the numbers $\omega_i$, whose squares add up to $\tr(\Sigma)$. This proves \eqref{eq:trivial}. If $\mu$ is a Gaussian law, the pair $(G, \E[Y] + \Sigma^{1/2}G)$ has the correlation $\E[\langle G, \Sigma^{1/2}G\rangle] = \tr(\Sigma^{1/2})$, so that $\tr(\Sigma^{1/2}) \le \Gfun(\mu)$, and \eqref{eq:trivial} gives the equalities of the first statement.

For (ii), let $Y' = a\,R\,Y + b$, and let $X \in \SG_d$ be defined on the same probability space as $Y$. Then $R\,X \in \SG_d$, the vector $R\,X$ is centred, and
\begin{align*}
    \E\left[\langle R\,X,\; a\,R\,Y + b\rangle\right] = a\,\E\left[\langle X, Y\rangle\right] .
\end{align*}
The transformation of the pair $(X, Y)$ into the pair $(R\,X, a\,R\,Y + b)$ is one to one between the pairs with $X \in \SG_d$ and $Y \sim \mu$ and those with $X \in \SG_d$ and $Y \sim \mu'$, and it transforms a standard Gaussian vector into a standard Gaussian vector. This gives the two identities.

For (iii), every pair $(G, Y)$ with $G \sim \gd$ and $Y \sim \mu$ satisfies, since $Y \in \cT$,
\begin{align*}
    \langle G, Y\rangle \le \max_{t \in \cT}\,\langle t, G\rangle,
    \qquad \text{with equality if } Y \in \argmax_{t \in \cT}\,\langle t, G\rangle .
\end{align*}
Taking expectations and the supremum over the pairs gives \eqref{eq:widthbound}, and a pair with $Y \in \argmax_{t \in \cT}\langle t, G\rangle$ gives its case of equality.
\end{proof}

\begin{proof}[Proof of Lemma~\ref{lem:sufficient}]
The pair $(W_{s'}, W_s)$ is a function of the pair $(W_s, Z')$, and $Z'$ is independent of $(V, W_s)$, which is a function of $(Y, V)$ and $Z$. By \eqref{eq:function} and \ref{I:chain},
\begin{align*}
    \mi{V}{W_s} \le \mib{V}{(W_{s'}, W_s)} \le \mib{V}{(W_s, Z')} = \mi{V}{W_s},
\end{align*}
which is \eqref{eq:sufficient-info}. For \eqref{eq:sufficient}, let $V$ be an integrable random vector. Since $Z'$ is independent of $(V, W_s)$, the conditional expectation of $V$ given $(W_s, Z')$ is $\E[V \mid W_s]$, and so is the one given $(W_{s'}, W_s)$, whose $\sigma$-field lies between those of $W_s$ and of $(W_s, Z')$.

The first identity of \eqref{eq:pythagoras} is the definition of the Bayes risk, and, since $(Y, W_{s'})$ has the law of $(Y, s'\,Y + Z)$, the mean squared error of $\bY_{s'}$ is $\mmse_\mu(s')$. By \eqref{eq:sufficient} for $V = Y$, the vector $\bY_s$ is the conditional expectation of $Y$ given the pair $(W_{s'}, W_s)$, and \eqref{eq:increments-l2}, for the $\sigma$-fields of $W_{s'}$ and of this pair, gives the second identity of \eqref{eq:pythagoras}.
\end{proof}

\begin{proof}[Proof of Proposition~\ref{prop:risk}]
We start with (i). At the level zero, the observation $W_0 = Z$ is independent of $Y$, so that the posterior mean is $\E[Y]$, and $\mmse_\mu(0)$ is the trace of $\Sigma$. For $s > 0$, the estimator $W_s/s = Y + Z/s$ has the mean squared error $\E[\norm{Z}^2]/s^2 = d/s^2$, and the Bayes risk is at most this value. The function $\mmse_\mu$ is nonincreasing by the second identity of \eqref{eq:pythagoras}, for the coupling \eqref{eq:twolevels}.

For (ii), let $Y' = a\,R\,Y + b$. Then
\begin{align*}
    s\,Y' + Z = R\,\bigl(as\,Y + R^{\top}Z\bigr) + s\,b,
\end{align*}
and $R^{\top}Z$ is a standard Gaussian vector independent of $Y$. Conditioning on $s\,Y' + Z$ is thus the same as conditioning on $as\,Y + R^{\top}Z$, which is an observation of $Y$ at the level $as$, and
\begin{align*}
    Y' - \E\left[Y' \mid s\,Y' + Z\right] = a\,R\,\Bigl(Y - \E\left[Y \mid as\,Y + R^{\top}Z\right]\Bigr) .
\end{align*}
Since $R$ preserves the norm,
\begin{align*}
    \mmse_{\mu'}(s) = a^2\,\mmse_\mu(as),
    \qquad
    \Mfun(\mu') = \int_0^\infty a^2\,\mmse_\mu(as)\,\diff s = a\,\Mfun(\mu) .
\end{align*}

For (iii), let $s \ge 0$. By (ii) with $a = 1$ and $b = 0$, the Bayes risk does not change if $Y$ is replaced by $R\,Y$ with $R \in \Orth$, and neither do the right-hand sides of (iii), so that we may assume that $\Sigma$ is diagonal, with the entries $\omega_1^2, \dots, \omega_d^2$ on its diagonal, where $\omega_i \ge 0$. Let $Y_i$, $Z_i$ and $W_{s,i} = s\,Y_i + Z_i$ be the coordinates of index $i$ of $Y$, $Z$ and $W_s$, and let $\alpha_i = s\,\omega_i^2/(1 + s^2\omega_i^2)$, so that $1 - s\,\alpha_i = 1/(1 + s^2\omega_i^2)$. The estimator $\E[Y_i] + \alpha_i\,(W_{s,i} - s\,\E[Y_i])$ of $Y_i$ has the error $(1 - s\,\alpha_i)\,(Y_i - \E[Y_i]) - \alpha_i\,Z_i$, whose two terms are uncorrelated, since $Z$ is centred and independent of $Y$. Its mean squared error is thus
\begin{align*}
    (1 - s\,\alpha_i)^2\,\omega_i^2 + \alpha_i^2 = \frac{\omega_i^2\,(1 + s^2\omega_i^2)}{(1 + s^2\omega_i^2)^2} = \frac{\omega_i^2}{1 + s^2\omega_i^2} .
\end{align*}
Summing over $i$, we see that the Bayes risk is at most $\tr(\Sigma\,(I_d + s^2\Sigma)^{-1})$, and
\begin{align*}
    \Mfun(\mu) \le \sum_{i=1}^d \int_0^\infty \frac{\omega_i^2}{1 + s^2\omega_i^2}\,\diff s = \frac{\pi}{2}\sum_{i=1}^d \omega_i = \frac{\pi}{2}\,\tr\bigl(\Sigma^{1/2}\bigr) .
\end{align*}
If $\mu$ is a Gaussian law, the pairs $(Y_i, W_{s,i})$ are independent and jointly Gaussian, so that $\E[Y_i \mid W_s] = \E[Y_i \mid W_{s,i}]$ is the estimator above, whose slope $\alpha_i$ is the covariance of $Y_i$ and $W_{s,i}$ divided by the variance of $W_{s,i}$, and the two inequalities are equalities.
\end{proof}

\begin{proof}[Proof of Lemma~\ref{lem:increment}]
We follow \citet[Section II-C]{guo2005mutual}: the observation at a level is equivalent to the one at a slightly lower level together with a new observation of $Y$ in an independent Gaussian noise, whose information we bound by \ref{I:gauss}. Let $0 \le s' < s$, let $W_s = s\,Y + Z$, and let $W_{s'}$ be given by \eqref{eq:twolevels}, so that $\Ifun_\mu(s') = \mi{Y}{W_{s'}}$. The property \ref{I:chain} and Lemma~\ref{lem:sufficient} for $V = Y$ give
\begin{align*}
    \Ifun_\mu(s') = \mi{Y}{W_{s'}} \le \mib{Y}{(W_{s'}, W_s)} = \mi{Y}{W_s} = \Ifun_\mu(s),
\end{align*}
so that $\Ifun_\mu$ is nondecreasing; at the level zero, the observation is independent of $Y$, and $\Ifun_\mu(0) = 0$.

\paragraph{A small increment of the level.} Let $r \ge 0$ and $\delta > 0$, and take $s'^2 = r$ and $s^2 = r + \delta$ above. The new observation is
\begin{align*}
    D = s\,W_s - s'\,W_{s'} = \delta\,Y + N,
    \qquad
    N = \frac{\delta}{s}\,Z - \frac{s'\sqrt\delta}{s}\,Z' .
\end{align*}
The vector $N$ is Gaussian and centred, with covariance matrix $\delta I_d$, and its covariance matrix with the noise $(s'/s)\,Z + (\sqrt\delta/s)\,Z'$ of $W_{s'}$ is zero, so that $N$ is independent of the pair $(Y, W_{s'})$. The pair $(W_{s'}, W_s)$ is the image of $(W_{s'}, D)$ under an invertible linear map. By Lemma~\ref{lem:sufficient} and the chain rule \ref{I:chain},
\begin{align*}
    \Ifun_\mu(s) = \mib{Y}{(W_{s'}, W_s)} = \mib{Y}{(W_{s'}, D)} = \Ifun_\mu(s') + \cmi{Y}{D}{W_{s'}} .
\end{align*}
Let $K$ be the covariance matrix of the conditional law of $Y$ given $W_{s'}$, so that $\E[\tr(K)] = \mmse_\mu(s')$. Under this conditional law, $N$ is still Gaussian with covariance matrix $\delta I_d$ and independent of $Y$, and \ref{I:gauss} bounds the mutual information of $Y$ and $D$ by $\delta\,\tr(K)/2$. Taking the mean over $W_{s'}$, we obtain
\begin{align}
    \Ifun_\mu\bigl(\sqrt{r + \delta}\bigr) \le \Ifun_\mu\bigl(\sqrt r\bigr) + \frac{\delta}{2}\,\mmse_\mu\bigl(\sqrt r\bigr) .
    \label{eq:app-step}
\end{align}

\paragraph{Summation.} Let $0 \le s' < s$, let $k \ge 1$ and let $\eta = (s^2 - s'^2)/k$. Applying \eqref{eq:app-step} with $\delta = \eta$ at the points $r = s'^2 + j\eta$ for $j < k$,
\begin{align*}
    \Ifun_\mu(s) \le \Ifun_\mu(s') + \frac{\eta}{2}\sum_{j=0}^{k-1} \mmse_\mu\Bigl(\sqrt{s'^2 + j\eta}\Bigr) .
\end{align*}
By Proposition~\ref{prop:risk}, the function $r \mapsto \mmse_\mu(\sqrt r)$ is nonincreasing and bounded, so that the sum is a Riemann sum, which converges as $k$ tends to infinity. With the change of variable $r = u^2$,
\begin{align*}
    \Ifun_\mu(s) \le \Ifun_\mu(s') + \frac12\int_{s'^2}^{s^2} \mmse_\mu\bigl(\sqrt r\bigr)\,\diff r = \Ifun_\mu(s') + \int_{s'}^s u\;\mmse_\mu(u)\,\diff u .
\end{align*}
For $s' = 0$, this gives the bound of $\Ifun_\mu(s)$ by $s^2\,\mmse_\mu(0)/2$, since the Bayes risk is at most $\mmse_\mu(0)$. In particular, $\Ifun_\mu(s')$ is finite, and \eqref{eq:gsv-upper} follows.

\paragraph{The integrated information.} For $s > 0$, the vector $Y + \sigma Z$ is $W_s/s$, so that its mutual information with $Y$ is $\Ifun_\mu(s)$. The function $\Ifun_\mu$ is nondecreasing, hence measurable, and the change of variable $\sigma = 1/s$ gives the first identity of \eqref{eq:info-upper}. The inequality is \eqref{eq:gsv-upper} with $s' = 0$. For the last identity, the integrand is nonnegative, and the theorem of Tonelli changes the order of the two integrations:
\begin{align*}
    \int_0^\infty \frac{1}{s^2}\int_0^s u\;\mmse_\mu(u)\,\diff u\,\diff s
    &= \int_0^\infty u\;\mmse_\mu(u)\,\Bigl(\int_u^\infty \frac{\diff s}{s^2}\Bigr)\,\diff u
    \\*
    &= \int_0^\infty \mmse_\mu(u)\,\diff u = \Mfun(\mu) .
    \qedhere
\end{align*}
\end{proof}

\paragraph{The integrated risk of the uniform sign.} For the integral of Example~\ref{ex:sign}, with $h = 6/4000$, the midpoint rule on the squares of side $h$ of $[0, 6]^2$ has an error less than $6^2\,h^2\,(36 + 36)/24 = 0.000243$. Indeed, by the bounds $|\sech'| \le 1/2$ and $|\sech|, |\sech''|, |x\,e^{-x^2/2}|, |(x^2 - 1)\,e^{-x^2/2}| \le 1$ on $\R$, the second derivatives of its integrand in $s$ and in $w$ are at most $\sqrt{2/\pi}\,(1 + 6 + 36) < 36$ on $[0, 6]^2$. The rest of the integral is less than $e^{-18}/3$. The midpoint sum is $\approx 1.01760$; hence $1.0173 < \Mfun(\mu) < 1.0179$.

\section{Further results on the upper bound}
\label{app:upperfurther}

This appendix proves the further results on Theorem~\ref{thm:upper} announced after its statement: the strict inequality (Remark~\ref{rem:weights}), the lower bound on its best constant (Proposition~\ref{prop:crossM}) and the limits of its proof.

\begin{remark}[Affine weights]
\label{rem:weights}
Let $a, b \ge 0$ with $a + b > 0$, and let $w(s) = a + b\,s$. Under the assumptions of Theorem~\ref{thm:upper},
\begin{align}
    \E\left[\langle X, Y\rangle\right] \le \Bigl(2\,\bigl(a\,\mmse_\mu(0) + b\,\Mfun(\mu)\bigr)\int_0^\infty \frac{s\,\mmse_\mu(s)}{w(s)}\,\diff s\Bigr)^{1/2} .
    \label{eq:weights}
\end{align}
For $w(s) = s$, this is the second bound of \eqref{eq:upper}. For $w = 1$, the integral is the limit of $\Ifun_\mu(s)$ as $s$ tends to infinity, by \eqref{eq:gsv}, hence at most $\log n$ for a prior on $n$ points, and \eqref{eq:weights} gives the second bound of \eqref{eq:onescale}: the bound at one scale and Theorem~\ref{thm:upper} are the two ends of one family. For $w(s) = s + \varepsilon$ with $\varepsilon > 0$, the right-hand side of \eqref{eq:weights} is the square root of
\begin{align*}
    2\,\bigl(\Mfun(\mu) + \varepsilon\,\mmse_\mu(0)\bigr)\,\bigl(\Mfun(\mu) - \varepsilon\,K(\varepsilon)\bigr),
    \qquad
    K(\varepsilon) = \int_0^\infty \frac{\mmse_\mu(s)}{s + \varepsilon}\,\diff s .
\end{align*}
If $\mu$ is not a point mass, neither is the posterior law of $Y$ given $W_s$, which has a positive density with respect to $\mu$, so that $\mmse_\mu(s) > 0$ for every $s$. Then $K(\varepsilon)$, which is at least $\mmse_\mu(1)\log(1 + 1/\varepsilon)$, tends to infinity as $\varepsilon$ tends to zero, the product is smaller than $2\,\Mfun(\mu)^2$ as soon as $K(\varepsilon) > \mmse_\mu(0)$, and $\Sfun(\mu) < \sqrt 2\,\Mfun(\mu)$.
\end{remark}

\begin{proof}[Proof of \eqref{eq:weights}]
With the notation of the proof of Theorem~\ref{thm:upper}, we put $w(s_j)$ and $1/w(s_j)$ in place of $s_j$ and $1/s_j$ in \eqref{eq:app-two}. By \eqref{eq:app-first}, and by \eqref{eq:projection}, \ref{I:dp} and \eqref{eq:gsv-upper} as in \eqref{eq:app-info} and \eqref{eq:app-J},
\begin{align*}
    \sum_{j=1}^k w(s_j)\,\bigl(m(s_{j-1}) - m(s_j)\bigr) &\le a\,m(0) + b\,\bigl(h\,m(0) + \Mfun(\mu)\bigr),
    \\
    q(s) &\le 2\,\Ifun_\mu(s) \le 2\int_0^s u\,\mmse_\mu(u)\,\diff u .
\end{align*}
If $b = 0$, the second sum is $q(s_k)/a$, at most twice the integral of \eqref{eq:weights}. If $b > 0$, summation by parts as in \eqref{eq:app-second}, with $b\,w(s)^{-2}$ in place of $s^{-2}$, and the theorem of Tonelli with $\int_u^\infty b\,w(s)^{-2}\,\diff s = 1/w(u)$ give
\begin{align*}
    \sum_{j=1}^k \frac{q(s_j) - q(s_{j-1})}{w(s_j)} \le \int_0^\infty \frac{b\,q(s)}{w(s)^2}\,\diff s \le 2\int_0^\infty \frac{u\,\mmse_\mu(u)}{w(u)}\,\diff u .
\end{align*}
The limits are taken as in the proof of Theorem~\ref{thm:upper}.
\end{proof}

\paragraph{The constant of Theorem~\ref{thm:upper}.} The cross-polytope of Proposition~\ref{prop:cross} also bounds the best constant of Theorem~\ref{thm:upper} from below.

\begin{prop}[The cross-polytope and the constant of Theorem~\ref{thm:upper}]
\label{prop:crossM}
Let $n \ge 1$, and let $\mu_n$ and $a_n$ be the law and the number of Proposition~\ref{prop:cross}. Then $\Sfun(\mu_n) = a_n$. Consequently, every constant $c$ such that $\Sfun(\mu) \le c\,\Mfun(\mu)$ for every $d \ge 1$ and every prior $\mu \in \Ptwo(\R^d)$ satisfies $c \ge a_n / \Mfun(\mu_n)$.
\end{prop}

The proof of Proposition~\ref{prop:crossM}, below, reduces the Bayes risk of $\mu_n$ to integrals in one variable. For $n = 3$, we have $\Sfun(\mu_3) = a_3 = \sqrt 3 \approx 1.732$, and a computation with a margin for the numerical errors gives $\Mfun(\mu_3) < 1.673$. For $d > 3$, the image of $\mu_3$ under $x \mapsto (x, 0)$ has the Bayes risk of $\mu_3$, since the other coordinates of the observation are independent noise, and a value of $\Sfun$ at least $\Sfun(\mu_3)$, as $(X, 0) \in \SG_d$ for every $X \in \SG_3$. Hence, for $d \ge 3$, the constant $\sqrt 2$ of Theorem~\ref{thm:upper} cannot be replaced by a number smaller than $\sqrt 3/1.673 > 1.035$.

\begin{proof}[Proof of Proposition~\ref{prop:crossM}]
Let $Y \sim \mu_n$ and let $X = a_n\,Y$. By Proposition~\ref{prop:cross}, $X \in \SG_n$, and, since $\norm{Y} = 1$, the correlation of $X$ and $Y$ is $a_n$. Hence $a_n \le \Sfun(\mu_n)$.

\paragraph{The reverse inequality.} Let now $X \in \SG_n$ and $Y \sim \mu_n$ be defined on one probability space. We average the pair over the signed permutations, so that the conditional mean of $X$ given $Y$ becomes $b\,Y$ for some $b \in \R$, and then $b\,Y \in \SG_n$ forces $|b| \le a_n$. Let $R$ be uniform on the $2^n\,n!$ signed permutation matrices, independent of $(X, Y)$. Since $\langle v, Q\,X\rangle = \langle Q^\top v, X\rangle$ for every such matrix $Q$, the vector $R\,X$ belongs to $\SG_n$. Moreover, $R\,Y \sim \mu_n$, the correlation of $R\,X$ and $R\,Y$ is that of $X$ and $Y$, and the law of the pair $(R\,X, R\,Y)$ is invariant under the maps $(x, y) \mapsto (Q\,x, Q\,y)$. The sign changes of the coordinates $2$ to $n$ fix $e_1$, hence also, by this invariance, the conditional mean of $R\,X$ given $R\,Y = e_1$, which is therefore $b\,e_1$ for some $b \in \R$. The invariance under all the signed permutations then gives $\E[R\,X \mid R\,Y] = b\,R\,Y$. By the conditional inequality of Jensen, $\E[\exp\langle v, b\,R\,Y\rangle] \le \E[\exp\langle v, R\,X\rangle]$ for every $v \in \R^n$, so that $b\,R\,Y \in \SG_n$ and, since $-R\,Y \sim \mu_n$, the first part of Proposition~\ref{prop:cross} gives $|b| \le a_n$. Hence
\begin{align*}
    \E\left[\langle X, Y\rangle\right] = \E\left[\langle R\,X, R\,Y\rangle\right] = \E\left[\langle \E\left[R\,X \mid R\,Y\right],\, R\,Y\rangle\right] = b\,\E\left[\norm{R\,Y}^2\right] = b \le a_n ,
\end{align*}
so that $\Sfun(\mu_n) = a_n$, and the last statement of the proposition follows.

\paragraph{The Bayes risk.} Let $s > 0$. Since the points of the support of $\mu_n$ have the same norm, the point $\pm e_i$ has, given $W_s = w$, a posterior weight proportional to $\exp(\pm s\,w_i)$, and the posterior mean has the coordinates
\begin{align*}
    \frac{\sinh(s\,w_i)}{\sum_{k=1}^n \cosh(s\,w_k)},
    \qquad 1 \le i \le n .
\end{align*}
By \eqref{eq:projection-l2}, $\E[\norm{\bY_s}^2] = \E[\langle Y, \bY_s\rangle]$. Since $\mu_n$ and the law of the noise are invariant under the signed permutations of the coordinates, the conditional expectation of $\langle Y, \bY_s\rangle$ given $Y$ has the same value at the $2n$ points of the support. Given $Y = e_1$, the coordinates of the observation are $s + Z_1, Z_2, \dots, Z_n$, and $\langle Y, \bY_s\rangle$ is the first coordinate of the posterior mean. Hence
\begin{align*}
    \E\left[\norm{\bY_s}^2\right] = \E\left[\frac{\sinh\bigl(s^2 + s\,Z_1\bigr)}{\cosh\bigl(s^2 + s\,Z_1\bigr) + \sum_{k=2}^n \cosh\bigl(s\,Z_k\bigr)}\right],
\end{align*}
and the Bayes risk is the difference between $\E[\norm{Y}^2] = 1$ and this mean square.

\paragraph{The values for $n = 3$.} By the proof of Proposition~\ref{prop:cross} in Appendix~\ref{app:consequences}, $a_3 = \sqrt 3$. By Proposition~\ref{prop:risk}, the Bayes risk is nonincreasing, so that its integral over $[0, 6]$ is at most the Riemann sum of its values at the left ends of the intervals of a subdivision. At every level, the Bayes risk is at most the risk of the estimator $\pm e_{i^\star}$, where $i^\star$ is the index of the largest coordinate of $W_s$ in absolute value and the sign is the sign of this coordinate. Given $Y = e_1$, it is $-e_1$ only if $Z_1 < -s$, at the squared distance $4$ from $Y$, and $\pm e_k$, for $k \ge 2$, only if $\pm Z_k - Z_1 \ge s$, at the squared distance $2$, so that
\begin{align*}
    \mmse_{\mu_n}(s) \le 4\,\Prob\bigl(Z_1 > s\bigr) + 4\,(n - 1)\,\Prob\bigl(Z_1 > s/\sqrt 2\bigr) \le 4\,n\,\Prob\bigl(Z_1 > s/\sqrt 2\bigr) .
\end{align*}
We use this bound for $s \ge 6$, and for $s < 6$ when it does not exceed the bound that follows. For $s \in (0, 6)$, let $p_s$ be the density of $s^2 + s\,Z_1$ and let $S = \sum_{k=2}^n \cosh(s\,Z_k)$. By the identity $1/c = \int_0^\infty e^{-\lambda c}\,\diff\lambda$ for $c > 0$, and the independence of the coordinates of the noise, for $b \ge 1$,
\begin{align*}
    L_s(b) = \E\left[\frac{1}{b + S}\right] = \int_0^\infty e^{-\lambda b}\,\Bigl(\E\left[e^{-\lambda\cosh(s Z_1)}\right]\Bigr)^{n-1}\,\diff\lambda .
\end{align*}
The function $x \mapsto \sinh(x)\,L_s(\cosh x)$ is odd and nondecreasing, and $p_s(-x) = e^{-2x}\,p_s(x)$. The formula for $\E[\norm{\bY_s}^2]$ above thus reads
\begin{align*}
    \E\left[\norm{\bY_s}^2\right] = \int_0^\infty \sinh(x)\,L_s(\cosh x)\,\bigl(1 - e^{-2x}\bigr)\,p_s(x)\,\diff x ,
\end{align*}
with a nonnegative integrand. We bound it from below on the intervals of subdivisions. The integrand in $\lambda$ is log-convex, as a product of Laplace transforms, so that its integral over an interval is at least the length of the interval times its value at the midpoint. Every other factor is monotone or unimodal, hence smallest at an end of each interval. The steps are $0.01$ in $s$, $0.002$ in $x$ and $5 \cdot 10^{-4}$ in the Gaussian integrals, the ratio of consecutive points in $\lambda$ is $1.05$, and the computation keeps a relative margin of $10^{-9}$ for numerical errors. It gives $\Mfun(\mu_3) < 1.673$.
\end{proof}

\paragraph{The limits of the proof.} The proof of Theorem~\ref{thm:upper} cannot give less than $\sqrt 2$: it rests on the bound \eqref{eq:app-energy}, the bound $q \le 2\,\Ifun_\mu$ and \eqref{eq:gsv-upper}, where $X$ appears only through $q(s) = \E[\norm{\bX_s}^2]$. For $L > 1$ and $d \ge 2L$, the function $m$ equal to $\min\{1, 1/s\}$ on $[0, L]$ and to zero beyond, in place of the Bayes risk, and $q(s) = 2\int_0^s u\,m(u)\,\diff u$ satisfy these relations. As the grid is refined, the right-hand side of \eqref{eq:app-energy} tends to $\sqrt 2\,\log L$, whereas the integral of $m$ is $1 + \log L$, and the ratio of the two tends to $\sqrt 2$ as $L$ tends to infinity. This function $m$ is not a Bayes risk, which is positive at every level unless the prior is a point mass (Remark~\ref{rem:weights}): the example concerns only the proof, and gives no lower bound on the best constant of Theorem~\ref{thm:upper}.

\section{Proofs for Section~\ref{sec:area} and further results on the transport estimator}
\label{app:area}

This appendix shows that the function $\psi_s$ of \eqref{eq:transport} is finite on $\R^d$, and states and proves the further results on the transport estimator announced after Theorem~\ref{thm:area} and in Section~\ref{sec:discussion}: Corollary~\ref{cor:remainder}, Example~\ref{ex:area}, Proposition~\ref{prop:noise}, Lemma~\ref{lem:dimone}, Proposition~\ref{prop:draw} and a heuristic for Conjecture~\ref{conj:pi}.

\paragraph{The transport estimator.} The set where the function $\psi_s$ of \eqref{eq:transport} is finite is convex and has full measure for the law $\nu_s$ of $W_s$, by \eqref{eq:brenier}, so that its complement has Lebesgue measure zero, since $\nu_s$ has a positive density. By the separation theorem, a convex set other than $\R^d$ lies in a closed half-space, whose complement has a positive Lebesgue measure, so that $\psi_s$ is finite on $\R^d$. 

\begin{cor}[One level, and the remainder]
\label{cor:remainder}
Let $\mu$ be a prior with the covariance matrix $\Sigma$, let $Y \sim \mu$ and $Z \sim \gd$ be independent, and let $\varrho = \tr(\Sigma)$, which is $\mmse_\mu(0)$ by Proposition~\ref{prop:risk}(i).
\begin{enumerate}[label=\textup{(\roman*)}]
    \item For every $s \ge 0$ and every $\sigma > 0$,
    \begin{align*}
        s\,\mmse_\mu(s) \le \Gfun(\mu),
        \qquad
        \sigma\;\mib{Y}{Y + \sigma Z} \le \frac12\,\Mfun(\mu) \le \Gfun(\mu) .
    \end{align*}
    \item If $\varrho > 0$, then
    \begin{align*}
        \frac12\,\Mfun(\mu) + \frac{1}{8\,\varrho}\int_0^\infty \mmse_\mu(s)^2\,\diff s
        \;\le\; \int_0^\infty \Bigl(\varrho - \sqrt{\varrho\,\bigl(\varrho - \mmse_\mu(s)\bigr)}\Bigr)\,\diff s
        \;\le\; \Gfun(\mu) .
    \end{align*}
    In particular, $\Mfun(\mu) < 2\,\Gfun(\mu)$ if $\mu$ is not a point mass.
\end{enumerate}
\end{cor}

Part (i) bounds the Bayes risk at each level by $\Gfun(\mu)/s$, free of the dimension, whereas Proposition~\ref{prop:risk} gives $d/s^2$; the constant $1$ of this bound and the factor $1/2$ of the bound on the information are optimal, as shown below. Part (i) is the prior-by-prior counterpart of a bound in the proof of \citet[Lemma 5.1]{pathak2026width}, where the risk of the least squares estimator on a convex set is at most the noise level times the Gaussian width. With the inequality of Fano \citep[Theorem 3.12]{polyanskiy2025information} for the uniform law on a packing, the two bounds of (i) give the minoration of Sudakov, a route indicated by \citet[Section 3]{zadik2026majorizing}, whereas \citet{pathak2026width} derive it from their bound on the risk. Unlike the usual proof, which rests on the comparison lemma of Slepian \citep[Theorem 27.8 and Lemma 27.9]{polyanskiy2025information}, the route through (i) uses no Gaussian comparison. Part (ii) bounds from below the remainder $2\,\Gfun(\mu) - \Mfun(\mu)$, the integrated excess risk of \eqref{eq:decomposition}; its second inequality is an equality for every Gaussian law whose covariance matrix is a multiple of $I_d$.

\begin{proof}[Proof of Corollary~\ref{cor:remainder}]
The first bound of (i) compares the posterior mean with a draw from the posterior law, which has the law $\mu$, the second one rests on Lemma~\ref{lem:increment}, and (ii) on the inequality of Minkowski for the couplings of $\mu$ and $\bmu_s$. Let $s > 0$; the case $s = 0$ is trivial, since $\Gfun(\mu) \ge 0$. By \eqref{eq:projection-l2} with $H = W_s$ and with $H = \bY_s$, and since $Z$ is centred and independent of $Y$,
\begin{align*}
    \E\left[\langle \bY_s, W_s\rangle\right] &= \E\left[\langle Y, W_s\rangle\right] = s\,\E\left[\norm{Y}^2\right],
    \qquad
    \E\left[\langle \bY_s, Y\rangle\right] = \E\left[\norm{\bY_s}^2\right],
    \\
    \E\left[\langle \bY_s, Z\rangle\right] &= \E\left[\langle \bY_s, W_s\rangle\right] - s\,\E\left[\langle \bY_s, Y\rangle\right] = s\,\bigl(\E\left[\norm{Y}^2\right] - \E\left[\norm{\bY_s}^2\right]\bigr) = s\,\mmse_\mu(s) .
\end{align*}
Let $\tY_s$ be a draw from the conditional law of $Y$ given $W_s$, independent of $(Y, Z)$ given $W_s$, on an extension of the probability space \citep[Lemma 8.16]{kallenberg2021foundations}, as in \citet[Lemma 2.4]{zadik2026majorizing}. Then $\tY_s \sim \mu$, and, since $W_s$ is a function of $(Y, Z)$, the conditional mean of $\tY_s$ given $(Y, Z)$ is $\bY_s$, so that $\E[\langle \tY_s, Z\rangle] = \E[\langle \bY_s, Z\rangle]$. The pair $(\tY_s, Z)$ has the marginals $\mu$ and $\gd$, and thus $s\,\mmse_\mu(s) \le \Gfun(\mu)$.

\paragraph{The information.} Since $\mmse_\mu$ is nonincreasing, the change of variable $u \mapsto s - u$ gives
\begin{align*}
    \int_0^s \Bigl(u - \frac s2\Bigr)\,\mmse_\mu(u)\,\diff u = \frac12\int_0^s \Bigl(u - \frac s2\Bigr)\,\bigl(\mmse_\mu(u) - \mmse_\mu(s - u)\bigr)\,\diff u \le 0 .
\end{align*}
With $\sigma = 1/s$, the vector $Y + \sigma Z$ is $W_s/s$. By \eqref{eq:gsv-upper} with $s' = 0$ and the last bound,
\begin{align*}
    \sigma\,\mib{Y}{Y + \sigma Z} = \frac{\Ifun_\mu(s)}{s} \le \frac1s\int_0^s u\;\mmse_\mu(u)\,\diff u \le \frac12\int_0^s \mmse_\mu(u)\,\diff u \le \frac12\,\Mfun(\mu) ,
\end{align*}
and Theorem~\ref{thm:area} gives $\Mfun(\mu) \le 2\,\Gfun(\mu)$.

\paragraph{The remainder.} Let $s \ge 0$. The laws $\mu$ and $\bmu_s$ have the mean $\E[Y]$, and, by \eqref{eq:projection-l2}, $\E[\norm{\bY_s - \E[Y]}^2] = \varrho - \mmse_\mu(s)$. For every pair $(V, V')$ with the marginals $\mu$ and $\bmu_s$, the inequality of Minkowski in $L^2$ gives
\begin{align*}
    0 \le \sqrt{\varrho} - \sqrt{\varrho - \mmse_\mu(s)}
    &= \bigl(\E\left[\norm{V - \E\left[Y\right]}^2\right]\bigr)^{1/2} - \bigl(\E\left[\norm{V' - \E\left[Y\right]}^2\right]\bigr)^{1/2} \\
    &\le \bigl(\E\left[\norm{V - V'}^2\right]\bigr)^{1/2} .
\end{align*}
Squaring and taking the infimum over the pairs, and then using \eqref{eq:decomposition}, we obtain
\begin{align*}
    2\,\varrho - \mmse_\mu(s) - 2\sqrt{\varrho\,\bigl(\varrho - \mmse_\mu(s)\bigr)} &\le \Wtwo^2(\mu, \bmu_s),
    \\
    2\,\Bigl(\varrho - \sqrt{\varrho\,\bigl(\varrho - \mmse_\mu(s)\bigr)}\Bigr) &\le \tmse_\mu(s) .
\end{align*}
Integrating over the levels and using \eqref{eq:area} gives the second inequality of (ii). The coefficients of the power series of $\sqrt{1 - x}$ beyond the constant term are negative, so that $x/2 + x^2/8 \le 1 - \sqrt{1 - x}$ for $x \in [0, 1]$, and $x = \mmse_\mu(s)/\varrho$ gives the first one. If $\mu$ is not a point mass, $\mmse_\mu(s) > 0$ for every $s$, as in Remark~\ref{rem:weights} in Appendix~\ref{app:upperfurther}, so that the integral of $\mmse_\mu(s)^2$ in (ii) is positive and $\Mfun(\mu) < 2\,\Gfun(\mu)$.
\end{proof}

\begin{remarkbox}
\begin{example}[The transport estimator in the two examples]
\label{ex:area}
Let $d = 1$. For the uniform sign of Example~\ref{ex:sign}, the transport estimator is the sign of the observation, since the observation has median zero. It differs from $Y$ when the noise has the sign opposite to that of $Y$ and an absolute value larger than $s$. Then
\begin{align*}
    \tmse_\mu(s) = 4\,\Prob(Z < -s),
    \qquad
    \frac12\int_0^\infty \tmse_\mu(s)\,\diff s = 2\,\E\left[\max(Z, 0)\right] = \sqrt{2/\pi},
\end{align*}
which is the value of $\Gfun(\mu)$. For the standard Gaussian law, the observation is Gaussian with the variance $1 + s^2$. The transport estimator is $W_s/\sqrt{1 + s^2}$, and
\begin{align*}
    \tmse_\mu(s) = 2 - \frac{2\,s}{\sqrt{1 + s^2}},
    \qquad
    \frac12\int_0^\infty \tmse_\mu(s)\,\diff s = \lim_{\ell \to \infty}\,\Bigl(\ell + 1 - \sqrt{1 + \ell^2}\Bigr) = 1,
\end{align*}
which is the value of $\Gfun(\mu)$ given by Lemma~\ref{lem:elementary}.
\end{example}
\end{remarkbox}

\begin{proof}[Proof of the values of Example~\ref{ex:area}]
Let $d = 1$. The transport estimator is the derivative of a convex function, hence a nondecreasing function of the observation with the law $\mu$, and such a function is unique up to a null set, since the law of the observation has a density. For the uniform sign, the law of $W_s$ is symmetric, and this function is the sign of $W_s$. It differs from $Y$ by $2$ on an event of probability $\Prob(Z < -s)$, whose integral over the levels is $\E[\max(Z, 0)] = 1/\sqrt{2\pi}$. For the standard Gaussian law, the function is $W_s/\sqrt{1 + s^2}$, and $\E[Y\,W_s] = s$, so that
\begin{align*}
    \tmse_\mu(s) = 2 - \frac{2\,\E\left[Y\,W_s\right]}{\sqrt{1 + s^2}} = 2 - \frac{2\,s}{\sqrt{1 + s^2}} .
\end{align*}
Half of this function is the derivative of $s - \sqrt{1 + s^2}$, which gives the value of the integral.
\end{proof}

\paragraph{The two identities for sets.} The identity of \citet[Proposition 2.3]{zadik2026majorizing} and the identity \eqref{eq:area}, compared in Section~\ref{sec:area}, rest on a supremum of affine functions of the level. For values $y \in \cT$ of $Y$ and $z$ of $Z$, the maximum over $t \in \cT$ of $\langle t - y, z\rangle - s\,\norm{t - y}^2/2$ is such a function, whose slope is, at all but finitely many levels, minus half the squared error of the maximum likelihood estimator. Its mean is the Gaussian width of $\cT$ at the level zero and tends to zero at infinity, which gives the identity of \citet{zadik2026majorizing}. The proof of Theorem~\ref{thm:area} follows instead the supremum over the vectors $V \sim \mu$ of $\E[\langle V - Y, Z\rangle] - s\,\E[\norm{V - Y}^2]/2$.

\paragraph{Estimators with the law of the prior.} In the theory of \citet{freirich2021theory}, among the estimators whose law is the prior, one with the smallest mean squared error transports the posterior mean to the prior by an optimal plan; our transport estimator, instead, maximises the correlation with the observation itself.

\paragraph{Entropic optimal transport.} Let $s > 0$. With respect to $\mu \otimes \nu_s$, the joint law of $(Y, W_s)$ has a density $(y, w) \mapsto \alpha(y)\,\beta(w)\,e^{-s\norm{w - y}^2/2}$, the form of the optimal coupling of entropic transport between $\nu_s$ and $\mu$, for the cost $\norm{w - y}^2$ and the parameter $2/s$ \citep[Proposition 4.3 and the remarks after it]{chewi2025statistical}. The posterior mean is then the entropic map from $\nu_s$ \citep[Section 4.3]{chewi2025statistical}, the transport estimator is the map of \citet{brenier1991polar}, and, by \eqref{eq:area} and \eqref{eq:decomposition}, $2\,\Gfun(\mu) - \Mfun(\mu)$ is the integral over the levels of their squared distance in $L^2(\nu_s)$.

\paragraph{Other laws of the noise.} The proof of Theorem~\ref{thm:area} uses few properties of the Gaussian law of the noise. Let $\nu \in \Ptwo(\R^d)$ have a density and mean zero, and let the noise $Z$ of \eqref{eq:channel} have the law $\nu$. In this model, we write
\begin{align*}
    \mmse^{\nu}_\mu(s) = \E\left[\norm{Y - \E\left[Y \mid W_s\right]}^2\right],
    \qquad
    \Mfun^{\nu}(\mu) = \int_0^\infty \mmse^{\nu}_\mu(s)\,\diff s,
\end{align*}
and $\tmse^{\nu}_\mu(s)$ for the risk of the transport estimator, defined as in \eqref{eq:transport}. The function $\mmse^{\nu}_\mu$ is upper semicontinuous, hence measurable (see the proof of Proposition~\ref{prop:noise}).

\begin{prop}[Other laws of the noise]
\label{prop:noise}
Let $\mu$ be a prior, and let $\nu \in \Ptwo(\R^d)$ have a density and mean zero. Then
\begin{align*}
    \Cfun(\mu, \nu) = \frac12\int_0^\infty \tmse^{\nu}_\mu(s)\,\diff s ,
    \qquad
    \Mfun^{\nu}(\mu) \le 2\,\Cfun(\mu, \nu) .
\end{align*}
\end{prop}

\begin{proof}[Proof of Proposition~\ref{prop:noise}]
The proof of Theorem~\ref{thm:area} uses three properties of the noise: the law of $W_s$ has a density for every $s \ge 0$, so that the transport estimator is defined; $Z$ is centred and independent of $Y$, so that $\E[\langle Y, Z\rangle] = 0$; and $\E[\norm{Z}^2]$ is finite, which bounds $\Phi(\ell)$. A noise $Z \sim \nu$ independent of $Y$ has these properties, since the law of $W_s$ is the convolution of the law of $s\,Y$ with $\nu$. The proof thus applies with $\nu$ in place of $\gd$, and gives the identity, with $\Phi(0) = \Cfun(\mu, \nu)$. The inequality holds since the posterior mean has the smallest mean squared error among the functions of $W_s$, so that $\mmse^{\nu}_\mu \le \tmse^{\nu}_\mu$.

We show that $\mmse^{\nu}_\mu$ is upper semicontinuous. Let $\cF$ be the $\sigma$-field generated by $W_s$. Since the vectors $g(W_s)$, for the bounded continuous maps $g \colon \R^d \to \R^d$, are dense in $L^2(\cF)$, \eqref{eq:projection-l2} gives
\begin{align*}
    \E\left[\norm{Y}^2\right] - \mmse^{\nu}_\mu(s) = \E\left[\norm{\E\left[Y \mid W_s\right]}^2\right] = \sup_{g}\, \Bigl(2\,\E\left[\langle Y, g(W_s)\rangle\right] - \E\left[\norm{g(W_s)}^2\right]\Bigr) .
\end{align*}
For each $g$, the function of $s$ in the supremum is continuous, by dominated convergence, and a supremum of continuous functions is lower semicontinuous.
\end{proof}

\paragraph{Optimal couplings in dimension one.} Let $\mu, \nu \in \Ptwo(\R)$, with distribution functions $F_\mu$ and $F_\nu$. A pair whose joint distribution function is
\begin{align}
    (x_1, x_2) \longmapsto \min\bigl(F_\mu(x_1),\, F_\nu(x_2)\bigr)
    \label{eq:comonotone}
\end{align}
attains the supremum in \eqref{eq:corr} \citep[Theorem 2.18]{villani2003topics}. Two nondecreasing functions $g_1$ and $g_2$ of the same real random variable $\xi$ form such a pair for their two laws. Indeed, for $x_1, x_2 \in \R$, each of the sets $\{g_1 \le x_1\}$ and $\{g_2 \le x_2\}$ contains every point smaller than one of its elements, so that one of them contains the other. The events $\{g_1(\xi) \le x_1\}$ and $\{g_2(\xi) \le x_2\}$ are thus nested, and the probability of their intersection is the smaller of their probabilities, which is \eqref{eq:comonotone}.

\paragraph{Dimension one.} The following lemma gives the inequality $\Gfun(\mu) \le \Mfun(\mu)$ of Section~\ref{sec:discussion}.

\begin{lem}[Dimension one]
\label{lem:dimone}
Let $\mu \in \Ptwo(\R)$. For every $s \ge 0$,
\begin{align*}
    \tmse_\mu(s) = \mmse_\mu(s) + \Wtwo^2\bigl(\mu,\, \bmu_s\bigr) \le 2\,\mmse_\mu(s) .
\end{align*}
Consequently, $2\,\Gfun(\mu) = \Mfun(\mu) + \int_0^\infty \Wtwo^2(\mu, \bmu_s)\,\diff s$ and $\Gfun(\mu) \le \Mfun(\mu)$, and the constant $1$ of the last inequality is optimal.
\end{lem}

\begin{proof}
In dimension one, the transport estimator and the posterior mean are nondecreasing functions of the observation, hence optimally coupled. At the level zero, the posterior mean is constant, and the statement follows from \eqref{eq:decomposition}, since every pair with a constant coordinate is optimal. Let now $s > 0$.

\paragraph{Two nondecreasing functions of the observation.} The function $\psi_s'$, with $\hY_s = \psi_s'(W_s)$, is nondecreasing, as the derivative of a convex function of one variable. So is the function $\chi_s'$ of Section~\ref{sec:area}, with $\bY_s = \chi_s'(W_s)$.

\paragraph{Optimality.} By the paragraph on optimal couplings in dimension one, the joint distribution function of $\hY_s$ and $\bY_s$ has the form \eqref{eq:comonotone}, and the pair attains the supremum in \eqref{eq:corr} for its two laws. By \eqref{eq:wasserstein}, and since the pair $(Y, \bY_s)$ has the same marginal laws,
\begin{align*}
    \E\left[|\hY_s - \bY_s|^2\right] = \Wtwo^2\bigl(\mu, \bmu_s\bigr) \le \E\left[|Y - \bY_s|^2\right] = \mmse_\mu(s) .
\end{align*}
With \eqref{eq:decomposition}, the identity gives the one of the lemma, and the inequality gives $\tmse_\mu \le 2\,\mmse_\mu$. Integrating both over the levels and using \eqref{eq:area} gives $\Gfun(\mu) \le \Mfun(\mu)$, whose constant is optimal by the next paragraph.
\end{proof}

\paragraph{Bernoulli laws with a small parameter.} Let $d = 1$, let $p \in (0, 1/2)$, let $\mu_p$ be the law of a variable $Y$ with $\Prob(Y = 1) = p$ and $\Prob(Y = 0) = 1 - p$, let $\varphi$ be the standard Gaussian density, and let $q_p > 0$ be such that $\Prob(G > q_p) = p$. We show that $\Mfun(\mu_p)/\Gfun(\mu_p)$ and $\sup_{s \ge 0} s\,\mmse_{\mu_p}(s)/\Gfun(\mu_p)$ both tend to $1$ as $p$ tends to zero, which proves the optimality of the constants of Lemma~\ref{lem:dimone} and of Corollary~\ref{cor:remainder}(i). The variables $\one\{G > q_p\}$ and $G$ are nondecreasing functions of $G$, hence optimally coupled by \eqref{eq:comonotone}, so that $\Gfun(\mu_p) = \E[G\,\one\{G > q_p\}] = \varphi(q_p)$. Since $\varphi(x) \le x\,\varphi(x)/q_p$ for $x \ge q_p$, and since the derivative of $\varphi(x)/x$ is $-(1 + x^{-2})\,\varphi(x)$, integration over $[q_p, \infty)$ gives the bounds of Gordon \citep[Exercise 7.8]{boucheron2013concentration}, on the left below, which give those on the right:
\begin{align*}
    \frac{q_p\,\varphi(q_p)}{1 + q_p^2} \le p \le \frac{\varphi(q_p)}{q_p},
    \qquad
    p\,q_p \le \Gfun(\mu_p) \le p\,\Bigl(q_p + \frac{1}{q_p}\Bigr) .
\end{align*}
By taking logarithms, $q_p^2/(2\log(1/p))$ tends to $1$ as $p$ tends to zero.

For the first ratio, let $H(p) = -p\log p - (1 - p)\log(1 - p)$ be the entropy of $Y$. By Lemma~\ref{lem:increment} and since the information is at most this entropy, and then by Proposition~\ref{prop:info},
\begin{align*}
    \Ifun_{\mu_p}(s) \le \min\Bigl\{\frac{p\,(1 - p)\,s^2}{2},\, H(p)\Bigr\},
    \qquad
    \Mfun(\mu_p) = \int_0^\infty \frac{\Ifun_{\mu_p}(s)}{s^2}\,\diff s \le \sqrt{2\,p\,(1 - p)\,H(p)} .
\end{align*}
Since $H(p)/(p\log(1/p))$ tends to $1$, the upper limit of $\Mfun(\mu_p)/(p\,q_p)$ is at most $1$. With $p\,q_p \le \Gfun(\mu_p) \le \Mfun(\mu_p)$, by the bounds above and Lemma~\ref{lem:dimone}, the ratio $\Mfun(\mu_p)/\Gfun(\mu_p)$ thus tends to $1$.

For the second ratio, let $\delta \in (0, 1)$ and $s = (1 - \delta)\,q_p$. Given $Y = 1$, the logarithm of the posterior odds of the event $\{Y = 1\}$ is $\log(p/(1 - p)) + s^2/2 + s\,Z$. Divided by $q_p^2$, it tends in probability to $\bigl((1 - \delta)^2 - 1\bigr)/2 < 0$, so that the posterior probability $\bY_s$ of $\{Y = 1\}$ tends to zero in probability given $Y = 1$. Since
\begin{align*}
    p\,\E\left[(1 - \bY_s)^2 \bigm| Y = 1\right] \le \mmse_{\mu_p}(s) \le p ,
\end{align*}
the ratio $\mmse_{\mu_p}(s)/p$ tends to $1$, and $s\,\mmse_{\mu_p}(s)/\Gfun(\mu_p)$ tends to $1 - \delta$. For $\sigma = 1/s$, since the Bayes risk is nonincreasing, \eqref{eq:gsv} gives
\begin{align*}
    \frac{s}{2}\,\mmse_{\mu_p}(s) \le \frac1s\int_0^s u\;\mmse_{\mu_p}(u)\,\diff u = \frac{\Ifun_{\mu_p}(s)}{s} = \sigma\,\mib{Y}{Y + \sigma Z} ,
\end{align*}
so that the ratio of $\sigma\,\mib{Y}{Y + \sigma Z}$ to $\Mfun(\mu_p)/2$ has a lower limit at least $1 - \delta$. Letting $\delta$ tend to zero proves the optimality of the constant $1$ of the first bound of Corollary~\ref{cor:remainder}(i) and of the factor $1/2$ of its second bound.

\paragraph{Log-concave noise in dimension one.} Let $d = 1$, let $\nu$ be as in Proposition~\ref{prop:noise}, and let $f$ be a log-concave density of $\nu$. We prove the inequality $\Cfun(\mu, \nu) \le \Mfun^{\nu}(\mu)$ of Section~\ref{sec:discussion}. The proof of Lemma~\ref{lem:dimone} uses the Gaussian density only to show that the posterior mean is a nondecreasing function of the observation. Let $s > 0$. The observation $W_s$ has the density $w \mapsto \int f(w - s y)\,\mu(\diff y)$, which is positive at $W_s$ almost surely. At every point $w$ where it is positive, the conditional law of $Y$ given $W_s = w$ has a density with respect to $\mu$ proportional to $y \mapsto f(w - s y)$. Let $w < w'$ be two such points, let $y < y'$, and let $a = w - s y'$ and $b = w' - s y$. The numbers $w - s y$ and $w' - s y'$ lie between $a$ and $b$ and have the sum $a + b$, so that the concavity of $\log f$ gives
\begin{align*}
    f(w - s y')\, f(w' - s y) \le f(w - s y)\, f(w' - s y') .
\end{align*}
The conditional law at $w'$ thus dominates the one at $w$ in the likelihood ratio order, hence in the usual stochastic order \citep[Section 1.C]{shaked2007stochastic}, and their means are ordered. The posterior mean is therefore nondecreasing on the set where the density of $W_s$ is positive, which has probability one, and this is all that the rest of the proof of Lemma~\ref{lem:dimone} uses. That proof applies without change, with \eqref{eq:area} replaced by the identity of Proposition~\ref{prop:noise}.

In dimension one, $\tmse_\mu \le 2\,\mmse_\mu$ by Lemma~\ref{lem:dimone}; no such bound holds uniformly in the dimension.

\begin{prop}[The transport estimator and the Bayes risk]
\label{prop:draw}
Let $s > 0$. For every $C > 0$, there are an integer $d \ge 1$ and a prior $\mu \in \Ptwo(\R^d)$ such that $\tmse_\mu(s) > C\,\mmse_\mu(s)$.
\end{prop}

\begin{proof}[Proof of Proposition~\ref{prop:draw}]
Let $C > 0$. We build a prior with $\tmse_\mu(1) > C\,\mmse_\mu(1)$, and then move it to the level $s$. The prior puts a small mass on a sphere of large dimension and the rest at the origin. The transport estimator maps to the sphere the observations with the highest values of a score, and these are almost all noise.

\paragraph{Two functions.} Let $a, b > 0$ with $2\,(a^2 + b^2) > C\,b^2$, and let $r_\star = (1 + b^2)^{1/2}$. For $x \in \R$ and $r > 0$, let
\begin{align*}
    \Lambda(x, r) = \frac{x^2 + r^2 - 1}{2} - \log r,
    \qquad
    \ell(x, r) = a\,x + b\,r .
\end{align*}
At the point $(a, r_\star)$, the gradients of $\Lambda$ and of $\ell$ are $(a, b^2/r_\star)$ and $(a, b)$, so that, for $\varepsilon > 0$,
\begin{align*}
    \bigl\langle \nabla\Lambda(a, r_\star),\, (\varepsilon - b/a, 1)\bigr\rangle = \frac{b^2}{r_\star} - b + a\,\varepsilon,
    \qquad
    \bigl\langle \nabla\ell(a, r_\star),\, (\varepsilon - b/a, 1)\bigr\rangle = a\,\varepsilon .
\end{align*}
Since $b < r_\star$, the first inner product is negative for a small $\varepsilon > 0$. A small step from $(a, r_\star)$ in the direction $(\varepsilon - b/a, 1)$ thus gives a point $(x_0, r_0)$ with $r_0 > 0$ such that
\begin{align*}
    \ell(x_0, r_0) > \ell(a, r_\star),
    \qquad
    \Lambda(x_0, r_0) < \Lambda(a, r_\star) .
\end{align*}
We fix a number $\theta$ strictly between these two values of $\Lambda$ and a number $\alpha$ strictly between these two values of $\ell$. Since $\log r \le (r^2 - 1)/2$, the function $\Lambda$ is nonnegative, and $\theta > 0$.

\paragraph{The prior.} Let $n \ge 1$, let $d = n + 1$ and $p_n = e^{-\theta n}$, and write $w = (w_1, w') \in \R \times \R^n$, $Z = (Z_1, Z')$ and $\Upsilon(w) = (w_1, \norm{w'})/\sqrt n$. Let $\Xi$ be uniform on the unit sphere of $\R^n$ and $D$ be a Bernoulli variable with the parameter $p_n$, independent of each other and of $Z$, let $\mu$ be the law of $Y = D\,\sqrt n\,(a, b\,\Xi)$, and let $W = Y + Z$, the observation at the level $1$. On the event $\{D = 1\}$,
\begin{align*}
    \Upsilon(W) = \biggl(a + \frac{Z_1}{\sqrt n},\; \Bigl(b^2 + \frac{2\,b\,\langle \Xi, Z'\rangle}{\sqrt n} + \frac{\norm{Z'}^2}{n}\Bigr)^{1/2}\biggr),
\end{align*}
where $\langle \Xi, Z'\rangle$ is standard Gaussian. By the law of large numbers, $\Upsilon(W)$ tends to $(a, r_\star)$ in probability given $D = 1$.

\paragraph{Two probabilities under the noise.} Let $P_0 = \gd$, the conditional law of $W$ given $D = 0$. For $u \in \R$ and $v > 0$, let $Q_{u,v}$ be the Gaussian law on $\R^d$ with the mean $(u\sqrt n, 0)$ and the covariance matrix with the diagonal $(1, v^2, \dots, v^2)$. Then
\begin{align*}
    \frac{\diff Q_{u,v}}{\diff P_0}(w) = e^{n\,f_{u,v}(\Upsilon(w))},
    \qquad
    f_{u,v}(x, r) = u\,x - \frac{u^2}{2} - \log v + \Bigl(1 - \frac{1}{v^2}\Bigr)\frac{r^2}{2} .
\end{align*}
The function $f_{u,v}$ is continuous, $f_{u,v}(u, v) = \Lambda(u, v)$, and $\Upsilon$ tends to $(u, v)$ in probability under $Q_{u,v}$. There is thus a neighbourhood $B$ of $(a, r_\star)$ and a number $\eta > 0$ such that $f_{a, r_\star} > \theta + \eta$ on $B$, and
\begin{align*}
    P_0\bigl(\Upsilon \in B\bigr) = \int_{\{\Upsilon \in B\}} e^{-n\,f_{a,r_\star}(\Upsilon)}\,\diff Q_{a,r_\star} \le e^{-(\theta + \eta)\,n} = e^{-\eta n}\,p_n .
\end{align*}
In the same way, there is a neighbourhood $B_0$ of $(x_0, r_0)$, contained in the set where $\ell > \alpha$, and a number $\eta' > 0$ such that $f_{x_0, r_0} < \theta - \eta'$ on $B_0$, so that
\begin{align*}
    e^{-(\theta - \eta')\,n}\,Q_{x_0, r_0}\bigl(\Upsilon \in B_0\bigr) \le P_0\bigl(\Upsilon \in B_0\bigr) \le P_0\bigl(\ell(\Upsilon) > \alpha\bigr),
\end{align*}
where $Q_{x_0, r_0}(\Upsilon \in B_0)$ tends to $1$.

\paragraph{The transport estimator.} Let $V \sim \mu$ be defined on the same probability space as $W$. On the event $\{V \ne 0\}$, we have $V = \sqrt n\,(a, b\,\xi)$ for a unit vector $\xi$, so that $\langle V, W\rangle \le n\,\ell(\Upsilon(W))$, with equality if $\xi = W'/\norm{W'}$. For fixed $w'$, the number $\ell(\Upsilon(w))$ is an increasing affine function of $w_1$, and, since $W$ has a density, the law of $\ell(\Upsilon(W))$ has no atoms. Let $\alpha_n$ be such that the event $A = \{\ell(\Upsilon(W)) > \alpha_n\}$ has the probability $p_n$. Since $\Prob(V \ne 0) = \Prob(A)$ and $(\ell(\Upsilon(W)) - \alpha_n)(\one\{V \ne 0\} - \one_A) \le 0$,
\begin{align*}
    \E\left[\langle V, W\rangle\right] \le n\,\E\left[\ell(\Upsilon(W))\,\one\{V \ne 0\}\right] \le n\,\E\left[\ell(\Upsilon(W))\,\one_A\right] .
\end{align*}
The vector $V_\star = \sqrt n\,(a, b\,W'/\norm{W'})\,\one_A$ attains these bounds. The laws of $Y$ and of $Z$, hence of $W$, are invariant under the maps $(w_1, w') \mapsto (w_1, R\,w')$ with $R \in \mathrm{O}(n)$, which preserve $A$, so that the conditional law of $W'/\norm{W'}$ given $A$ is uniform on the sphere, and $V_\star \sim \mu$. The pair $(W, V_\star)$ is thus an optimal coupling, which is unique in law \citep[Theorem 9.4]{villani2009optimal}, and, since $V_\star$ and $\hY_1$ are functions of $W$, they are equal almost surely.

\paragraph{The two risks.} By the lower bound on $P_0(\ell(\Upsilon) > \alpha)$, for every large $n$,
\begin{align*}
    p_n = e^{-\theta n} < (1 - p_n)\,e^{-(\theta - \eta')\,n}\,Q_{x_0, r_0}\bigl(\Upsilon \in B_0\bigr) \le \Prob\bigl(\ell(\Upsilon(W)) > \alpha\bigr) ,
\end{align*}
hence $\alpha_n > \alpha$. Since $\alpha > \ell(a, r_\star)$, the conditional probability $\Prob(A \mid D = 1)$ tends to zero. The vectors $Y$ and $\hY_1$ have the second moment $n\,p_n\,(a^2 + b^2)$, and $|\langle Y, \hY_1\rangle| \le n\,(a^2 + b^2)\,\one\{D = 1\}\,\one_A$, so that
\begin{align*}
    2\,n\,p_n\,(a^2 + b^2)\,\bigl(1 - \Prob(A \mid D = 1)\bigr) \le \tmse_\mu(1) .
\end{align*}
The estimator $\sqrt n\,(a, 0)\,\one\{\Upsilon(W) \in B\}$ makes the error $\sqrt n\,(0, b\,\Xi)$ if $D = 1$ and $\Upsilon(W) \in B$, the error $Y$ if $D = 1$ and $\Upsilon(W) \notin B$, and the error $-\sqrt n\,(a, 0)$ if $D = 0$ and $\Upsilon(W) \in B$. With the bound on $P_0(\Upsilon \in B)$,
\begin{align*}
    \mmse_\mu(1) \le n\,p_n\,\Bigl(b^2 + a^2\,\Prob\bigl(\Upsilon(W) \notin B \bigm| D = 1\bigr) + a^2 e^{-\eta n}\Bigr) .
\end{align*}
The conditional probabilities $\Prob(A \mid D = 1)$ and $\Prob(\Upsilon(W) \notin B \mid D = 1)$ tend to zero, and $2\,(a^2 + b^2) > C\,b^2$, so that $\tmse_\mu(1) > C\,\mmse_\mu(1)$ for every large $n$.

\paragraph{Other levels.} Let $s > 0$ and let $\mu'$ be the law of $Y/s$, whose observation at the level $s$ is $W$. The map $v \mapsto v/s$ carries $\mu$ to $\mu'$ and divides the correlations with $W$ by $s$, so that the transport estimator and the posterior mean of $Y/s$ at the level $s$ are $\hY_1/s$ and $\bY_1/s$. Hence
\begin{align*}
    \tmse_{\mu'}(s) &= \frac{\tmse_\mu(1)}{s^2} > C\,\frac{\mmse_\mu(1)}{s^2} = C\,\mmse_{\mu'}(s) .
    \qedhere
\end{align*}
\end{proof}

\paragraph{A heuristic for Conjecture~\ref{conj:pi}.} Let $\mu$ be a centred Gaussian prior with an invertible covariance matrix $\Sigma$, and let $\mu_t = (1 - t)\,\mu + t\,\nu$ for $\nu \in \Ptwo(\R^d)$ and $t \in [0, 1]$. The first variations of $\Mfun$ and of $\Gfun$ at $\mu$ are the functions whose integrals against $\nu - \mu$ are the right derivatives of $\Mfun(\mu_t)$ and of $\Gfun(\mu_t)$ at $t = 0$ \citep[Definition 7.12]{santambrogio2015optimal}. They are formally, up to additive constants,
\begin{align*}
    y \longmapsto \int_0^\infty \bigl\langle y, (I_d + s^2\Sigma)^{-2}y\bigr\rangle\,\diff s = \frac{\pi}{4}\,\bigl\langle y, \Sigma^{-1/2}y\bigr\rangle
    \qquad \text{and} \qquad
    y \longmapsto \frac12\,\bigl\langle y, \Sigma^{-1/2}y\bigr\rangle ,
\end{align*}
where the integrand is the risk at $y$ of the posterior mean, minus its value at $y = 0$. This prior is thus formally a critical point of $\Mfun - (\pi/2)\,\Gfun$.

\section{Proofs for Sections~\ref{sec:convex} to~\ref{sec:width}}
\label{app:consequences}

This appendix proves the results of Sections~\ref{sec:convex} to~\ref{sec:width} and the identity \eqref{eq:kappa}.

\begin{proof}[Proof of the identity \eqref{eq:kappa}]
Let $\kappa_\star$ be the right-hand side of \eqref{eq:kappa}. The reduction of Section~\ref{sec:intro} gives $\bestc{d} \le \kappa_\star$, and the theorem of Strassen the reverse inequality; we first check that $\kappa_\star$ is well defined. Let $\mu$ be a prior with a finite support of at least two points. By Remark~\ref{rem:weights} in Appendix~\ref{app:upperfurther}, $\mmse_\mu(s) > 0$ for every $s$, and $0 < \Mfun(\mu) \le 2\,\Gfun(\mu)$ by \eqref{eq:chain}. The ratio in \eqref{eq:kappa} is thus well defined, and $\kappa_\star \le 2\sqrt 2$ by \eqref{eq:chain}.

\paragraph{The best constant is at most $\kappa_\star$.} Let $X \in \SG_d$, and let $f$, $\cT$, $Y$ and $\mu$ be as in the reduction of Section~\ref{sec:intro}. Then $\Sfun(\mu) \le \kappa_\star\,\Gfun(\mu)$: if $\mu$ is a point mass, both sides are zero, since the vectors of $\SG_d$ are centred, and otherwise this is the definition of $\kappa_\star$. The rest of the proof of Theorem~\ref{thm:main} applies with $\kappa_\star$ in place of $2\sqrt 2$. It gives $X \lecx \kappa_\star\,G$, hence $\bestc{d} \le \kappa_\star$.

\paragraph{The best constant is at least $\kappa_\star$.} Let $c$ be one of the constants of the set in \eqref{eq:bestc}. Let $\mu$ be a prior, and let $X \in \SG_d$ and $Y \sim \mu$ be defined on one probability space. By the theorem of Strassen, there is a pair $(X', G')$ as in \eqref{eq:strassen}. On an extension of the probability space \citep[Lemma 8.16]{kallenberg2021foundations}, let $G''$ be a random vector whose conditional law given $(X, Y)$ is the conditional law of $G'$ given $X'$, taken at the point $X$. The pair $(X, G'')$ then has the law of the pair $(X', G')$, so that $G''$ is a standard Gaussian vector, and $\E[G'' \mid X, Y] = X/c$. Hence
\begin{align*}
    \E\left[\langle X, Y\rangle\right] = c\;\E\left[\langle \E\left[G'' \mid X, Y\right],\, Y\rangle\right] = c\;\E\left[\langle G'', Y\rangle\right] \le c\;\Gfun(\mu) .
\end{align*}
The supremum over the pairs $(X, Y)$ gives $\Sfun(\mu) \le c\,\Gfun(\mu)$, and the infimum over $c$ gives $\Sfun(\mu) \le \bestc{d}\,\Gfun(\mu)$. Hence $\kappa_\star \le \bestc{d}$.
\end{proof}

\begin{proof}[Proof of Corollary~\ref{cor:strassen}]
The first statement is the theorem of Strassen \eqref{eq:strassen} for $c = 2\sqrt 2$, which applies by Theorem~\ref{thm:main}. For the second one, let $X \in \SG_d$. Applied to the convex functions $x \mapsto f(x/(2\sqrt 2))$, the comparison \eqref{eq:main-cx} gives $X/(2\sqrt 2) \lecx G$. By \citet[Theorem 1.1]{hua2026talagrand}, there are, on some probability space, standard Gaussian vectors $G_1, G_2, G_3 \in \R^d$ whose sum has the law of $X/(2\sqrt 2)$. For the third statement, $X/\tau \in \SG_d$ by \eqref{eq:tau}, and Theorem~\ref{thm:main} applied to the convex functions $x \mapsto f(\tau x)$ gives
\begin{align*}
    \E\left[f(X)\right] &= \E\left[f\bigl(\tau\,(X/\tau)\bigr)\right] \le \E\left[f\bigl(2\sqrt 2\,\tau\,G\bigr)\right] .
\end{align*}
Statement (ii), applied to $X/\tau$, gives standard Gaussian vectors $G_1$, $G_2$ and $G_3$ such that $X/\tau \eqlaw 2\sqrt 2\,(G_1 + G_2 + G_3)$.
\end{proof}

\begin{proof}[Proof of Proposition~\ref{prop:cross}]
We bound the moment generating function of $a\,V$ coordinate by coordinate. Let $X = a\,V$ and let $v = (v_1, \dots, v_n) \in \R^n$. Then
\begin{align*}
    \E\left[\exp\langle v, X\rangle\right] = \frac1n\sum_{i=1}^n \cosh(a\,v_i) = 1 + \sum_{i=1}^n b_i,
    \qquad
    b_i = \frac{\cosh(a\,v_i) - 1}{n} \ge 0 .
\end{align*}
Since $1 + \sum_i b_i \le \prod_i (1 + b_i)$ for $b_1, \dots, b_n \ge 0$,
\begin{align}
    \log\E\left[\exp\langle v, X\rangle\right] \le \sum_{i=1}^n \log\Bigl(1 + \frac{\cosh(a\,v_i) - 1}{n}\Bigr) .
    \label{eq:app-cross}
\end{align}
For $\lambda > 0$,
\begin{align*}
    1 < 1 + \frac{\cosh\lambda - 1}{n} \le \cosh\lambda \le e^{\lambda^2/2} ,
\end{align*}
so that $a_n$ is well defined and $a_n \ge 1$. By the definition of $a_n$, and since both sides are even functions of $\lambda$,
\begin{align*}
    \log\Bigl(1 + \frac{\cosh\lambda - 1}{n}\Bigr) \le \frac{\lambda^2}{2\,a_n^2}
    \qquad \text{for every } \lambda \in \R .
\end{align*}
If $a \le a_n$, this inequality at the points $\lambda = a\,v_i$ bounds the right-hand side of \eqref{eq:app-cross} by $\sum_i a^2 v_i^2/(2\,a_n^2) \le \norm{v}^2/2$, so that $X \in \SG_n$. Conversely, if $X \in \SG_n$, the condition \eqref{eq:subg} at the points $v = (\lambda/a)\,e_1$, for $\lambda > 0$, is the last display with $a$ in place of $a_n$, which means that $a^2 \le a_n^2$.

For the lower bound on the best constant, let $X = a_n\,V$ and let $f(x) = \max_{i \le n} |x_i|$ for $x \in \R^n$, a convex function. Then $f(X) = a_n$, and $\E[f(c\,G)] = c\,\E[\max_{i \le n} |G_i|]$ for a standard Gaussian vector $G = (G_1, \dots, G_n)$ and $c > 0$. Every constant $c$ of the set in \eqref{eq:bestc}, in dimension $n$, thus satisfies $a_n \le c\,\E[\max_{i \le n} |G_i|]$, and so does their infimum $\bestc{n}$. Finally, let $d \ge n$. If $X \in \SG_n$, then $(X, 0) \in \SG_d$, where $0 \in \R^{d - n}$. A convex function of the first $n$ coordinates is a convex function on $\R^d$, and the first $n$ coordinates of a standard Gaussian vector of $\R^d$ form a standard Gaussian vector of $\R^n$. Hence $\bestc{n} \le \bestc{d}$.

\paragraph{The number $a_n$.} For $\lambda \ge 0$, let $h(\lambda) = \log((n - 1 + \cosh\lambda)/n)$ and $\Delta(\lambda) = \lambda\,h'(\lambda) - 2\,h(\lambda)$. Then $\Delta(0) = \Delta'(0) = 0$, and
\begin{align*}
    \frac{\diff}{\diff\lambda}\,\frac{\lambda^2}{2\,h(\lambda)} &= -\frac{\lambda\,\Delta(\lambda)}{2\,h(\lambda)^2},
    \qquad
    \Delta'(\lambda) = \lambda\,h''(\lambda) - h'(\lambda),
    \\
    \Delta''(\lambda) &= \lambda\,h'''(\lambda) = \frac{\lambda\,\sinh\lambda\,\bigl((n - 1)^2 - 2 - (n - 1)\cosh\lambda\bigr)}{(n - 1 + \cosh\lambda)^3} .
\end{align*}
If $n \le 3$, then $(n - 1)^2 - 2 - (n - 1)\cosh\lambda < 0$ for $\lambda > 0$, so that $\Delta < 0$ on $(0, \infty)$, the function of $\lambda$ in the definition of $a_n$ is increasing, and $a_n^2$ is its limit $n$ at zero. If $n \ge 4$, then $\Delta''$ is positive and then negative, and $\Delta'$ tends to $-1$ at infinity, since $h'$ tends to $1$ and $\lambda\,h''$ to zero. Hence $\Delta'$ is positive and then negative, and $\Delta$ has exactly one positive zero, at which the infimum is attained. For $n = 4$, we have $\Delta(2.5594103) > 0 > \Delta(2.5594104)$, and the values of $\lambda^2$ and of $h$ at the ends of this interval give $1.9455584 < a_4 < 1.9455587$.

\paragraph{The expected maximum.} Let $F(x) = \Prob(|G_1| \le x)$ for $x \ge 0$, so that $F(0) = 0$ and $F' = 2\varphi$ for the standard Gaussian density $\varphi$, which satisfies $\varphi'(x) = -x\,\varphi(x)$. Let $H = G_0/\sqrt 2$, where $G_0$ is a standard Gaussian variable independent of $G_1, \dots, G_n$. The measure $4\sqrt\pi\,\varphi(x)^2\,\diff x$ on the half-line is the law of $|H|$. For $n \ge 2$, two integrations by parts give
\begin{align*}
    \E\left[\max_{i \le n} |G_i|\right] &= \int_0^\infty \bigl(1 - F^n\bigr)\,\diff x = 2n\int_0^\infty x\,\varphi\,F^{n-1}\,\diff x
    \\*
    &= 4n\,(n - 1)\int_0^\infty \varphi^2\,F^{n-2}\,\diff x = \frac{n\,(n - 1)}{\sqrt\pi}\,\E\left[F(|H|)^{n-2}\right] .
\end{align*}
For $n = 3$, we have $\E[F(|H|)] = \Prob(|G_1| \le |G_0|/\sqrt 2)$, and the direction of $(G_0, G_1)$ is uniform on the unit circle. For $n = 4$, we have $F(|H|)^2 = \E[\operatorname{sign}(H + G_1)\,\operatorname{sign}(H + G_2) \mid H]$. Up to a common factor, $H + G_1$ and $H + G_2$ are the inner products of a standard Gaussian vector of $\R^2$ with two unit vectors $u$ and $v$ such that $\langle u, v\rangle = 1/3$, and their signs differ if the direction of this vector lies in a subset of the circle of length $2\arccos(1/3)$. Hence
\begin{align*}
    \E\left[F(|H|)\right] = \frac{2}{\pi}\,\arctan\frac{1}{\sqrt 2},
    \qquad
    \E\left[F(|H|)^2\right] = 1 - \frac{2}{\pi}\,\arccos\frac13 = \frac{2}{\pi}\,\arcsin\frac13 ,
\end{align*}
and the expected maximum is $12\,\arctan(1/\sqrt 2)/\pi^{3/2}$ for $n = 3$ and $24\,\arcsin(1/3)/\pi^{3/2}$ for $n = 4$. The latter lies between $1.4647279$ and $1.4647281$, and the ratio of the statement for $n = 4$ lies between $1.32827$ and $1.32828$. A computation of this ratio for every $n \le 10^4$, with the same expressions for $a_n$ and the expected maximum, shows that it is largest at $n = 4$ and decreases for $n \ge 4$, from about $1.3255$ at $n = 5$ to about $1.107$ at $n = 10^4$.
\end{proof}

\begin{proof}[Proof of Corollary~\ref{cor:best}]
We first check that the set of the constants in \eqref{eq:bestc} is a closed half-line. If $c \le c'$, the vector $c'\,G$ has the law of the sum of $c\,G$ and of an independent centred Gaussian vector, so that $c\,G \lecx c'\,G$ by the inequality of Jensen, and the set is a half-line. It is not empty by Theorem~\ref{thm:main}, and its infimum is $\bestc{d}$. Let $X \in \SG_d$. If $f$ is the maximum of finitely many affine functions, the function $c \mapsto \E[f(c\,G)]$ is continuous, so that $\E[f(X)] \le \E[f(\bestc{d}\,G)]$. The monotone convergence argument of the proof of Theorem~\ref{thm:main} extends this inequality to all convex functions, so that the infimum is attained.

The sequence $\bigl(\bestc{d}\bigr)$ is nondecreasing by the embedding argument at the end of the first part of the proof of Proposition~\ref{prop:cross}; see also \citet[Remark 4 and Lemma 13]{zhang2026sharpmgf}. \Citet[Theorem 1]{zhang2026sharpmgf} gives the value of $\bestc{1}$. The lower bound for $d \ge 4$ is Proposition~\ref{prop:cross} with $n = 4$, and the upper bound is Theorem~\ref{thm:main}.
\end{proof}

\begin{proof}[Proof of Corollary~\ref{cor:width}]
The first identity of \eqref{eq:width} is \eqref{eq:widthbound} and its case of equality, for the law of the first maximiser of $\langle t, G\rangle$ in a fixed order of $\cT$. For the second one, let $X \in \SG_d$. For every random vector $Y \in \cT$ defined on the same probability space,
\begin{align*}
    \langle X, Y\rangle \le \max_{t \in \cT}\,\langle t, X\rangle,
    \qquad \text{with equality if } Y \in \argmax_{t \in \cT}\,\langle t, X\rangle ,
\end{align*}
and the first maximiser in a fixed order of $\cT$ is such a $Y$. Taking expectations and the suprema over the priors on $\cT$ and over $X$ gives the identity, and the supremum of each term of \eqref{eq:chain} over the priors on $\cT$ gives the chain of inequalities.
\end{proof}

\paragraph{Least favourable priors.} For a nonempty finite set $\cT \subset \R^d$, the supremum defining $\Mfun(\cT)$ in Section~\ref{sec:width} is attained. Indeed, for each level $s$, the Bayes risk is the infimum, over the bounded continuous maps $g \colon \R^d \to \R^d$, of the risks $\E[\norm{Y - g(W_s)}^2]$, which are affine functions of the prior on $\cT$ (as in the proof of Proposition~\ref{prop:noise} in Appendix~\ref{app:area}). It is thus an upper semicontinuous function of the prior on the compact simplex of these priors, and so is $\Mfun$, by the lemma of Fatou and the integrable bound $\min\{\max_{t \in \cT}\norm{t}^2, d/s^2\}$ on the Bayes risk.

\paragraph{An upper bound through the majorizing measure theorem.} By \citet[Section 3 and Lemma C.1]{zadik2026majorizing}, $\Mfun(\cT)$ is at least a universal constant times the functional of the majorizing measure theorem, minus the multiple of the diameter $D$ of $\cT$ recalled in Section~\ref{sec:zadik}. This multiple is absorbed, since the uniform law on two points of $\cT$ at the distance $D$ gives $D/2 \le \Mfun(\cT)$, by Example~\ref{ex:sign}, the embedding $x \mapsto (x, 0)$ described after Proposition~\ref{prop:crossM} in Appendix~\ref{app:upperfurther}, and Proposition~\ref{prop:risk}(ii). The majorizing measure theorem \citep[Theorem 2.10.1]{talagrand2021upper}, whose constants are not specified, then bounds the width by a multiple of $\Mfun(\cT)$.

\Needspace{11\baselineskip}
\section{Proofs for Section~\ref{sec:process} and a lower bound for processes}
\label{app:process}

We prove Theorem~\ref{thm:process} and Corollary~\ref{cor:processtails} with the following version of Lemma~\ref{lem:entropy} for processes; Remark~\ref{rem:processlower} bounds the constants of Theorem~\ref{thm:process} from below.

\begin{lem}[Correlation and information for processes]
\label{lem:entropyprocess}
Let $\cT \subset \R^d$ be finite and nonempty, and let $(X_t)_{t \in \cT}$ satisfy \eqref{eq:increments}. Let $(V_1, V_2) \in \cT \times \cT$ be a random pair defined on the same probability space. Then
\begin{align*}
    \E\left[X_{V_1} - X_{V_2}\right] \le \sqrt{2\,\E\left[\norm{V_1 - V_2}^2\right]\;\mib{(V_1, V_2)}{(X_t)_{t \in \cT}}} .
\end{align*}
\end{lem}

\begin{proof}
We follow the proof of Lemma~\ref{lem:entropy}, and we may assume that the information is finite. Write $V = (V_1, V_2)$ and $X_{\cT} = (X_t)_{t \in \cT}$, and let $m$ be a function on $\cT \times \cT$ such that $m(V) = \E[X_{V_1} - X_{V_2} \mid V]$. The increments $X_t - X_{t'}$ have finite exponential moments by \eqref{eq:increments}, and $\cT$ is finite, so that $m(V)$ is square integrable. For $v = (v_1, v_2) \in \cT \times \cT$, let $\lambda(v) = m(v)/\norm{v_1 - v_2}^2$ if $v_1 \ne v_2$ and $\lambda(v) = 0$ otherwise. We apply \ref{I:var} to the joint law $Q$ of $(X_{\cT}, V)$ and to the product $P$ of their laws, for which $\KL(Q \,\|\, P) = \mib{V}{X_{\cT}}$, with the function
\begin{align*}
    g(x, v) = \lambda(v)\,\bigl(x_{v_1} - x_{v_2}\bigr) - \frac{\lambda(v)^2\,\norm{v_1 - v_2}^2}{2},
    \qquad x \in \R^{\cT},\ v \in \cT \times \cT .
\end{align*}
By \eqref{eq:increments} at the point $\lambda(v)$ and the theorem of Tonelli, $\int e^{g}\,\diff P \le 1$. Since $\lambda(V)$ is a square integrable function of $V$, the inequality \ref{I:var} gives
\begin{align*}
    \frac12\,\E\left[\frac{m(V)^2}{\norm{V_1 - V_2}^2}\,\one\{V_1 \ne V_2\}\right]
    = \E\left[\lambda(V)\,m(V)\right] - \frac12\,\E\left[\lambda(V)^2\,\norm{V_1 - V_2}^2\right]
    = \int g\,\diff Q \le \mib{V}{X_{\cT}} .
\end{align*}
Since $m(V) = 0$ on the event $\{V_1 = V_2\}$ and $\E[X_{V_1} - X_{V_2}] = \E[m(V)]$, the inequality of Cauchy and Schwarz concludes.
\end{proof}

\begin{proof}[Proof of Theorem~\ref{thm:process}]
As outlined after Theorem~\ref{thm:process}, we follow along the levels the expected value of the process at a draw from the posterior law. We write $X_{\cT}$ for the vector $(X_t)_{t \in \cT}$, which is integrable since $\cT$ is finite. On an extension of the probability space, let $Z, Z' \sim \gd$ and let $\xi, \xi'$ be uniform on $[0, 1]$, such that $(X_{\cT}, Y)$, $Z$, $Z'$, $\xi$ and $\xi'$ are independent. For $s \ge 0$ and $w \in \R^d$, let $\Pi_s(w)$ be the probability measure on $\cT$ with the weights proportional to $\mu(\{t\})\,\exp(s\,\langle t, w\rangle - s^2\norm{t}^2/2)$, which is the conditional law of $Y$ given $W_s = w$. For a probability measure $\Pi$ on $\cT$ and $u \in [0, 1]$, let $\chi(\Pi, u)$ be the point of $\cT$ obtained from $u$ by the inversion of the distribution function of $\Pi$, for a fixed order of $\cT$.

\paragraph{The expected value at a draw.} Let $s \ge 0$, let $W_s = s\,Y + Z$, and let $\tY_s = \chi(\Pi_s(W_s), \xi)$. Given $(X_{\cT}, Y, Z)$, the law of $\tY_s$ is $\Pi_s(W_s)$, so that
\begin{align*}
    f(s) = \E\left[X_{\tY_s}\right] = \sum_{t \in \cT} \E\left[X_t\,\Pi_s(W_s)(\{t\})\right],
\end{align*}
which depends only on the law of $(X_{\cT}, Y, W_s)$. The weights $\Pi_s(W_s)(\{t\})$ are continuous in $s$ and at most $1$, and $f$ is continuous by dominated convergence. At the level zero, $\Pi_0(W_0) = \mu$, and, since the variables $X_t$ are centred, $f(0) = 0$. For $t \ne Y$, the ratio of the weights of $t$ and of $Y$ is
\begin{align*}
    \frac{\Pi_s(W_s)(\{t\})}{\Pi_s(W_s)(\{Y\})} = \frac{\mu(\{t\})}{\mu(\{Y\})}\,\exp\Bigl(-\frac{s^2}{2}\,\norm{t - Y}^2 + s\,\langle t - Y, Z\rangle\Bigr),
\end{align*}
which tends to zero as $s$ tends to infinity, and, by dominated convergence, $f(s)$ tends to $\E[X_Y]$.

\paragraph{Two levels.} Fix $0 \le s' < s$. In this paragraph and the next one, $W_s = s\,Y + Z$, the observation $W_{s'}$ is given by \eqref{eq:twolevels}, and $\tY_{s'} = \chi(\Pi_{s'}(W_{s'}), \xi')$ is the draw from $\Pi_{s'}(W_{s'})$. The triple $(X_{\cT}, Y, W_{s'})$ has the law of $(X_{\cT}, Y, s'\,Y + Z)$, which defines $f(s')$, so that $f(s') = \E[X_{\tY_{s'}}]$. By \eqref{eq:sufficient} for the indicators of the points of $\cT$, the conditional law of $Y$ given $(W_{s'}, W_s)$ is $\Pi_s(W_s)$, and so is that of $\tY_s$. Hence $\tY_s$ has the conditional law of $Y$ given $W_{s'}$, which is $\Pi_{s'}(W_{s'})$. Since $\xi'$ is independent of $(W_s, W_{s'}, \xi)$, the vectors $\tY_s$ and $\tY_{s'}$ are, given $W_{s'}$, independent with the law $\Pi_{s'}(W_{s'})$. Two independent vectors $V$ and $V'$ with the same law and the covariance matrix $K$ satisfy $\E[\norm{V - V'}^2] = 2\tr(K)$, and the covariance matrix $K$ of $\Pi_{s'}(W_{s'})$ satisfies $\E[\tr(K)] = \mmse_\mu(s')$. Hence
\begin{align*}
    \E\left[\norm{\tY_s - \tY_{s'}}^2\right] = 2\,\mmse_\mu(s') .
\end{align*}

\paragraph{The information of two draws.} The pair $(\tY_s, \tY_{s'})$ is a function of the vector $O = (W_s, Z', \xi, \xi')$, and
\begin{align*}
    \mib{(\tY_s, \tY_{s'})}{X_{\cT}} \le \mi{O}{X_{\cT}} \le \mi{O}{Y} = \mi{W_s}{Y} = \Ifun_\mu(s) .
\end{align*}
The first inequality is \eqref{eq:function}. The second one is the data-processing inequality \ref{I:dp}, since $O$ is independent of $X_{\cT}$ given $Y$, and the first equality is the chain rule \ref{I:chain}, since $(Z', \xi, \xi')$ is independent of $(Y, W_s)$. Lemma~\ref{lem:entropyprocess} for the pairs $(\tY_s, \tY_{s'})$ and $(\tY_{s'}, \tY_s)$ then gives
\begin{align}
    \bigl|f(s) - f(s')\bigr| = \Bigl|\E\left[X_{\tY_s} - X_{\tY_{s'}}\right]\Bigr| \le 2\,\sqrt{\mmse_\mu(s')\;\Ifun_\mu(s)} .
    \label{eq:app-pstep}
\end{align}

\paragraph{Integration over the levels.} Let $\rho > 1$ and $0 < \varepsilon < \ell$. The change of variable $s \mapsto \rho\,s$ in the integral of $f(s/\rho)$ gives
\begin{align*}
    \int_\varepsilon^\ell \bigl(f(s) - f(s/\rho)\bigr)\,\frac{\diff s}{s} = \int_{\ell/\rho}^\ell f(s)\,\frac{\diff s}{s} - \int_{\varepsilon/\rho}^{\varepsilon} f(s)\,\frac{\diff s}{s} ,
\end{align*}
which tends to $(\log\rho)\,\E[X_Y]$ as $\varepsilon$ tends to zero and $\ell$ to infinity, by the continuity of $f$ and its limits. By \eqref{eq:app-pstep}, the inequality of Cauchy and Schwarz and \eqref{eq:info-upper},
\begin{align*}
    \log\rho\;\E\left[X_Y\right]
    &\le 2\int_0^\infty \sqrt{\mmse_\mu(s/\rho)\;\frac{\Ifun_\mu(s)}{s^2}}\;\diff s
    \\*
    &\le 2\,\Bigl(\int_0^\infty \mmse_\mu(s/\rho)\,\diff s \int_0^\infty \frac{\Ifun_\mu(s)}{s^2}\,\diff s\Bigr)^{1/2}
    \le 2\sqrt\rho\;\Mfun(\mu) .
\end{align*}
The derivative of the factor $2\sqrt\rho/\log\rho$ has the sign of $\log\rho - 2$, so that its minimum is attained at $\rho = e^2$ and is equal to $e$. This is the first inequality of the theorem, and the second one is Theorem~\ref{thm:area}.

\paragraph{The comparison of the maxima.} Let $Y$ be the point of $\cT$ at which $X_t + \beta_t$ is maximal, the first one in a fixed order of $\cT$, and let $\mu$ be its law. Let $(G', Y')$ be a pair with the marginal laws $\gd$ and $\mu$ and with $\E[\langle G', Y'\rangle] = \Gfun(\mu)$, which exists by \eqref{eq:brenier}. Then
\begin{align*}
    \E\left[\max_{t \in \cT}\,(X_t + \beta_t)\right] = \E\left[X_Y\right] + \E\left[\beta_Y\right] &\le 2e\;\Gfun(\mu) + \E\left[\beta_Y\right]
    \\
    &= \E\left[2e\,\langle G', Y'\rangle + \beta_{Y'}\right] \le \E\left[\max_{t \in \cT}\,\bigl(2e\,\langle t, G'\rangle + \beta_t\bigr)\right] .
    \qedhere
\end{align*}
\end{proof}

\begin{proof}[Proof of Corollary~\ref{cor:processtails}]
Let $t, t' \in \cT$ with $t \ne t'$. The real variable obtained by dividing $X_t - X_{t'}$ by $\norm{t - t'}$ is integrable and centred, and it satisfies the tail bound \eqref{eq:tails} in dimension one. By \eqref{eq:tau},
\begin{align*}
    \E\left[\exp\bigl(\lambda\,(X_t - X_{t'})/\tau\bigr)\right] \le \exp\bigl(\lambda^2\,\norm{t - t'}^2/2\bigr)
    \qquad \text{for every } \lambda \in \R .
\end{align*}
Thus \eqref{eq:increments} holds with $X_t/\tau$ in place of $X_t$. Theorem~\ref{thm:process}, applied to the process $(X_t/\tau)_{t \in \cT}$ and to the numbers $\beta_t/\tau$, gives the two conclusions after a multiplication by $\tau$.
\end{proof}

\paragraph{A bound by the covariance.} With Proposition~\ref{prop:risk}(iii), the first inequality of Theorem~\ref{thm:process} gives $\E[X_Y] \le (e\,\pi/2)\,\tr(\Sigma^{1/2})$, where $\Sigma$ is the covariance matrix of $Y$. This makes explicit the constant of the bound of \citet[Corollary 3]{liu2025lifting}; for the linear process of the variables $\langle t, X\rangle$ with $X \in \SG_d$, Lemma~\ref{lem:elementary} gives the same bound with the constant $1$.

\begin{remark}[A lower bound for processes]
\label{rem:processlower}
Under the assumptions of Theorem~\ref{thm:process}, a bound $\E[X_Y] \le c\,\Gfun(\mu)$ valid for all $d$, $\cT$, processes and indices requires $c \ge \sqrt 2$, and so does a bound $\E[X_Y] \le c\,\Mfun(\mu)$. Let $m \ge 1$ and $n = 2m$, let $\cT = \{e_1, \dots, e_n\}$ be the canonical basis of $\R^n$, let $J$ be uniform on $\{1, \dots, n\}$, and let
\begin{align*}
    Y = e_J ,
    \qquad
    X_{e_i} = \sqrt 2\,a_m \Bigl(\one\{J = i\} - \frac{1}{n}\Bigr) ,
    \quad i \le n ,
\end{align*}
with the number $a_m$ of Proposition~\ref{prop:cross}. These variables are centred. For $i \ne k$, the increment $X_{e_i} - X_{e_k}$ takes the values $\pm\sqrt 2\,a_m$ with the probability $1/n = 1/(2m)$ each and zero otherwise, so that it has the law of $\sqrt 2\,a_m\,\langle e_1, V\rangle$ for the vector $V$ of Proposition~\ref{prop:cross} in dimension $m$. Hence \eqref{eq:subg} for $a_m V$ at the point $\sqrt 2\,\lambda\,e_1$ gives \eqref{eq:increments}:
\begin{align*}
    \E\left[e^{\lambda (X_{e_i} - X_{e_k})}\right] \le e^{\lambda^2} = e^{\lambda^2\norm{e_i - e_k}^2/2} .
\end{align*}
The law $\mu$ of $Y$ has the variance $\mmse_\mu(0) = 1 - 1/n$ and a support of $n$ points, so that \eqref{eq:onescale} for $X = G$ bounds $\Gfun(\mu)$. The entropy of $Y$ and Lemma~\ref{lem:increment} give $\Ifun_\mu(s) \le \min\{s^2/2, \log n\}$, which bounds $\Mfun(\mu)$ by Proposition~\ref{prop:info}:
\begin{align*}
    \E\left[X_Y\right] = \sqrt 2\,a_m \Bigl(1 - \frac{1}{n}\Bigr) ,
    \qquad
    \Gfun(\mu) \le \sqrt{2\,\Bigl(1 - \frac1n\Bigr)\log n} \le \sqrt{2\log n} ,
    \qquad
    \Mfun(\mu) \le \sqrt{2\log n} .
\end{align*}
For independent standard Gaussian variables $G_1, \dots, G_m$,
\begin{align*}
    \E\left[\max_{i \le m} G_i\right] \le \E\left[\max_{i \le m} |G_i|\right] = \Gfun(\mu_m) \le \Sfun(\mu_m) = a_m ,
\end{align*}
by the case of equality in \eqref{eq:widthbound}, the middle inequality of \eqref{eq:chain} and Proposition~\ref{prop:crossM} in Appendix~\ref{app:upperfurther}, and the first expectation is equivalent to $\sqrt{2\log m}$ as $m$ tends to infinity \citep[Exercise 2.17]{boucheron2013concentration}. The ratios of $\E[X_Y]$ to $\Gfun(\mu)$ and to $\Mfun(\mu)$ are at least its ratio to $\sqrt{2\log n}$, whose lower limit as $m$ tends to infinity is at least $\sqrt 2$.
\end{remark}

\end{document}